\documentclass[10pt,a4paper,reqno]{amsart}
\usepackage[a4paper,left=22mm,right=22mm,top=30mm,bottom=42mm]{geometry}
\usepackage[T1]{fontenc}
\usepackage{lmodern}
\usepackage{amssymb,mathtools,bm,euscript}
\usepackage{mathrsfs}
\usepackage{tikz-cd}
\usepackage{microtype}
\usepackage{xcolor}
\usepackage{hyperref}
\usepackage{bookmark}
\hypersetup{pdftitle={A Donaldson–Uhlenbeck–Yau correspondence for objects of the derived category},
  pdfdisplaydoctitle=true,bookmarksdepth=2}
\allowdisplaybreaks[1]

\newtheorem{theorem}{Theorem}[section]
\newcommand{\mainstatement}[2]{\gdef#1{#2}#1}
\newcommand{\restatetheorem}[2]{%
  \begin{theorem}\label{body:#1}#2\end{theorem}}
\newtheorem{proposition}[theorem]{Proposition}
\newtheorem{corollary}[theorem]{Corollary}
\newtheorem{lemma}[theorem]{Lemma}
\theoremstyle{definition}
\newtheorem{definition}[theorem]{Definition}
\newtheorem{remark}[theorem]{Remark}
\newtheorem{example}{Example}[section]

\DeclareMathOperator{\Hom}{Hom}
\DeclareMathOperator{\End}{End}
\DeclareMathOperator{\Ext}{Ext}
\DeclareMathOperator{\Ho}{Ho}
\DeclareMathOperator{\Coh}{Coh}
\DeclareMathOperator{\Stab}{Stab}
\DeclareMathOperator{\Spec}{Spec}
\DeclareMathOperator{\im}{im}
\DeclareMathOperator{\ch}{ch}
\DeclareMathOperator{\Ch}{Ch}
\DeclareMathOperator{\td}{td}
\DeclareMathOperator{\STr}{STr}
\newcommand{\kk}{\Bbbk}
\newcommand{\CC}{\mathbb{C}}
\newcommand{\RR}{\mathbb{R}}
\newcommand{\ZZ}{\mathbb{Z}}
\newcommand{\PP}{\mathbb{P}}
\newcommand{\OO}{\mathscr{O}}

\newcommand{\Dperf}{D_{\mathrm{perf}}}
\newcommand{\Knum}{\mathrm{K}_{\mathrm{num}}}
\newcommand{\Kzero}{\mathrm{K}_0}
\newcommand{\Pc}{\mathcal{P}}
\newcommand{\CX}{\bm{\EuScript{C}}_X}
\newcommand{\HC}{\Ho(\CX)}
\newcommand{\AQ}{\bm{\EuScript{A}}}
\newcommand{\EQ}{\bm{\EuScript{E}}}
\newcommand{\FQ}{\bm{\EuScript{F}}}
\newcommand{\GQ}{\bm{\EuScript{G}}}
\newcommand{\sC}{\sigma_{\CX}}
\newcommand{\ZC}{Z_{\CX}}
\newcommand{\PC}{\EuScript{P}_{\CX}}
\newcommand{\PY}{\EuScript{P}_Y}
\newcommand{\vC}{\mathbf{v}_{\CX}}
\newcommand{\vY}{\mathbf{v}_Y}
\newcommand{\dHom}{d_{\mathrm{Hom}}}
\newcommand{\BC}{\mathrm{BC}}
\newcommand{\ZLi}{Z_{a,b}^{\bm{\EuScript{C}}}}
\newcommand{\LL}{\mathbf{L}}
\newcommand{\RRd}{\mathbf{R}}
\numberwithin{equation}{section}
\title[A Donaldson--Uhlenbeck--Yau correspondence for objects of the derived category]
{A Donaldson--Uhlenbeck--Yau correspondence\\ for objects of the derived category}

\author{Jacob Kryczka}
\address{\hspace*{-\parindent}{\normalfont\small Jacob Kryczka}\newline\mbox{}\newline
School of Mathematics, Harbin Institute of Technology (HIT), Harbin 150001, China}
\email{jkryczka@hit.edu.cn}

\author{Artan Sheshmani}
\address{\hspace*{-\parindent}{\normalfont\small Artan Sheshmani}\newline\mbox{}\newline
Beijing Institute of Mathematical Sciences and Applications, A6, Room 205,
No. 544, Hefangkou Village, Huaibei Town, Huairou District, Beijing 101408, China\newline\mbox{}\newline
Massachusetts Institute of Technology (MIT), IAiFi Institute, 182 Memorial
Drive, Cambridge, MA 02139, USA\newline\mbox{}\newline
National Research University, Higher School of Economics, Russian Federation,
Laboratory of Mirror Symmetry, NRU HSE, 6 Usacheva Street, Moscow, Russia, 119048}
\email{artan@mit.edu}

\author{Shing--Tung Yau}
\address{\hspace*{-\parindent}{\normalfont\small Shing--Tung Yau}\newline\mbox{}\newline
Yau Mathematical Sciences Center, Tsinghua University, Haidian District, Beijing, China}
\email{styau@tsinghua.edu.cn}
\date{December 23, 2026}
\subjclass[2020]{Primary 53C07, 14F08.
Secondary 32L05, 32Q15, 14J60}

\keywords{Hermitian--Yang--Mills,
Donaldson--Uhlenbeck--Yau Correspondence,
Perfect Complex, Cohesive Module,
Chern Superconnections, Projective Flat,
Bridgeland Stability, Bott--Chern Cohomology}
\begin{document}
\begin{abstract}
We study and classify those perfect complexes on a connected compact K\"ahler manifold $X$ which admit a Hermitian--Yang--Mills (HYM) representative with projectively flat Chern superconnection for a pure graded Hermitian metric. Using Block's dg-category of cohesive modules, we formulate a scalar HYM equation for objects of $D^b_{\mathrm{coh}}(X)$. We prove that a nonzero object admits a solution for some Einstein constant if and only if its nonzero cohomology sheaves are slope-polystable vector bundles of a common slope. For every solution the fibre differential is parallel with respect to the induced unitary connection and in dimension at least two, projective flatness requires equality in the Bogomolov--Gieseker inequality for the ordinary direct sum of the cohomology bundles. At nonzero virtual rank the remaining condition is formality of the object of $D_{\mathrm{coh}}^b(X)$. At virtual rank zero we parametrize the isomorphism classes admitting a projectively flat HYM representative by holonomy-invariant homogeneous ideals satisfying an exterior algebra condition. We reduce existence for a given object to a linear equation and a determinant condition which detects an obstruction invisible to the ideal alone. As an example of the results, for a K3 surface we classify the nonformal objects admitting such a HYM-representative.
\end{abstract}
\maketitle
\tableofcontents

\section{Introduction}\label{sec:intro}
Let $(X,\omega)$ be a connected compact K\"ahler manifold of complex
dimension $n\geq1$. By the Donaldson--Uhlenbeck--Yau (DUY) theorem
\cite{Don1985,UY1986}, a holomorphic vector bundle admits a
Hermitian--Einstein metric if and only if it is slope-polystable
in the sense of Mumford \cite{Mumford1963} and Takemoto
\cite{Takemoto1972} with respect to $\omega$.
For $n\geq2$, equality in the Bogomolov--Gieseker inequality for
such a bundle is equivalent to projective flatness of its
Hermitian--Einstein connection. Our main result, Thm.~\ref{thm:pf-main},
classifies the perfect complexes with prescribed cohomology bundles
which admit a projectively flat Hermitian--Yang--Mills representative.

To properly motivate our results, let us make some basic observations. 
Let $\mathscr{F}$ be an object of $D_{\mathrm{coh}}^b(X)$, the derived
category of $\mathscr{O}_X$-modules with bounded coherent cohomology.
Since the local rings of $X$ are regular, the sheaves
$\mathscr{H}^j(\mathscr{F})$ admit finite locally free resolutions
near each point and it follows that $\mathscr{F}$
is perfect, i.e.\ locally quasi-isomorphic to a bounded complex of
holomorphic vector bundles.\footnote{Such a finite presentation need not exist \textit{globally}, even when $X$ is
compact K\"ahler \cite{Voisin2002}. Indeed, in \textit{loc.cit.} Voisin
showed that on a general complex torus of dimension at least
three the ideal sheaf of a point admits no finite resolution
by locally free analytic sheaves. This is one reason for employing cohesive modules \cite{Block2010} to study (complexes of) coherent analytic sheaves.}

Even if $\mathscr{F}$ admits a global presentation by such a complex
$E^\bullet$, the bundles $E^j$ depend on the presentation in the sense that, for any holomorphic vector bundle $V$ the projection
$$
 E^\bullet\oplus[V\xrightarrow{\mathrm{id}_V}V]\longrightarrow E^\bullet
$$
is a weak equivalence of complexes with the two copies of $V$ in any
consecutive degrees, as the identity from the second copy to
the first is a contracting homotopy. 
The cohomology sheaves are intrinsic to $\mathscr{F}$, but their
shifted direct sum $\bigoplus_j\mathscr{H}^j(\mathscr{F})[-j]$ need
not be isomorphic to $\mathscr{F}$. For each $j\in\ZZ$, the extension
of $\mathscr{H}^j(\mathscr{F})[-j]$ by $\tau_{\le j-1}\mathscr{F}$ is
specified by the connecting morphism $\delta_j$ in the standard
truncation triangle
\cite[\href{https://stacks.math.columbia.edu/tag/08J5}{Tag 08J5}]{stacks-project}
\begin{equation}\label{eq:truncation-intro}
 \tau_{\le j-1}\mathscr{F}\longrightarrow \tau_{\le j}\mathscr{F}
 \longrightarrow \mathscr{H}^j(\mathscr{F})[-j]
 \xrightarrow{\ \delta_j\ }(\tau_{\le j-1}\mathscr{F})[1].
\end{equation}
To pose the analog of the DUY correspondence and the associated metric problem globally, we use Block's equivalence
\eqref{eqn: BlockEquivalence} to choose a cohesive module $\EQ$ (Def.~\ref{def:cohesive-module})
with $B(\EQ)\simeq\mathscr{F}$. In a diagonal splitting, $\EQ$ is
given by a bounded (in both directions) $\mathbb{Z}$-graded smooth vector bundle with a flat
antiholomorphic superconnection \cite{Quillen1}. An \emph{HYM
representative} of $\mathscr{F}$, introduced and studied below, is such a global Dolbeault dg-model equipped with a
pure graded Hermitian metric (in the sense of  \cite{BShW2023}) solving a \textit{scalar Hermitian--Yang--Mills
equation} in $D_{\mathrm{coh}}^b(X)$, given by \eqref{eq:duyvii-hym} below
(cf. Def.~\ref{def:hym-representative} and Def.~\ref{def:metrization}).

By Thm.~\ref{thm:derived-duy}, a nonzero $\mathscr{F}$ admits such
a representative for some Einstein constant precisely when its
nonzero cohomology sheaves
are slope-polystable vector bundles of a common slope. The morphisms
$\delta_j$ turn out to impose no further condition on the scalar equation, but they do enter the full supercurvature $\mathbb{F}_h$ of the Chern
superconnection, which is generally not of type $(1,1)$. We call an HYM representative \emph{projectively
flat} if $\mathbb{F}_h$ is a scalar form times the identity
(Def.~\ref{def:pf}).

Already on an abelian surface $X$ the distinction occurs in the triangle
$$
 \mathscr{O}_X^{\oplus m}\longrightarrow\mathscr{F}_\xi
 \longrightarrow\mathscr{O}_X[-1]\xrightarrow{\ \xi\ }\mathscr{O}_X^{\oplus m}[1],
 \hspace{3mm} \xi\in H^2(X,\mathscr{O}_X)^{\oplus m}.
$$
For every $\xi$ the cohomology bundles are trivial and the scalar
equation has a solution with $\lambda=0$. For $m=2$ projective
flatness forces $\xi=0$ by Thm.~\ref{thm:cohesive-PF}. For $m=1$
every $\xi$ occurs. Indeed, an invariant $(0,2)$-form $\beta$
representing $\xi$ gives the curvature
$-\overline{\beta}\wedge\beta\,\mathrm{id}$ in \eqref{eq:PF-abelian}.
The virtual ranks in these two cases are one and zero, respectively.

\subsection{The bundle case}\label{sec:bundle-case}
For a torsion-free coherent sheaf $V$ of positive rank we write
$$
 \mu_\omega(V):=\frac{1}{\operatorname{rk}V}
       \int_X c_1(\det V)\wedge\frac{\omega^{n-1}}{(n-1)!},
 \hspace{4mm}\text{ and }\hspace{2mm}
 \operatorname{Vol}_\omega(X):=\int_X\frac{\omega^n}{n!}.
$$
Recall that $V$ is \emph{slope-stable} (resp.\ \emph{slope-semistable})
if every coherent subsheaf $S\subset V$ with
$0<\operatorname{rk}S<\operatorname{rk}V$ satisfies
$\mu_\omega(S)<\mu_\omega(V)$ (resp.\ $\mu_\omega(S)\leq\mu_\omega(V)$).
A holomorphic vector bundle is \emph{slope-polystable} if it is a
direct sum of slope-stable bundles of the same slope.

\begin{theorem}[Donaldson--Uhlenbeck--Yau {\cite{Don1985,Don1987,UY1986,UY1989}}]
\label{thm:duy-classical}
A nonzero holomorphic vector bundle $V$ on $X$ admits a Hermitian
metric $h$ whose Chern connection satisfies
$$
 i\Lambda_\omega F_h=
 \frac{2\pi\mu_\omega(V)}{\operatorname{Vol}_\omega(X)}\,\mathrm{id}_V
$$
if and only if $V$ is slope-polystable. In this case $V$ is stable
if and only if the connection is irreducible.
\end{theorem}
This classical correspondence has its origin in the theorem of
Narasimhan and Seshadri \cite{NS1965}, who proved that on a compact Riemann surface
the stable bundles of degree zero are precisely those arising from
irreducible unitary representations of the fundamental group.
Donaldson \cite{Don1983} gave a gauge-theoretic proof by constructing
connections of constant central curvature. On a curve,
the contraction of the curvature with the K\"ahler form determines the
entire curvature yet in higher dimensions it determines only the component
along the K\"ahler form. 
Kobayashi \cite{Kobayashi1982} and L\"ubke \cite{Lubke1983}
proved that every Hermitian--Einstein bundle is slope-polystable.
Donaldson proved the existence theorem for projective surfaces
\cite{Don1985} and subsequently for projective manifolds of arbitrary
dimension \cite{Don1987}. Uhlenbeck and Yau \cite{UY1986,UY1989}
established the correspondence on compact K\"ahler manifolds.

The search for an analogue of this correspondence for objects of the
derived category has its origins in string theory. For a smooth
projective Calabi--Yau variety $Y$, the category on the B-side of
Kontsevich's homological mirror symmetry conjecture \cite{Kon1995} is
$D_{\mathrm{coh}}^b(Y)$. Douglas \cite{Dou2001} explained how complexes and
mapping cones enter the description of B-branes as certain bound
states. Aspinwall and Lawrence
\cite{AL2001} accounted for the identification of quasi-isomorphic
complexes in a topological open string model. In his 2002 ICM lecture,
Douglas \cite{Douglas2002} conjectured that, in weakly
coupled type~II string theory compactified on a Calabi--Yau threefold
$Y$, the physical B-branes are represented by $\Pi$-stable objects of
$D_{\mathrm{coh}}^b(Y)$ at the chosen point of the stringy K\"ahler moduli space.
The proposal of $\Pi$-stability \cite{DFR2005,Dou2001} was one
motivation for Bridgeland's theory of stability conditions on
triangulated categories \cite{Bridgeland2007}.

The large-volume description of stable bundles by Hermitian--Yang--Mills
connections led Douglas \cite[\S~5]{Douglas2002} to consider the
realization of a stable object as a physical boundary condition.
A precise mathematical formulation still required an analogue of the
complexified gauge group and a description of how quasi-isomorphism
classes of complexes are realized in superconformal field theory.
For the latter purpose, Douglas observed that it would suffice for
each stable class to contain a unique physical boundary state.

For a holomorphic bundle in degree zero, \eqref{eq:duyvii-hym}
reduces to the Hermitian--Einstein equation of
Thm.~\ref{thm:duy-classical}. The choice of representative matters
even in this case since for  a nonsplit extension
$0\to\mathscr{O}_X\to\mathscr{U}\xrightarrow{p}\mathscr{O}_X\to0$ on an elliptic curve,
the complex $[\mathscr{U}\xrightarrow{p}\mathscr{O}_X]$ in degrees zero and one
represents $\mathscr{O}_X$. The trivial line admits a flat metric, whereas a
solution on this complex in the given splitting would make $p$
parallel and hence split the extension holomorphically
(\S\ref{sec:metric-functional}).

In \S\ref{sec:phase-one} we relate projective flatness to Bridgeland
polystability in the phase-one slice on a smooth projective surface.

\subsection{The scalar Hermitian--Yang--Mills equation}\label{sec:main-results}
Let $(X,\omega)$ be a connected compact K\"ahler manifold of complex
dimension $n\geq 1$. We use Block's differential graded category
$\CX$ of cohesive modules and the equivalence
\cite{Block2010,BShW2023}
\begin{equation}
    \label{eqn: BlockEquivalence}
B\colon\HC\xrightarrow{\sim}D_{\mathrm{coh}}^b(X).
\end{equation}
In a diagonal splitting, a cohesive module $\EQ$ is described by
a bounded graded smooth bundle $D^\bullet$ with a flat
antiholomorphic superconnection
$$
 \mathbb{E}'':=d+\nabla_D''+\sum_{q\geq2}v_q,\hspace{3mm}
 v_q\in A^{0,q}\bigl(X,\End^{1-q}D^\bullet\bigr),\hspace{3mm}\text{ and }\hspace{2mm}
 (\mathbb{E}'')^2=0 .
$$
For the diagonal splitting and the metrization, see
\S\ref{sec:metrizations} and Def.~\ref{def:metrization}.
\begin{definition}\label{def:hym-representative}
A \emph{pure graded Hermitian metric} is a positive
Hermitian metric $h:=\bigoplus_j h_j$ for which the degrees are
mutually orthogonal. It determines
the fibrewise adjoint $d^{\dagger_h}$ and the unitary connection $\nabla_h$ with
$(0,1)$-part $\nabla_D''$. The metrization canonically determines
the formal $h$-adjoint $\mathbb{E}'_h$ of $\mathbb{E}''$, the
Chern superconnection $\mathbb{A}_h:=\mathbb{E}''+\mathbb{E}'_h$
and its supercurvature $\mathbb{F}_h:=\mathbb{A}_h^2$
(Prop.~\ref{prop:chern-superconnection} and Def.~\ref{def:chern-superconnection}).
The supercurvature need not be of type $(1,1)$ and is characterized by having
\emph{exotic degree} zero, where the exotic degree of a $(p,q)$-form
of internal degree $r$ is defined to be $r+q-p$. By Lem.~\ref{lem:chern-supercurvature},
the two components entering the scalar equation are
$\mathbb{F}_h^{0,0}=\Delta_h$ and
$\mathbb{F}_h^{1,1}=F_{\nabla_h}^{1,1}$ (see \eqref{eq:supercurvature-table}).
Setting $c_1:=1$ and $c_k:=0$ for $k\geq2$, we consider, for
$c_0,\lambda\in\mathbb{R}$, the Hermitian--Yang--Mills equation
\begin{equation*}\tag{HYM}\label{eq:duyvii-hym}
 i\Lambda_\omega F_{\nabla_h}^{1,1}+c_0\Delta_h
 =\lambda\,\mathrm{id}_{D^\bullet},
 \hspace{3mm}\text{ and }\hspace{2mm} \Delta_h:=dd^{\dagger_h}+d^{\dagger_h}d .
\end{equation*}
For $c_0,\lambda\in\mathbb{R}$, an \emph{HYM representative} of
$\mathscr{F}$ consists of a cohesive module $\EQ$, an isomorphism
$B(\EQ)\simeq\mathscr{F}$, a diagonal splitting and a pure graded
Hermitian metric $h$ satisfying \eqref{eq:duyvii-hym}.
\end{definition}
An isomorphism $\mathscr{F}\simeq\mathscr{F}'$ changes only the
identification of $B(\EQ)$ with the given object and it follows that existence is thus
intrinsic to the isomorphism class of $\mathscr{F}$ as an object of $D_{\mathrm{coh}}^b(X).$

\begin{theorem}[cf.~Thm.~\ref{thm:hym-parallelism} and Prop.~\ref{prop:hym-existence}]\label{thm:derived-duy}
\mainstatement{\DerivedDUYStatement}{%
Fix $c_0,\lambda\in\RR$. An object $0\ne\mathscr{F}\in D_{\mathrm{coh}}^b(X)$
admits a cohesive representative satisfying \eqref{eq:duyvii-hym} if and only if
each nonzero cohomology sheaf $\mathscr{H}^j(\mathscr{F})$ is locally free
and slope-polystable with respect to $\omega$, of slope
$$
  \mu_\omega\bigl(\mathscr{H}^j(\mathscr{F})\bigr)
       =\frac{\lambda}{2\pi}\operatorname{Vol}_\omega(X),
$$
and moreover, for every solution the cohesive differential $d$ is parallel. 
}
\end{theorem}

For an object concentrated in degree zero and represented by a
holomorphic bundle, the reduction to the usual metric problem is
given in \cite{KTY2026}. Here the cohomology may occupy
arbitrarily many degrees. The construction realizes every connecting
morphism in the standard truncation tower. In particular, the criterion
applies to nonformal objects and to objects of virtual rank zero.

\subsubsection{The role of the differentials}
For a complex of holomorphic bundles the two arrow terms in the
quiver vortex equations of \'Alvarez-C\'onsul and Garc\'ia-Prada
\cite{ACGP2003} enter with opposite signs. After taking the traces against the orthogonal projections
onto an invariant subchain and summing over the vertices,
the contributions of the arrows internal to the subchain
cancel \cite[\S3.2]{ACGP2003}. In \eqref{eq:duyvii-hym} their sum
is the graded commutator $[d,d^{\dagger_h}]$. Since $d^2=0$, this sum
commutes with $d$. Let $D_h$ denote the connection induced by $\nabla_h$
on $\End(D^\bullet)$. Flatness gives $D_h''d=0$, so the K\"ahler
identity yields
$$
 (D_h')^*D_h'd
   =[i\Lambda_\omega F_{\nabla_h}^{1,1},d]
   =-c_0[\Delta_h,d]=0 .
$$
To see parallelism property, one may take the $L^2$ inner product with $d$. In
particular, the harmonic spaces $V^j:=\ker(\Delta_h|_{D^j})$ form
parallel subbundles and, although $(\nabla_D'')^2=-[d,v_2]$ may be nonzero,
its projection to the harmonic subbundles vanishes. Therefore, they are in fact
holomorphic and the filtration by exterior degree identifies their
sheaves of holomorphic sections with $\mathscr{H}^j(\mathscr{F})$.
On each $V^j$ the Laplacian term vanishes and classical DUY, Thm \ref{thm:duy-classical} applies. For an ordinary complex of holomorphic bundles satisfying \eqref{eq:duyvii-hym},
parallelism gives a holomorphic splitting into harmonic bundles
and contractible pairs \cite{KTY2026}. Such a complex
is therefore formal and in the present paper, we study the extension to more general cohesive modules, where the higher components $v_q$ may still carry
the connecting morphisms even when $d=0$.

\subsection{Connecting morphisms}
The converse uses the morphism complexes of the dg-enhancement of $D_{\mathrm{coh}}^b(X)$, given by $\bm{\EuScript{C}}_{X}.$ 
For instance, the endomorphisms of $\EQ$ form the differential
graded Lie algebra $\underline{\mathrm{End}}^\bullet_{\CX}(\EQ)$ \cite[\S2.2]{Wei2025}
$$
 \underline{\mathrm{End}}^{m}_{\CX}(\EQ):=
 \bigoplus_{p+r=m} A^{0,p}\bigl(X,\End^{r}D^\bullet\bigr),
 \hspace{3mm}\text{ and }\hspace{2mm} d_{\mathrm{End}}\varphi:=[\mathbb{E}'',\varphi],
$$
where the bracket is the commutator for the total grading.
Flatness gives $d_{\mathrm{End}}^2=0$. More generally, by \eqref{eqn:CohesiveCohomSpaces},
$$
 H^m\underline{\mathrm{Hom}}^{\bullet}_{\CX}(\EQ,\FQ)
 \simeq\Hom_{D_{\mathrm{coh}}^b(X)}\bigl(B(\EQ),B(\FQ)[m]\bigr).
$$
Thus the \textit{connecting morphism}
\begin{equation}
    \label{eqn: ConnectingMorphisms}
 \mathscr{H}^j(\mathscr{F})[-j]\longrightarrow
              (\tau_{\leq j-1}\mathscr{F})[1]
\end{equation}
can be represented by a closed morphism of total degree one as in \eqref{eq:hym-cocycle}.
Starting with the lowest nonzero cohomology sheaf, we realize the
successive truncation triangles by cones. At the $j$th step a
component from degree $j$ to degree $k<j$ has exterior degree
$1+j-k\geq2$ by \eqref{eq:hym-exterior-degree}. Hence the connecting morphisms enter only through the
$v_q$ with $q\geq2$. The fibre differential remains zero and the
operator in exterior degree one is the direct sum Dolbeault operator. The Hermitian--Einstein metrics on
the cohomology bundles then solve \eqref{eq:duyvii-hym} on a representative
of $\mathscr{F}$, even when $\mathscr{F}$ is nonformal. For a related
construction by spectral projection see
\cite[Thm.~8.21 and Prop.~8.22]{BShW2023}.

\subsection{Classification of objects admitting projectively flat HYM representatives}\label{sec:pf-main}
Let $n\geq2$. Fix a bounded graded holomorphic bundle
$V^\bullet:=\bigoplus_j V^j\ne0$ whose nonzero terms are
slope-polystable of a common slope. We consider all
$\mathscr{F}\in D_{\mathrm{coh}}^b(X)$ with
$\mathscr{H}^j(\mathscr{F})\simeq\mathscr{O}_X(V^j)$.
Let $V$ be the bundle obtained by forgetting the grading,
$R:=\operatorname{rk}V$ and $r:=\sum_j(-1)^j\operatorname{rk}V^j$.
Put
$$
 \Delta_\omega^+(\mathscr{F}):=\int_X
 \bigl(2Rc_2(V)-(R-1)c_1(V)^2\bigr)\wedge
 \frac{\omega^{n-2}}{(n-2)!}.
$$
By Thm.~\ref{thm:cohesive-PF}, projective flatness requires
$\Delta_\omega^+(\mathscr{F})=0$. Under this hypothesis,
\eqref{eq:BG-positive} shows that the direct sum $\nabla_V$ of the
Hermitian--Einstein connections has scalar curvature. Thus
$\End V$ is unitary flat.

Fix $x\in X$ and put $U^\bullet:=V_x^\bullet$ and
$G:=\overline{\operatorname{Hol}_x(\nabla_V)}$. By
Lem.~\ref{lem:duyPFharm} we may represent $\mathscr{F}$ on
$V^\bullet$ by
$$
 \mathbb{E}'':=\bar\partial_V+v,\hspace{3mm}
 v:=\sum_{q=2}^n v_q,\hspace{3mm}
 v_q\in\mathcal{H}^{0,q}(X,\End^{1-q}V^\bullet),\hspace{3mm}
 v^2=0 .
$$
Here $\mathcal{H}^{0,q}$ denotes the space of harmonic forms.
On the universal cover identify the fibres of $\End V$ by parallel
transport from a lift of $x$. Let $B^\bullet$ be the unital algebra
of scalar forms generated by the entries of all harmonic
$\End V$-valued $(0,p)$-forms pulled back to the cover.
This finite-dimensional algebra carries the $G$-action of
\eqref{eq:duyPFinv}. Let $I(v)\subset B^\bullet$ be the homogeneous
ideal generated by the entries of the lifted $v_q$.

Put $B^+:=\bigoplus_{p>0}B^p$. For a homogeneous ideal
$I\subseteq\bigoplus_{q\geq2}B^q$ write
$$
 W_q(I):=\bigl((I/B^+I)^q\bigr)^\vee,\hspace{4mm}
 W(I):=\bigoplus_{q\geq2}W_q(I),
$$
placing $W_q(I)$ in degree $1-q$.

\begin{theorem}[cf.~Thms.~\ref{thm:cohesive-PF}, \ref{thm:duyPFexterior}
and~\ref{thm:duyPFlinear}]\label{thm:pf-main}
\mainstatement{\ProjectiveFlatnessStatement}{%
Suppose $\Delta_\omega^+(\mathscr{F})=0$. For the fixed cohomology
bundles $V^j$, the assignment $\mathscr{F}\mapsto I(v)$ induces a
bijection between the isomorphism classes of objects admitting a
projectively flat HYM representative for a pure graded metric and
the $G$-invariant homogeneous ideals
$I\subseteq\bigoplus_{q\geq2}B^q$ satisfying the following conditions.
\begin{enumerate}
\item $W_q(I)=0$ for odd $q$.
\item There is a finite-dimensional graded continuous $G$-module
$K^\bullet$ such that
$$
 U^\bullet\simeq\Lambda^\bullet W(I)\otimes K^\bullet
 \quad\text{as graded }G\text{-modules}.
$$
\end{enumerate}
The zero ideal corresponds to the formal object
$\bigoplus_j\mathscr{O}_X(V^j)[-j]$. If $r\ne0$, this is the only
isomorphism class.%
}
\end{theorem}

The exterior algebra arises from the curvature equations.
For a projectively flat solution the odd components $v_q$ with
$q\geq3$ vanish. The transported coefficients of the even components
anticommute and act by exterior multiplication
(Thm.~\ref{thm:duyPFexterior}). We prove Thm.~\ref{thm:pf-main}
in \S\ref{subsec:duyPFideal}.

For a given $\mathscr{F}$, the ideal $I:=I(v)$ may satisfy both
conditions of Thm.~\ref{thm:pf-main} without $\mathscr{F}$ admitting
a projectively flat HYM representative. Choose a graded
$G$-equivariant section of $I\to I/B^+I$ and let $\beta_i$ be the
lifts of a homogeneous basis. Write $S_i$ for the dual basis of
$W(I)$ and $L_{S_i}$ for exterior multiplication by $S_i$.
By Thm.~\ref{thm:duyPFlinear} the remaining condition is that
the linear equation \eqref{eq:duyPFlinear}
$$
 fv=\Bigl(\sum_i\beta_i\otimes L_{S_i}\otimes
                 \mathrm{id}_{K^\bullet}\Bigr)f
$$
admit a $G$-invariant solution
$f\in B^\bullet\otimes\Hom^\bullet(U^\bullet,\Lambda^\bullet W(I)
\otimes K^\bullet)$ of total degree zero with $\det(f_0)\ne0$.
Here $f_0$ has exterior degree zero. In Ex.~\ref{ex:duy-torus}
we construct a family $\mathscr{F}_{a,b}$ on a complex three-torus
with fixed cohomology bundles, $I(v)$ and $v\bmod B^+I(v)$.
The determinant vanishes identically on the solution space precisely
when $a\ne b$.

On a K3 surface the nonformal objects admitting projectively flat HYM
representatives are precisely the finite nonempty direct sums of shifts
of a single nonsplit extension of $\mathscr{L}[-1]$ by $\mathscr{L}$
for a holomorphic line bundle $\mathscr{L}$
(Cor.~\ref{cor:duyPFKthree}).

The action of based spheres can recover connecting morphisms
even when every loop acts trivially on cohomology. To see this we
use the higher holonomy of projectively flat graded connections
\cite[Thm.~5.2.11]{Antweiler} in \S\ref{sec:duy-antweiler} (Defs.~\ref{def:graded-curvature} and~\ref{def:higher-representation}).
For $n\ge2$, a nonzero object $\mathscr{F}$ admitting an HYM
representative is induced by a graded connection of curvature
$\alpha\,\mathrm{id}$ for some closed $(1,1)$-form $\alpha$ if and
only if $\Delta_\omega^+(\mathscr{F})=0$
(Prop.~\ref{prop:duy-antweiler}). For the two-term objects
\eqref{eq:duyPFmatrix} on a K3 surface, every loop acts trivially
on the fibre cohomology of the flat lift in
Prop.~\ref{prop:duy-spheres}, whereas a based sphere acts
by its $\beta$-period times the connecting matrix $T$. For a sphere
of nonzero $\beta$-period, $\mathscr{F}_T$ admits a projectively flat
HYM representative precisely when this operator is zero or an
isomorphism.

If $\mathscr{F}$ admits a scalar HYM representative, so does every
nonzero standard truncation, with the same $\lambda$
(Prop.~\ref{prop:scalar-cuts}). Suppose now
that $\mathscr{F}$ is nonformal and admits a projectively flat HYM
representative.
Its virtual rank must vanish. Removing either the highest or
the lowest nonzero cohomology sheaf therefore leaves an object
of nonzero virtual rank. Thm.~\ref{thm:pf-cuts} shows that if at least three
cohomology sheaves are nonzero, each of these two truncations
has a nonzero connecting class. Hence neither admits a
projectively flat HYM representative.

\subsection{Projective flatness and Bridgeland stability}
The scalar equation alone cannot imply Bridgeland semistability.
Indeed, $\mathscr{O}_X\oplus\mathscr{O}_X[1]$ has a flat representative and zero
central charge for every stability condition.

On a smooth projective surface with hyperplane class $H_X:=[\omega]$
we characterize projective flatness in the phase-one slice of Li's normalized
stability conditions \cite{Li2026,LLL}. For $a>a_0$ and $b\in\RR$
as in Thm.~\ref{thm:main-charge} below, let $\EQ\in\PC^{a,b}(1)$ have virtual rank
$-R<0$. Under \eqref{eqn:CohesiveESheaf} its Jordan--H\"older graded object has the form
$\mathscr{W}[1]\oplus\bigoplus_{\nu=1}^{\ell}\mathscr{O}_{x_\nu}$, where
$\mathscr{W}$ is a slope-polystable bundle of rank $R$. For its
Hermitian--Einstein connection, with trace-free curvature $F_W^\circ$,
we obtain from \eqref{eq:BG-phase-one}
$$
 \Delta_\omega(\EQ)
 :=\int_X\bigl(c_1(\EQ)^2+2R\,\ch_2(\EQ)\bigr)
 =\frac{R}{4\pi^2}\|F_W^\circ\|_{L^2}^2+2R\ell .
$$
Consequently, by Thm.~\ref{thm:BG-phase-one}, in this slice and rank range, $B(\EQ)$ admits
a projectively flat HYM representative if and only if $\EQ$ is
Bridgeland polystable and $\Delta_\omega(\EQ)=0$.

\subsubsection{Main Setup}\label{setup:main}
Here and throughout, we refer to the following geometric hypotheses
as the \emph{Algebraizable Assumptions}.
Let $X:=Y^{\mathrm{an}}$ with $Y$ a smooth projective variety over $\mathbb{C}$
and let $\CX$ be the dg category of perfect cohesive modules on $X$.
Block's theorem \cite[Thm.~4.3]{Block2010} and GAGA
\cite{Serre1956,Hall2023} give exact equivalences of triangulated categories
$$
 B\colon \HC\xrightarrow{\sim}D_{\mathrm{coh}}^b(X),
 \hspace{3mm}\text{ and }\hspace{2mm}
 G\colon D_{\mathrm{Coh}}^b(Y)\xrightarrow{\sim}D_{\mathrm{coh}}^b(X).
$$
Set
\begin{equation}
    \label{eqn: Alpha}
 \alpha:=G^{-1}\circ B\colon\HC\xrightarrow{\sim}D_{\mathrm{coh}}^b(Y).
\end{equation}
\subsubsection{Numerical results}\label{sec:numerical-results}
Within the \hyperref[setup:main]{Main~Setup}, we obtain a stability
condition on $\HC$ by fixing a stability structure $\sigma_Y:=(Z_Y,\PY)$
on $D_{\mathrm{coh}}^b(Y)$ and transporting it along $\alpha$ (Prop.~\ref{prop:TransportedStab}). We write
$$
 \sC:=(\ZC,\PC),\hspace{3mm}
 \ZC:=Z_Y\circ K_0(\alpha),\hspace{3mm}\text{ and }\hspace{2mm}
 \PC(\phi):=\alpha^{-1}\bigl(\PY(\phi)\bigr).
$$
We denote the Harder--Narasimhan mass by $m_{\sC}$ (Def.~\ref{def:slicing-mass}).

\begin{theorem}[cf.~Prop.~\ref{prop:mass} and Thm.~\ref{thm:full-support}]\label{thm:main-mass}
\mainstatement{\MassHomStatement}{%
Let $H_Y$ be the class of an ample line bundle on $Y$ and
$\sigma_Y\in\Stab^\dagger_{H_Y}(D_{\mathrm{coh}}^b(Y))$. For each $\AQ\in\HC$
there is a constant $C_{\AQ,\sC}>0$ such that, for every $\FQ\in\HC$,
$$
 \dim_{\CC}H^0\underline{\mathrm{Hom}}^{\bullet}_{\CX}(\AQ,\FQ)
       \leq C_{\AQ,\sC}\,m_{\sC}(\FQ).
$$
Moreover, $\sC$ satisfies the support property with respect to
$K_{\mathrm{num}}(\HC)$.%
}
\end{theorem}

Here $\Stab^\dagger_{H_Y}$ is the distinguished component of
\cite[Def.~6.4]{LLL}. The two assertions follow by transport from
\cite[Thm.~7.5]{LLL} and \cite[Cor.~2.3]{Cheng2026},
respectively (see Prop.~\ref{prop:mass} and Thm.~\ref{thm:full-support}). For smooth projective $Y$, the corresponding bound for the sum over
all degrees follows
from \cite[Prop.~2.13(2)]{HLR}, which bounds the total dimension
of the Ext groups by a constant times the product of the two masses.
In Prop.~\ref{prop:graded} and Cor.~\ref{cor:component} we give a direct proof for this family, beginning with the
twists of $\mathscr{O}_Y$. Namely, the stronger estimate holds
$$
\sum_{j\in\ZZ}\dim_{\CC}H^j\underline{\mathrm{Hom}}^{\bullet}_{\CX}(\AQ,\FQ)
 \le C_{\AQ,\sC}\,m_{\sC}(\FQ)
$$
by computing the bound first for the twists of $\mathscr{O}_Y$ and then for an
arbitrary cohesive module $\AQ$ cf.~\S\ref{sec:central-charge}.

\begin{theorem}\label{thm:main-charge}
\mainstatement{\CentralChargeStatement}{%
Let $\iota\colon Y\hookrightarrow\PP^N$ be a closed embedding, $N\geq1$,
$H_X:=c_1(\iota_{\mathrm{an}}^*\OO(1))$ and $N_X:=(N_{Y/\PP^N})^{\mathrm{an}}$.
For $a>a_0$ as in \cite[Thm.~6.2]{LLL} and $b\in\RR$, the normalized
central charge is
$$
 \ZLi(\EQ)=-\int_X e^{-(b+ia)H_X}
                  \ch_{\BC}(\EQ)\,\td_{\BC}(N_X)^{-1}.
$$
It is determined by the $\dim Y+1$ integers
$\chi_{\CX}(\alpha^{-1}\mathscr{O}_Y(-m),\EQ)$, $0\leq m\leq\dim Y$.%
}
\end{theorem}
For the recovery from the Euler characteristics see \eqref{eq:Hilbert} and \eqref{eq:coefficients}.
In \eqref{eqn:Gamma} we express this charge as a polynomial in $a$,
$$
 \ZLi(\EQ)=-\sum_{k=0}^n(-ia)^{n-k}\Gamma^N_{k,H_X,b}(\EQ).
$$
These results are discussed in the larger context of \textit{categorical K\"ahler geometry} \cite{HKKP}, where the mass measure of a metrized object
determines its central charge. Taking the trace norm of the density in Def.~\ref{def:trace-density} (before integration
in \eqref{eq:PF-trace-BPS}), gives an upper bound for the absolute value
of the central charge. We prove that no constant multiple of this
trace norm bounds the Harder--Narasimhan mass in general. On a
polarized abelian surface we construct projectively flat
representatives indexed by $k\geq1$ with trace norm $O(k)$ and
$\dim\Hom(\mathscr{O}_X,B(\EQ_k))$ of order $k^2$
(Prop.~\ref{prop:no-trace-mass-hom}). The assertion follows
from Thm.~\ref{thm:main-mass}.

\subsection{Organization}\label{sec:organization}
The proof of Thm.~\ref{thm:pf-main} uses the conventions of
\S\ref{sec:derived-notation} and the description of cohesive modules
in \S\S\ref{sec:cohesive-modules}--\ref{sec:metrizations}.
In \S\ref{sec:hym} we first prove the scalar correspondence
(Thm.~\ref{thm:derived-duy}). We then derive the curvature equations
in \S\ref{sec:full-cohesive-curvature} and study their behaviour
under standard truncation in \S\ref{sec:v5-cuts}.
In \S\ref{subsec:duyPFextensions} we identify the action of the
higher components with exterior multiplication and prove
Thm.~\ref{thm:pf-main}. For the two-term objects
\eqref{eq:duyPFmatrix} on a K3 surface, we recover the connecting
matrix from the action of a based sphere of nonzero period
in \S\ref{sec:duy-spheres}. Props.~\ref{prop:duy-zero-cy} and~\ref{prop:duy-cy-test}
give the pairing on the shifted tangent bundle and the corresponding
tests for the scalar equation and projective flatness.
In \S\ref{sec:phase-metrized} we compare
the common slope in Thm.~\ref{thm:derived-duy} with the single
real phase required for harmonicity in \cite[\S4.1]{HKKP}. We then
use the stability condition of Prop.~\ref{prop:TransportedStab}
to show that the trace norm fails to bound the Harder--Narasimhan
mass even for projectively flat representatives.
Section~\ref{sec:gieseker} applies
Xu's fixed-ray theorem \cite[Thm.~1.1]{Xu2026}.
For a nonzero object admitting a projectively flat HYM representative
with a pure graded metric, Cor.~\ref{cor:duyg-tower} identifies
the standard truncation tower, with zero factors omitted, with the
Harder--Narasimhan filtration sufficiently far along the rays of
Cor.~\ref{cor:duyg-ray}.

\subsection{Acknowledgments}\label{sec:acknowledgments}
J.K. would like to thank Pengfei Huang for useful discussions and for inviting him for a research visit to Nanjing University, where
part of this work was carried out. He is also grateful to Yuuji Tanaka and Chunkai Xu for numerous helpful discussions and explanations.
A.S. acknowledges support by grants from Beijing
Institute of Mathematical Sciences and Applications (BIMSA), the Beijing
NSF BJNSF-IS24005, and the China National Science Foundation (NSFC)
NSFC-RFIS program W2432008. He would also like to thank China’s National
Program of Overseas High Level Talent for generous support. Finally, he would
like to thank the NSF AI Institute for Artificial Intelligence and Fundamental
Interactions at Massachusetts Institute of Technology (MIT) which is funded
by the US NSF grant under Cooperative Agreement PHY-2019786.

\subsection{AI Disclosure}\label{sec:ai-disclosure}
The main theoretical results of this paper were obtained without AI
assistance and were presented in part by the first two authors during the
2026 International Congress of Basic Science at BIMSA. 
ChatGPT was mainly used to search the literature and improve exposition, but was also employed to check mathematical arguments and
look for counterexamples, which naturally lead to finding some actual examples of the main results.

\section{Derived categories and stability structures}\label{sec:absolute}
We fix our conventions for truncations and stability and recall how
Cheng deduces the support property on the full numerical lattice
from a mass-Hom bound (Thm.~\ref{thm:full-support}).

\subsection{Derived categories and torsion pairs}\label{sec:derived-notation}
We fix the sign of the connecting morphism used to construct an HYM
representative in Prop.~\ref{prop:hym-existence}. We also specify
the tilt used in Thm.~\ref{thm:BG-phase-one}.

On a complex manifold $X$, the category $D_{\mathrm{coh}}^b(X)$ is the
full subcategory of $D^b(\mathrm{Mod}\,\mathscr{O}_X)$ consisting of objects
with coherent cohomology sheaves. We distinguish $\mathscr{H}^j(\mathscr{F})$
from $H^p(X,\mathscr{H}^j(\mathscr{F}))$. In the Dolbeault resolution of a
complex of holomorphic bundles, a $(0,p)$-form of internal degree $j$
has degree $p+j$ and the total differential is
$\bar\partial+(-1)^p d$ on that summand.

\subsubsection{Cones and connecting morphisms}
For a chain map $u:A^\bullet\to B^\bullet$ between complexes of $k$-vector spaces, put
$$
 \operatorname{Cone}(u)^i:=B^i\oplus A^{i+1},\hspace{3mm}
 d_{\operatorname{Cone}(u)}:=
 \begin{pmatrix}d_B&u\\0&-d_A\end{pmatrix},\hspace{3mm}\text{ and }\hspace{2mm}
 p(y,x):=x .
$$
Write distinguished triangles
$A^\bullet\xrightarrow{u}B^\bullet\to\operatorname{Cone}(u)
\xrightarrow{-p}A^\bullet[1]$ (see e.g, \cite[\href{https://stacks.math.columbia.edu/tag/014D}{Tag 014D}]{stacks-project}
and \cite[\href{https://stacks.math.columbia.edu/tag/014P}{Tag 014P}]{stacks-project}).
For short exact sequences
$0\to A^\bullet\xrightarrow{u}B^\bullet\xrightarrow{v}C^\bullet\to0$,
the map $\rho(y,x):=v(y)$ from $\operatorname{Cone}(u)$ to $C^\bullet$
has contractible kernel $\operatorname{Cone}(\mathrm{id}_{A^\bullet})$.
Thus the connecting morphism is $-p\rho^{-1}$.
For a graded splitting $\sigma$ of $v$ write $u\xi=d_B\sigma-\sigma d_C$.
Then $d_A\xi+\xi d_C=0$ and $c\mapsto(\sigma c,-\xi c)$ is a chain
section of $\rho$. In particular,
\begin{equation}\label{eq:split-boundary}
 d_B=\begin{pmatrix}d_A&\xi\\0&d_C\end{pmatrix}
 \quad\Longrightarrow\quad
 \partial=[\xi]\in\Hom_{D^b(\mathcal{A})}(C^\bullet,A^\bullet[1]).
\end{equation}
Changing $\sigma$ by $u h$ changes $\xi$ by $d_Ah-hd_C$.

\subsubsection{Standard truncations}
For convenience, we recall some standard homological algebra.
\begin{definition}\label{def:standard-truncations}
For a complex $C^\bullet$ and $j\in\mathbb{Z}$, the \textit{standard truncations} $\tau_{\le j}C$
and $\tau_{\ge j}C$ have terms $\ker d^j$ and $\operatorname{coker}d^{j-1}$
in degree $j$, respectively.
\end{definition}
In degrees $j-1,j$ we have
$$
 \tau_{\le j}C/\tau_{\le j-1}C
   \simeq [\im d^{j-1}\hookrightarrow\ker d^j]
   \xrightarrow{\ \sim\ } H^j(C)[-j].
$$
The quotient map gives \eqref{eq:truncation-intro}. For every morphism
$f:C\to C'$ in the derived category the resulting diagram is functorial
\cite[\href{https://stacks.math.columbia.edu/tag/08J5}{Tag 08J5}]{stacks-project}.
\begin{equation}\label{eq:trunc-naturality}
\begin{tikzcd}[column sep=2.15em,row sep=2.6em]
 \tau_{\le j-1} C\ar[r]\ar[d,"\tau_{\le j-1}f"']&
 \tau_{\le j} C\ar[r]\ar[d,"\tau_{\le j}f"']&
 H^j(C)[-j]\ar[r,"\delta_j(C)"]\ar[d,"{H^j(f)[-j]}"']&
 (\tau_{\le j-1} C)[1]\ar[d,"{(\tau_{\le j-1}f)[1]}"]\\
 \tau_{\le j-1} C'\ar[r]&\tau_{\le j} C'\ar[r]&
 H^j(C')[-j]\ar[r,"\delta_j(C')"']&(\tau_{\le j-1} C')[1].
\end{tikzcd}
\end{equation}
\begin{definition}\label{def:formal}
An object $C$ is said to be \emph{formal} if $C\simeq\bigoplus_j H^j(C)[-j]$ is an isomorphism.
\end{definition}
Given a formal object, in the direct sum all the truncation triangles are split. Therefore
\eqref{eq:trunc-naturality} gives that $\delta_j(C)=0$ for every $j$.
Conversely, if all $\delta_j(C)$ vanish, successive splittings of
\eqref{eq:truncation-intro} give such an isomorphism.
\begin{remark}
Not every object is formal. In the abelian surface example of
\S\ref{sec:intro}, we have $\delta_1(\mathscr{F}_\xi)=\xi$, so
$\mathscr{F}_\xi$ is formal precisely when $\xi=0$.

A sufficient condition for every object of a triangulated category
$\mathcal{D}$ to be formal is that the given bounded $t$-structure
be hereditary, i.e.\ that $\Hom_{\mathcal{D}}(A,B[q])=0$ for all
$A,B$ in the heart and $q\geq2$ \cite[Lem.~2.1]{ChenRingel2018}.
For $D^b(\mathcal{A})$ with its standard $t$-structure this is
equivalent to the abelian category $\mathcal{A}$ being hereditary
\cite[\S1.6]{Krause2007}. In particular, for a smooth projective
curve $C$, the category $\Coh(C)$ has homological dimension one.
Thus every object of $D_{\mathrm{coh}}^b(C)$ is formal
\cite[Cor.~3.15]{Huybrechts2006}, and the same holds in
$D_{\mathrm{coh}}^b(C^{\mathrm{an}})$ by GAGA \cite{Serre1956,Hall2023}.
\end{remark}
The following splitting criterion is standard but useful for several arguments below, so is recalled explicitly.
\begin{lemma}\label{lem:amplitude-split}
Let $C\in D^b(\mathcal{A})$. If
$\Ext_{\mathcal{A}}^{j-i+1}(H^j(C),H^i(C))=0$ for every $i<j$,
then $C$ is formal.
\end{lemma}
\begin{proof}
Once $\tau_{\le j-1}C$ is split, the class $\delta_j(C)$ lies in
$$
 \Hom\bigl(H^j(C)[-j],(\tau_{\le j-1}C)[1]\bigr)
 \simeq\bigoplus_{i<j}\Ext_{\mathcal{A}}^{j-i+1}(H^j(C),H^i(C))=0 .
$$
The triangle splits. Boundedness gives the induction, starting with
the lowest nonzero cohomology object. For cohomology sheaves that are
finite sums of one sheaf compare \cite[Lem.~2.11]{Gammelgaard}.
\end{proof}

\subsubsection{Torsion pairs and the tilted heart}
\begin{definition}\label{def:tilted-heart}
A torsion pair $(\mathcal{T},\mathcal{F})$ in $\mathcal{A}$ satisfies
$\Hom(\mathcal{T},\mathcal{F})=0$, and each $M\in\mathcal{A}$ has a
functorial exact sequence $0\to T_M\to M\to F_M\to0$ with
$T_M\in\mathcal{T}$ and $F_M\in\mathcal{F}$. We use the tilt in degrees $-1,0$ of
\cite[Ch.~I, \S2]{HRS} i.e.
$$
 \mathcal{A}^\sharp:=\langle\mathcal{F}[1],\mathcal{T}\rangle_{\mathrm{ex}}
 =\{C\in D^{[-1,0]}(\mathcal{A}): H^{-1}(C)\in\mathcal{F},\
                                  H^0(C)\in\mathcal{T}\}.
$$
Here the brackets denote extension closure, and $D^{[a,b]}$ denotes
the objects with cohomology concentrated in $[a,b]$.
\end{definition}
For
$C\in\mathcal{A}^\sharp$ the standard triangle
$H^{-1}(C)[1]\to C\to H^0(C)\to H^{-1}(C)[2]$ gives the exact sequence
$$
 0\longrightarrow H^{-1}(C)[1]\longrightarrow C
   \longrightarrow H^0(C)\longrightarrow0
   \hspace{3mm}\text{in }\mathcal{A}^\sharp .
$$

\subsection{Bridgeland stability}\label{sec:bridgeland}
Let $\mathcal{D}$ be a triangulated category.
\begin{definition}\label{def:slicing-mass}
A \textit{slicing} $\mathcal{P}$
consists of full additive subcategories $\mathcal{P}(\phi)$,
$\phi\in\mathbb{R}$, such that
$$
 \mathcal{P}(\phi+1)=\mathcal{P}(\phi)[1],\hspace{3mm}\text{ and }\hspace{2mm}
 \operatorname{Hom}(\mathcal{P}(\phi),\mathcal{P}(\psi))=0
 \quad(\phi>\psi),
$$
and every nonzero object $F$ has a finite Harder--Narasimhan
filtration by triangles with nonzero factors $A_j\in\mathcal{P}(\phi_j)$, $1\leq j\leq\ell$,
of strictly decreasing phases. A \textit{compatible central charge}
$Z\colon K_0(\mathcal{D})\to\mathbb{C}$ takes every nonzero object
of $\mathcal{P}(\phi)$ to $\mathbb{R}_{>0}e^{i\pi\phi}$. These objects
are semistable of phase $\phi$, and the simple ones are stable.
\end{definition}
We will write
$$
 \phi^+(F):=\phi_1,\hspace{3mm} \phi^-(F):=\phi_\ell,\hspace{3mm}
 m_\sigma(F):=\sum_j |Z(A_j)|,\hspace{3mm} \sigma:=(Z,\mathcal{P}),
$$
and we set $m_\sigma(0):=0$. The heart $\mathcal{P}((0,1])$ and $Z$ determine
the slicing \cite[Prop.~5.3]{Bridgeland2007}, and in what follows we will use locally finite slicings \cite[Def.~5.7]{Bridgeland2007}.
\begin{definition}\label{def:support}
For a class map $v\colon K_0(\mathcal{D})\to\Gamma$ to a finite-rank
lattice through which $Z$ factors, the \textit{support property} means: there exists a constant $C$ such that
$\|v(A)\|\leq C|Z(A)|$ for every semistable $A$, for some norm on
$\Gamma_{\mathbb{R}}$. When we do not require such a bound, then $\sigma=(Z,\mathcal{P})$ is a \textit{pre-stability condition}.
\end{definition}
\subsection{Stability on projective varieties}\label{sec:projective-stability}
In the \hyperref[setup:main]{Main~Setup}, choose an embedding
$\iota\colon Y\hookrightarrow\mathbb{P}^N$ and put
$H_Y:=c_1(\iota^*\mathscr{O}(1))$. We use Li's construction
\cite[Thm.~6.5]{Li2026} with the normalization of
\cite[Thm.~6.2]{LLL}. For $a>a_0$ and $b\in\mathbb{R}$, a sheaf
of length one has charge $-1$ and is stable of phase one. In \S\ref{sec:projective-charge}
we give the construction and compute the charge of a cohesive module.
The mass estimate applies throughout the component
$\operatorname{Stab}^{\dagger}_{H_Y}$ of \cite[Def.~6.4]{LLL}.
To pass from this estimate to the support property on the full
numerical group, we recall the argument of
\cite[Thm.~2.1]{Cheng2026}.
\subsubsection{Mass-Hom bounds}\label{sec:mass-bounds}
Let $X$ be a projective scheme over a field $\kk$. Write $D_{\mathrm{coh}}^b(X)$
for the bounded derived category of coherent sheaves and $\Dperf(X)$
for its subcategory of perfect complexes. \begin{remark}
    Of course, the distinction matters when $X$ is singular, but here and throughout, we always assume that $X$ is smooth.
\end{remark}  
The Euler pairing, which we recall is defined $\Kzero(\Dperf(X))\times\Kzero(D_{\mathrm{coh}}^b(X))$, is given by
$$
 \chi(A,F):=\sum_{j\in\ZZ}(-1)^j\dim_{\kk}\Hom(A,F[j]),
 \hspace{3mm} A\in\Dperf(X),\quad F\in D_{\mathrm{coh}}^b(X).
$$
Upon taking the quotient of the second factor by the right kernel gives the free
abelian group $\Knum(X)$ of finite rank \cite[Lem.~12.7]{BLM}.
For a numerical pre-stability condition $\sigma:=(Z,\Pc)$ we regard
$Z$ as a homomorphism on $\Knum(X)$, by precomposition with the
class map to the chosen lattice.

We use the perfect test objects of \cite[Def.~7.1]{LLL}
(cf.~\cite[Def.~2.7]{HLR}). Let us mention for completeness, that a \emph{mass-Hom bound} means
that for each $A\in\Dperf(X)$ there is a constant $C_A>0$ with
$$
 \dim_{\kk}\Hom(A,F)\le C_A m_\sigma(F)
 \hspace{3mm}(F\in D_{\mathrm{coh}}^b(X)).
$$
We recall Cheng's argument because the resulting quadratic form
will be transported to cohesive modules in \S\ref{sec:mass}.

\begin{theorem}[{\cite[Thm.~2.1]{Cheng2026}}]\label{thm:full-support}
If $\sigma$ admits a mass-Hom bound, it satisfies the support
property on the full lattice $\Knum(X)$.
\end{theorem}
\begin{proof}
Put $V:=\Knum(X)_{\RR}$. The Euler functionals of perfect complexes
span $V^\vee$ by the definition of the numerical quotient.
Choose a basis $\chi(A_i,-)$, $1\le i\le N$, and set
$
 \|u\|^2:=\sum_{i=1}^N\chi(A_i,u)^2 .
$
We seek a constant $C>0$ such that for every semistable $F$,
\begin{equation}\label{eq:support}
 \|[F]\|\le C|Z(F)|.
\end{equation}
A shift changes neither side, so take $F\in\Pc(\phi)$ with
$0<\phi\le1$. Fix $i$ and suppose $\Hom(A_i,F[j])\ne0$.
The phase bound for a nonzero morphism gives
\begin{equation}\label{eq:lower}
 j\ge\phi^-(A_i)-\phi\ge\phi^-(A_i)-1 .
\end{equation}
Let $\omega_X^\bullet$ be the dualizing complex for
$X\to\Spec\kk$. By proper duality and perfectness of $A_i$
\cite[\href{https://stacks.math.columbia.edu/tag/0AU3}{Tag 0AU3}]{stacks-project},
$$
 \Hom(A_i,F[j])^\vee\simeq\Hom(F,(A_i\otimes^{\mathbf{L}}\omega_X^\bullet)[-j]).
$$
Applying the phase bound to the right-hand side yields
\begin{equation}\label{eq:upper}
 j\le\phi^+(A_i\otimes^{\mathbf{L}}\omega_X^\bullet)-\phi
   <\phi^+(A_i\otimes^{\mathbf{L}}\omega_X^\bullet).
\end{equation}
Thus \eqref{eq:lower} and \eqref{eq:upper} confine the contributing
degrees to the fixed finite set
$$
 J_i:=\ZZ\cap\bigl[\phi^-(A_i)-1,\,
              \phi^+(A_i\otimes^{\mathbf{L}}\omega_X^\bullet)\bigr).
$$
Apply the mass-Hom bound to the finitely many objects $A_i[-j]$.
Since $m_\sigma(F)=|Z(F)|$, we obtain
$$
 |\chi(A_i,F)|\le \sum_{j\in J_i}\dim_{\kk}\Hom(A_i[-j],F)
 \le \left(\sum_{j\in J_i} C_{A_i[-j]}\right)|Z(F)|.
$$
Squaring and summing proves \eqref{eq:support} with
$C^2:=1+\sum_i(\sum_{j\in J_i} C_{A_i[-j]})^2$.
It follows that
$$
 Q(u):=C^2|Z(u)|^2-\|u\|^2
$$
is negative definite on $\ker Z$ and nonnegative on semistable
classes, as required \cite[Lem.~A.4]{BMS}.
\end{proof}

\begin{remark}[{\cite[Rem.~2.2]{Cheng2026}}]\label{rem:proper}
The same proof applies to proper schemes over $\kk$. Properness
suffices for duality. For finite generation of the numerical
lattice one uses Chow's lemma and the d\'evissage of
\cite[Lem.~12.7]{BLM}.
\end{remark}

\section{Stability conditions and mass-Hom bounds for cohesive modules}\label{sec:transport}
Assume now that we are in the \hyperref[setup:main]{Main~Setup}.
We transport numerical stability conditions from $D_{\mathrm{coh}}^b(Y)$ to
$\HC$ along $\alpha$, preserving Harder--Narasimhan filtrations and
masses (Prop.~\ref{prop:TransportedStab} and \eqref{eq:mass}).

\subsection{Cohesive modules}\label{sec:cohesive-modules}
The analytic description of perfect complexes recalled here and in
\S\S\ref{sec:cohesive-morphisms}--\ref{sec:metrizations} applies to any compact complex manifold $X$.
By the Koszul--Malgrange theorem \cite{KoszulMalgrange1958}, a
holomorphic structure on a smooth complex vector bundle is equivalent
to a flat $\bar\partial$-connection. Cohesive modules extend this
description to bounded complexes with coherent analytic cohomology
\cite{Block2010}, \cite[\S8.2]{ChuangHolsteinLazarev2021},
\cite[\S\S5--6]{BShW2023}. For coherent analytic sheaves see also
\cite{Pali2006}.
Let us write $\mathscr{A}_X^{0,\bullet}$ for the sheaf of smooth
$(0,\bullet)$-forms on $X.$
\begin{definition}\label{def:cohesive-module}
A \textit{cohesive module on $X$} is a pair $\EQ:=(E^\bullet,\mathbb{E}'')$ consisting of a bounded $\mathbb{Z}$-graded bundle whose sheaf of smooth sections is
a locally free graded $\mathscr{A}_X^{0,\bullet}$-module of finite
rank. The differential $\mathbb{E}''$ has total degree one, squares to zero,
and satisfies the following $\bar{\partial}$-Leibniz rule\footnote{Sometimes called a \textit{anti-holomorphic superconnection \cite{BShW2023}.}}
$$
 \mathbb{E}''(\alpha u)=\bar\partial\alpha\,u+
                 (-1)^p\alpha\,\mathbb{E}''u,\hspace{3mm}
                      \alpha\in\mathscr{A}_X^{0,p}.
$$
We denote smooth forms with values in a bundle $V$ by
$\mathscr{A}_X^{0,q}(V)$. The quotient by the submodule generated by positive exterior degrees
is the sheaf of smooth sections of a graded bundle $D^\bullet$,
called the diagonal bundle. A choice of splitting gives
$$
 \mathscr{C}_X^\infty(E^\bullet)\simeq\mathscr{A}_X^{0,\bullet}(D^\bullet),
 \hspace{3mm} \mathbb{E}'':=v_0+\nabla_D''+\sum_{q\ge2}v_q,\hspace{3mm}\text{ and }\hspace{2mm}
 (\mathbb{E}'')^2=0,
$$
where $v_q\in\Gamma(X,\mathscr{A}_X^{0,q}(\End^{1-q}D^\bullet))$ for
$q\ne1$ and $v_1:=\nabla_D''$ is a $(0,1)$-connection.
\end{definition}
The flatness equation is
a homotopy-coherent system of equations, whose first terms are given by 
\begin{equation}\label{eqn:SqZero2}
 \begin{cases}
 v_0^2=0,\\
 [\nabla_D'',v_0]=0,\\
 (\nabla_D'')^2+[v_0,v_2]=0,\\
 [\nabla_D'',v_2]+[v_0,v_3]=0,\\
 [\nabla_D'',v_3]+v_2\circ v_2+[v_0,v_4]=0,\\
 \vdots
 \end{cases}
\end{equation}
To the underlying $\mathbb{Z}$-graded object $E^{\bullet}$, we have an associated complex of sheaves of
$\mathscr{O}_X$-modules to be denoted $\mathscr{C}_X^\infty(E^\bullet)$.
For an open subset $U\subseteq X$ it is given by
\begin{equation}\label{eqn:CohesiveESheaf}
 (B\EQ)^r(U):=\mathscr{C}_X^\infty(E^r)(U)
 =C^\infty(U,E^r|_U)
 \simeq\bigoplus_{p+j=r}\mathscr{A}_X^{0,p}(D^j)(U),\hspace{3mm}\text{ and }\hspace{2mm} d:=\mathbb{E}'' .
\end{equation}
The natural $\mathscr{O}_X$-module structure is induced by multiplication
by holomorphic functions.

\begin{theorem}[{\cite[Lem.~4.5]{Block2010}, \cite[Thms.~5.3 and~5.7]{BShW2023}}]
\label{thm:cohesive-local-normal-form}
Let $\EQ:=(E^\bullet,\mathbb{E}'')$ be a cohesive module on $X$.
For every $x\in X$, there is an open neighbourhood $U$ of $x$, a bounded
complex of holomorphic vector bundles $(D^\bullet|_U,v_0)$, and a gauge
equivalence
\begin{equation}\label{eqn:NoncanonSplitBody}
 \EQ|_U\simeq
 \big(\mathscr{A}_U^{0,\bullet}(D^\bullet|_U),\,
                    v_0+\nabla_D''\big),
\end{equation}
where $\nabla_D''$ defines a holomorphic structure on $D^\bullet|_U$ and
$(\nabla_D'')^2=0$, $(\nabla_D'')v_0=v_0\nabla_D''$ with $v_0$ acting coefficientwise in this last identity.
In particular, the cohomology sheaves
$\mathscr{H}^j_{\EQ}:=\mathscr{H}^j(B\EQ)$ of \eqref{eqn:CohesiveESheaf}
are coherent analytic sheaves.
\end{theorem}
The Dolbeault operator in \eqref{eqn:NoncanonSplitBody} is obtained after the local
gauge transformation. The original $(0,1)$-connection
$\nabla_D''$ in \eqref{eqn:SqZero2} need not be integrable.

The first few differentials with respect to the diagonal splitting,
before the gauge equivalence \eqref{eqn:NoncanonSplitBody}, are given by
\begin{equation}\label{eqqn:CohesiveStructureDiagram}
\begin{tikzcd}[column sep=5.2em,row sep=2.6em]
 \mathscr{A}_X^{0,2}(D^{-2}) \arrow[r,"v_0"]
 &\mathscr{A}_X^{0,2}(D^{-1}) \arrow[r,"v_0"]
 &\mathscr{A}_X^{0,2}(D^0)\arrow[r,"v_0"]&\cdots\\
 \mathscr{A}_X^{0,1}(D^{-2}) \arrow[u,"\nabla_D''"]\arrow[r,"v_0",pos=.80]
 &\mathscr{A}_X^{0,1}(D^{-1})\arrow[u,"\nabla_D''"]\arrow[r,"v_0",pos=.80]
 &\mathscr{A}_X^{0,1}(D^0)\arrow[u,"\nabla_D''"]\arrow[r,"v_0"]&\cdots\\
 \mathscr{A}_X^{0,0}(D^{-2})\arrow[u,"\nabla_D''"']\arrow[r,"v_0"]
 &\mathscr{A}_X^{0,0}(D^{-1})\arrow[u,"\nabla_D''"']\arrow[r,"v_0"]
     \arrow[uul,crossing over,"v_2" description,pos=.32]
 &\mathscr{A}_X^{0,0}(D^0)\arrow[u,"\nabla_D''"']\arrow[r,"v_0"]
     \arrow[uul,crossing over,"v_2" description,pos=.32]&\cdots
\end{tikzcd}
\end{equation}
Here $v_2$ has bidegree $(2,-1)$. In the local normal form
\eqref{eqn:NoncanonSplitBody} the diagonal arrows vanish.

\subsection{Cohesive morphism groups}\label{sec:cohesive-morphisms}
Cohesive modules on $X$ form a dg-category $\CX$. For background and explanations, we refer to \cite{Keller1994} and \cite{Toen2007}.

Consider two cohesive modules
$\EQ:=(E^\bullet,\mathbb{E}'')$ and $\FQ:=(F^\bullet,\mathbb{F}'')$,
with diagonal bundles $D^\bullet_{\EQ}$ and $D^\bullet_{\FQ}$, respectively.
The degree $r$ term of the global dg morphism complex is
$$
 \underline{\mathrm{Hom}}^{r}_{\CX}(\EQ,\FQ)
:=\bigoplus_{p\ge0}\Gamma\!\left(X,\mathscr{A}_X^{0,p}
  \bigl(\Hom^{r-p}(D_{\EQ}^\bullet,D_{\FQ}^\bullet)\bigr)\right).
$$
With the total Koszul convention the differential of a homogeneous
morphism $f$ of total degree $r$ is
$$
 \dHom f:=\mathbb{F}''\circ f-(-1)^r f\circ\mathbb{E}'',\hspace{3mm}\text{ and }\hspace{2mm}
 \dHom^2 f=(\mathbb{F}'')^2f-f(\mathbb{E}'')^2=0.
$$

The shift in the cohesive dg category and the equivalences $B,G$ give,
for every $k\in\ZZ$,
\begin{equation}\label{eqn:CohesiveCohomSpaces}
 \begin{aligned}
 H^k\underline{\mathrm{Hom}}^{\bullet}_{\CX}(\EQ,\FQ)
 &\simeq\Hom_{\HC}(\EQ,\FQ[k])\\
 &\simeq\Hom_{D_{\mathrm{coh}}^b(X)}(B\EQ,B\FQ[k])\\
 &\simeq\Hom_{D_{\mathrm{coh}}^b(Y)}(\alpha\EQ,(\alpha\FQ)[k]).
 \end{aligned}
\end{equation}
Only the last identification in \eqref{eqn:CohesiveCohomSpaces}
requires the \hyperref[setup:main]{Main~Setup}.
\begin{definition}\label{def:weak-equivalence}
A \textit{weak equivalence of cohesive modules} is a closed morphism of degree zero inducing
a quasi-isomorphism of the underlying complexes of $\mathscr{O}_X$-modules in
\eqref{eqn:CohesiveESheaf}; equivalently,  an isomorphism in
$D_{\mathrm{coh}}^b(X)$.
\end{definition}
By full faithfulness this is equivalent to
invertibility in the homotopy category, that is, to the existence of
a closed inverse up to homotopy. Equivalently, the exterior-degree-zero
map is a quasi-isomorphism of the underlying complexes of smooth
modules \cite[Prop.~2.9]{Block2010}.

On $\mathscr{A}_X^{0,p}(\End^r D^\bullet)$ the endomorphism differential is
$$
 d_{\mathrm{End}}w:=[\mathbb{E}'',w]=\sum_{q\ge0}[v_q,w],\hspace{3mm}
 [v_q,w]:=v_qw-(-1)^{p+r}wv_q,\hspace{3mm}\text{ and }\hspace{2mm} v_1:=\nabla_D'' .
$$
Since $v_q$ has bidegree $(q,1-q)$, the component map is
$$
 [v_q,-]\colon\mathscr{A}_X^{0,p}(\End^r D^\bullet)
 \longrightarrow\mathscr{A}_X^{0,p+q}(\End^{r+1-q} D^\bullet).
$$
For $q=1$ this bracket is the covariant Dolbeault operator on
endomorphism-valued forms. For $0\leq q\leq2$ the arrows between
the terms of exterior degrees $0,1,2$ are
$$
\begin{tikzcd}[column sep=5.3em,row sep=3.3em]
 \mathscr{A}_X^{0,2}(\End^{r-1}D^\bullet)\arrow[r,"{[v_0,-]}"]
 &\mathscr{A}_X^{0,2}(\End^rD^\bullet)\arrow[r,"{[v_0,-]}"]
 &\mathscr{A}_X^{0,2}(\End^{r+1}D^\bullet)\\
 \mathscr{A}_X^{0,1}(\End^{r-1}D^\bullet)
    \arrow[u,"{[\nabla_D'',-]}"]\arrow[r,"{[v_0,-]}",pos=.84]
 &\mathscr{A}_X^{0,1}(\End^rD^\bullet)
    \arrow[u,"{[\nabla_D'',-]}"]\arrow[r,"{[v_0,-]}",pos=.84]
 &\mathscr{A}_X^{0,1}(\End^{r+1}D^\bullet)
    \arrow[u,"{[\nabla_D'',-]}"]\\
 \mathscr{A}_X^{0,0}(\End^{r-1}D^\bullet)
    \arrow[u,"{[\nabla_D'',-]}"']\arrow[r,"{[v_0,-]}"]
 &\mathscr{A}_X^{0,0}(\End^rD^\bullet)
    \arrow[u,"{[\nabla_D'',-]}"']\arrow[r,"{[v_0,-]}"]
    \arrow[uul,crossing over,"{[v_2,-]}" description,pos=.34]
 &\mathscr{A}_X^{0,0}(\End^{r+1}D^\bullet)
    \arrow[u,"{[\nabla_D'',-]}"']
    \arrow[uul,crossing over,"{[v_2,-]}" description,pos=.34]
\end{tikzcd}
$$
The path relations follow from $d_{\mathrm{End}}^2w=[(\mathbb{E}'')^2,w]=0$.
In exterior-degree increments $0,1,2$ they read
$$
 \begin{aligned}
 {}[v_0,[v_0,w]]&=0,\\
 {}[v_0,[\nabla_D'',w]]+[\nabla_D'',[v_0,w]]&=0,\\
 {}[\nabla_D'',[\,\nabla_D'',w]]+[v_0,[v_2,w]]+[v_2,[v_0,w]]&=0 .
 \end{aligned}
$$
In particular, the horizontal--vertical squares anticommute in the
total grading. The two paths involving $v_2$ account for the square
of the vertical operator.

Projection to exterior degrees $0,1,2$ gives the commutative square
$$
\begin{tikzcd}[column sep=4.5em,row sep=2.5em]
 \displaystyle\bigoplus_{p\ge0}\mathscr{A}_X^{0,p}(\End^{-1-p}D^\bullet)
    \arrow[r,"{d_{\mathrm{End}}}"]\arrow[d,"\operatorname{pr}_{\leq2}"']
 &\displaystyle\bigoplus_{p\ge0}\mathscr{A}_X^{0,p}(\End^{-p}D^\bullet)
    \arrow[d,"\operatorname{pr}_{\leq2}"]\\
 \displaystyle\bigoplus_{p=0}^2\mathscr{A}_X^{0,p}(\End^{-1-p}D^\bullet)
    \arrow[r,"{d_{\mathrm{End}}^{\leq2}}"']
 &\displaystyle\bigoplus_{p=0}^2\mathscr{A}_X^{0,p}(\End^{-p}D^\bullet).
\end{tikzcd}
$$
The lower map is induced since every $[v_q,-]$ raises exterior degree by
$q\ge0$. For the mass-Hom bound we take cohomology of the full global
morphism complex in \eqref{eqn:CohesiveCohomSpaces}.

\subsection{Metrizations of cohesive modules}\label{sec:metrizations}
Let $\bm{\EuScript{E}}:=(E^\bullet,\mathbb{E}'')$ be a cohesive module on $X$.
The diagonal bundle $D^\bullet$ is the quotient in $\S\ref{sec:cohesive-modules}$. By the \textit{diagonal splitting} of $\bm{\EuScript{E}}$ (see e.g, \cite{BShW2023}), we mean the (non-canonical)
 isomorphism of graded
$\mathscr{A}_X^{0,\bullet}$-modules
$
 \sigma:\mathscr{C}_X^\infty(E^\bullet)
       \xrightarrow{\ \sim\ }\mathscr{A}_X^{0,\bullet}(D^\bullet)
$
inducing the identity on the diagonal. As observed in \textit{loc.cit.}, such a splitting always exists since the quotient in each degree is a surjection of smooth vector bundles and one may choose smooth right inverses by taking orthogonal complements of the kernels
for auxiliary Hermitian metrics. Extending the right inverses
$\mathscr{A}_X^{0,\bullet}$-linearly gives $\sigma^{-1}$.
It is seen to be an isomorphism since it is an isomorphism modulo the nilpotent ideal of forms of
positive exterior degree.  

\begin{definition}\label{def:metrization}
A \emph{metrized cohesive module} is a triple
$(\bm{\EuScript{E}},\sigma,h)$, where $\sigma$ is a diagonal splitting and
$h:=\bigoplus_j h_j$ is a smooth Hermitian metric on $D^\bullet$ for which
the $D^j$ are mutually orthogonal. Thus $h$ is a pure graded metric in the
chosen splitting. We usually write $(\bm{\EuScript{E}},h)$.
A \emph{metrization} of a cohesive module $\bm{\EuScript{F}}$ consists of
such a triple and an isomorphism
$\bm{\EuScript{E}}\xrightarrow{\sim}\bm{\EuScript{F}}$
in $\operatorname{Ho}(\bm{\EuScript{C}}_X)$.
A metrization of $\mathscr{F}\in D_{\mathrm{coh}}^b(X)$ consists
of the same triple and an isomorphism
$\phi:B(\bm{\EuScript{E}})\xrightarrow{\sim}\mathscr{F}$
in $D_{\mathrm{coh}}^b(X)$.

Suppose that $(X,\omega)$ is compact K\"ahler. In the splitting $\sigma$
write $d:=v_0$ and $v_1:=\nabla_D''$ as in \eqref{eqn:SqZero2}.
Let $\nabla_h$ be the unique unitary connection with
$(0,1)$-part $\nabla_D''$, and let $d^{\dagger_h}$ be the fibrewise
adjoint of $d$. For $c_0,\lambda\in\mathbb{R}$, a metrization
$(\bm{\EuScript{E}},\sigma,h,\phi)$ of $\mathscr{F}$ is an
\emph{HYM representative} of $\mathscr{F}$ if
$$
 i\Lambda_\omega F_{\nabla_h}^{1,1}
       +c_0\big(dd^{\dagger_h}+d^{\dagger_h}d\big)
       =\lambda\operatorname{id}_{D^\bullet}.
$$

This agrees with Def.~\ref{def:hym-representative}. For a fixed $\bm{\EuScript{E}}$ and $\sigma$
the metrics vary in $\prod_j\Gamma(X,\operatorname{Herm}^+(D^j))$.
In the existence problem for $\mathscr{F}$ we allow
$\bm{\EuScript{E}}$ and $\sigma$ to vary as well.
\end{definition}
Given a metrization, we construct the formal $h$-adjoint of
$\mathbb{E}''$ in the splitting $\sigma$, following
\cite[\S\S4.4, 7.1]{BShW2023}. Extend $\mathbb{E}''$ to
$A^\bullet(X,D^\bullet)$ by the graded Leibniz rule over
$\bar\partial$. The \emph{exotic degree} on
$A^{p,q}(X,D^r)$ and $A^{p,q}(X,\End^rD^\bullet)$ is
$r+q-p$. We write $|s|$ for the total parity of $s$, which is also
its exotic degree modulo two.
We take $h$ conjugate linear in the first variable. For forms
$\alpha,\beta$ of exterior degrees $m,\ell$ and local sections
$u$ of $D^j$ and $v$ of $D^\bullet$, put
$$
 \alpha^*:=(-1)^{m(m+1)/2}\overline{\alpha},\hspace{3mm}
 h(\alpha u,\beta v):=(-1)^{j(m+\ell)}\alpha^*\wedge\beta\,h(u,v).
$$
For $T\in\End^rD^\bullet$ the Koszul rule gives
\begin{equation}\label{eq:chern-tensor-adjoint}
 (\alpha T)^{*_h}:=(-1)^{mr}\alpha^*T^{\dagger_h},\hspace{3mm}
 h((\alpha T)s,t)=h(s,(\alpha T)^{*_h}t).
\end{equation}

\begin{proposition}[{\cite[Prop.~2.17]{Qiang2016}, \cite[\S7.1]{BShW2023}}]\label{prop:chern-superconnection}
There is a unique $\partial$-superconnection $\mathbb{E}'_h$ of
exotic degree $-1$ on $D^\bullet$, taking sections to forms of type
$(\bullet,0)$, for which $\mathbb{A}_h:=\mathbb{E}''+\mathbb{E}'_h$
is unitary. Thus for homogeneous $s,t\in A^\bullet(X,D^\bullet)$,
\begin{equation}\label{eq:chern-unitary}
 (-1)^{|s|}d_Xh(s,t)=-h(\mathbb{A}_h s,t)+h(s,\mathbb{A}_h t).
\end{equation}
\end{proposition}
\begin{proof}
Write $\mathbb{E}''=\sum_q v_q$ as in Def.~\ref{def:cohesive-module}.
The metric determines the unique grading-preserving unitary connection
$\nabla_h:=\nabla_D''+\partial_h$ with $(0,1)$-part $\nabla_D''$.
Indeed, in a local smooth graded basis with metric matrix $H$, if
$\nabla_D''=\bar\partial+\Theta$, then
$\partial_h=\partial+H^{-1}(\partial H-\overline{\Theta}^{\,t}H)$.
Put
$$
 w_1:=\partial_h,\hspace{3mm} w_p:=v_{p,h}^*=v_p^{*_h}\quad(p\ne1),
 \hspace{3mm}\text{ and }\hspace{2mm}
 \mathbb{E}'_h:=\sum_{p=0}^n w_p .
$$
Here $w_0=d^{\dagger_h}$ and $w_p$ has internal degree $p-1$.
Thus $\mathbb{E}'_h$ has exotic degree $-1$ and satisfies the
graded Leibniz rule over $\partial$. Since
$(\bar\partial\alpha)^*=(-1)^{m+1}\partial(\alpha^*)$,
metric compatibility of $\nabla_h$ and \eqref{eq:chern-tensor-adjoint}
give
\begin{equation}\label{eq:chern-formal-adjoint}
 \begin{aligned}
 (-1)^{|s|}\partial h(s,t)
   &=-h(\mathbb{E}''s,t)+h(s,\mathbb{E}'_h t),\\
 (-1)^{|s|}\bar\partial h(s,t)
   &=-h(\mathbb{E}'_h s,t)+h(s,\mathbb{E}''t).
 \end{aligned}
\end{equation}
Indeed, the terms involving $v_p$ and $w_p$ cancel in each line
for $p\ne1$. Adding gives \eqref{eq:chern-unitary}.
The difference $C$ of two such $\partial$-superconnections is an
endomorphism-valued form satisfying $C^{*_h}=C$ by
\eqref{eq:chern-unitary}. Its exotic degree is $-1$ and that of
$C^{*_h}$ is $1$, so $C=0$.
\end{proof}

\begin{definition}\label{def:chern-superconnection}
We call $\mathbb{E}'_h$ the \emph{formal $h$-adjoint} of $\mathbb{E}''$,
$\mathbb{A}_h:=\mathbb{E}''+\mathbb{E}'_h$ the \emph{Chern superconnection}
and $\mathbb{F}_h:=\mathbb{A}_h^2=\tfrac12[\mathbb{A}_h,\mathbb{A}_h]$
its \emph{supercurvature}.
\end{definition}

\begin{lemma}[{\cite[Lem.~2.20]{Qiang2016}, \cite[\S7.2]{BShW2023}}]\label{lem:chern-supercurvature}
We have
$$
 (\mathbb{E}'_h)^2=0,\hspace{3mm}
 \mathbb{F}_h=[\mathbb{E}'',\mathbb{E}'_h],\hspace{3mm}
 \mathbb{F}_h^{*_h}=\mathbb{F}_h,\hspace{3mm}\text{ and }\hspace{2mm}
 [\mathbb{A}_h,\mathbb{F}_h]=0 .
$$
In particular, $\mathbb{F}_h$ has exotic degree zero and
$$
 \mathbb{F}_h^{p,q}=[v_q,w_p]\in A^{p,q}(X,\End^{p-q}D^\bullet),
 \hspace{3mm}\mathbb{F}_h^{0,0}=\Delta_h,\hspace{3mm}
 \mathbb{F}_h^{1,1}=F_{\nabla_h}^{1,1}.
$$
\end{lemma}
\begin{proof}
Apply $\partial$ to the first identity in \eqref{eq:chern-formal-adjoint}
and $d_X$ to \eqref{eq:chern-unitary}. The mixed terms cancel, giving
$$
 h(s,(\mathbb{E}'_h)^2t)=h((\mathbb{E}'')^2s,t)=0,\hspace{3mm}
 h(s,\mathbb{F}_h t)=h(\mathbb{F}_h s,t).
$$
By nondegeneracy, $(\mathbb{E}'_h)^2=0$ and
$\mathbb{F}_h^{*_h}=\mathbb{F}_h$. Expanding
$\mathbb{A}_h^2$ gives the mixed commutator and its $(p,q)$-components.
The Bianchi identity follows from $[\mathbb{A}_h,\mathbb{A}_h^2]=0$.
\end{proof}

The connection $\nabla_h$ is \emph{compatible} with $(D^\bullet,d)$
if $[\nabla_h,d]=0$ \cite[\S4]{BaumBott1972},
\cite[(4.2) and Rem.~4.2]{LarkangWulcan2022}. Since
$[\nabla_D'',d]=0$ by \eqref{eqn:SqZero2}, we have
$$
 [\nabla_h,d]=[\partial_h,d]=\mathbb{F}_h^{1,0}.
$$
Thus Thm.~\ref{thm:hym-parallelism} asserts in particular that
the scalar HYM equation forces compatibility.

\subsection{Transport of the stability structure}\label{sec:transport-stability}
We return to the \hyperref[setup:main]{Main~Setup}. Recall that a slicing
$\mathcal{P}$ satisfies $\mathcal{P}(\phi+1)=\mathcal{P}(\phi)[1]$
and $\Hom(\mathcal{P}(\phi),\mathcal{P}(\psi))=0$ for $\phi>\psi$.
Every nonzero object has a finite filtration by triangles with
nonzero factors $A_j\in\mathcal{P}(\phi_j)$ of strictly decreasing
phases. The charge satisfies $Z(A_j)\in\mathbb{R}_{>0}e^{i\pi\phi_j}$
and the mass is $\sum_j|Z(A_j)|$. The heart is the extension closure
$\mathcal{P}((0,1])$. It determines the slicing together with $Z$
\cite[Prop.~5.3]{Bridgeland2007}. For a class map $v$ the
support property is the existence of a constant $C>0$ such that
$\|v(A)\|\le C|Z(A)|$ for every semistable $A$.

Let $\sigma_Y:=(Z_Y,\PY)$ be a stability condition on $D_{\mathrm{Coh}}^b(Y)$ with
class map $\vY\colon K_0(Y)\to\Gamma$ and $Z_Y=Z_\Gamma\circ\vY$,
for a finite-rank free abelian group $\Gamma$ and a homomorphism
$Z_\Gamma\colon\Gamma\to\CC$. Assume $\vY$ factors through
$K_{\mathrm{num}}(Y)$ and that $\sigma_Y$ satisfies the support property
for this class map.

Define
\begin{equation}\label{eqn:TransportedNumLatticeCharges}
 \vC:=\vY\circ K_0(\alpha),\hspace{3mm}
 \ZC:=Z_\Gamma\circ\vC,\hspace{3mm}\text{ and }\hspace{2mm}
 \PC(\phi):=\alpha^{-1}(\PY(\phi)).
\end{equation}
The inverse image in \eqref{eqn:TransportedNumLatticeCharges} denotes
the full subcategory on objects carried into $\PY(\phi)$ by $\alpha$.

Following the strategy for transfer of stability structures along GAGA \cite{Serre1956}, as in \cite{KTY2026}, we have the following important result.
\begin{proposition}\label{prop:TransportedStab}
The pair $(\ZC,\PC)$ is a locally finite numerical Bridgeland stability
condition on $\HC$ satisfying the support property for $\vC$. Its heart is
$$
 \mathcal{A}_{\CX}:=\PC((0,1])=\alpha^{-1}(\PY((0,1])).
$$
If $\EQ$ and $\FQ$ are nonzero semistable cohesive modules of phases
$\phi_{\EQ}$ and $\phi_{\FQ}$, respectively, then for every $k\in\ZZ$,
$$
 \phi_{\EQ}>\phi_{\FQ}+k
 \quad\Longrightarrow\quad H^k\underline{\mathrm{Hom}}^{\bullet}_{\CX}(\EQ,\FQ)=0.
$$
In particular, if $\phi_{\EQ}>\phi_{\FQ}$, every closed degree-zero
morphism $\EQ\to\FQ$ is null-homotopic.
\end{proposition}

\begin{proof}
We verify each axiom of a Bridgeland stability structure in turn. First, we compute the charge under the equivalence $\alpha$
of \eqref{eqn: Alpha}.
Let $\EQ_1\to\EQ_2\to\EQ_3\to\EQ_1[1]$ be a distinguished triangle
in $\HC$. Since $\alpha$ is exact, we have
$$
 [\alpha\EQ_2]=[\alpha\EQ_1]+[\alpha\EQ_3],\hspace{3mm}\text{ and }\hspace{2mm}
 \ZC(\EQ_2)=\ZC(\EQ_1)+\ZC(\EQ_3).
$$
For $\EQ,\FQ\in\HC$, \eqref{eqn:CohesiveCohomSpaces} gives
$$
 \begin{aligned}
 \chi_{\CX}(\EQ,\FQ)
 &:=\sum_{j\in\ZZ}(-1)^j\dim_{\CC}H^j\underline{\mathrm{Hom}}^{\bullet}_{\CX}(\EQ,\FQ)\\
 &=\sum_{j\in\ZZ}(-1)^j
      \dim_{\CC}\Hom_{D_{\mathrm{coh}}^b(Y)}(\alpha\EQ,(\alpha\FQ)[j])
      \\
   &=\chi_Y(\alpha\EQ,\alpha\FQ).
 \end{aligned}
$$
Indeed, $\alpha\EQ$ is perfect since $Y$ is smooth, and properness
gives finite-dimensional cohomology for the bounded coherent complex
$(\alpha\EQ)^\vee\otimes^{\mathbf{L}}\alpha\FQ$. Applying
$\Hom_{\HC}(\AQ,-)$ to the triangle gives the exact sequence
$$
 \cdots\to\Hom(\AQ,\EQ_1[j])\to\Hom(\AQ,\EQ_2[j])
 \to\Hom(\AQ,\EQ_3[j])\to\Hom(\AQ,\EQ_1[j+1])\to\cdots .
$$
Taking alternating sums and arguing similarly with $\Hom_{\HC}(-,\AQ)$
gives additivity in both variables. Thus for all $u,x\in K_0(\HC)$,
$$
 \chi_{\CX}(u,x)=\chi_Y\bigl(K_0(\alpha)u,K_0(\alpha)x\bigr).
$$

Choose an exact quasi-inverse $\beta$ of $\alpha$. The natural
isomorphisms $\beta\alpha\simeq\mathrm{id}_{\HC}$ and
$\alpha\beta\simeq\mathrm{id}_{D_{\mathrm{coh}}^b(Y)}$ give
$$
 K_0(\beta)K_0(\alpha)=\mathrm{id}_{K_0(\HC)},\hspace{3mm}\text{ and }\hspace{2mm}
 K_0(\alpha)K_0(\beta)=\mathrm{id}_{K_0(Y)}.
$$
In particular, every $v\in K_0(Y)$ occurs as $K_0(\alpha)u$.
For the right kernels of the Euler pairings we obtain
$$
 \begin{aligned}
 x\in\ker\chi_{\CX}
 &\ \Longleftrightarrow\ \chi_{\CX}(u,x)=0
                           &&\text{for all }u\in K_0(\HC)\\
 &\ \Longleftrightarrow\ \chi_Y(K_0(\alpha)u,K_0(\alpha)x)=0
                           &&\text{for all }u\in K_0(\HC)\\
 &\ \Longleftrightarrow\ \chi_Y(v,K_0(\alpha)x)=0
                           &&\text{for all }v\in K_0(Y)\\
 &\ \Longleftrightarrow\ K_0(\alpha)x\in\ker\chi_Y .
 \end{aligned}
$$
Write $q_{\CX}$ and $q_Y$ for the quotient maps. Since
$K_0(\alpha)(\ker\chi_{\CX})=\ker\chi_Y$, we have an isomorphism
\begin{equation}\label{eq:numerical}
 \Knum(\alpha)\colon\Knum(\HC)\xrightarrow{\ \sim\ }\Knum(Y),
 \hspace{3mm} q_{\CX}(x)\longmapsto q_Y(K_0(\alpha)x),
\end{equation}
with inverse $\Knum(\beta)$. By hypothesis
$\vY=\vY^{\mathrm{num}}\circ q_Y$. Thus the diagram
$$
 \begin{tikzcd}[column sep=3.5em,row sep=2.1em]
 K_0(\HC) \arrow[r,"{K_0(\alpha)}","\sim"'] \arrow[d,"q_{\CX}"']
 & K_0(Y) \arrow[d,"q_Y"] \arrow[dr,"{\vY}"] & \\
 \Knum(\HC) \arrow[r,"{\Knum(\alpha)}" ,"\sim"']
 & \Knum(Y) \arrow[r,"{\vY^{\mathrm{num}}}"'] & \Gamma
 \arrow[r,"{Z_\Gamma}"'] & \CC
 \end{tikzcd}
$$
commutes, and both $\vC$ and $\ZC$ are numerical. Explicitly,
$$
 \vC=\vY^{\mathrm{num}}\circ\Knum(\alpha)\circ q_{\CX},
 \hspace{3mm}\text{ and }\hspace{2mm} \ZC=Z_\Gamma\circ\vY^{\mathrm{num}}\circ\Knum(\alpha)\circ q_{\CX}.
$$

For Li's class map in \S\ref{sec:projective-charge} we can also
check the numerical hypothesis directly. Let
$\iota\colon Y\hookrightarrow\PP^N$ be the chosen embedding and
$x\in\ker\chi_Y$. By derived adjunction, for $0\le m\le N$,
$$
 \begin{aligned}
 \chi_{\PP^N}(\mathscr{O}_{\PP^N}(-m),\RRd\iota_*x)
 &=\chi_Y(\LL\iota^*\mathscr{O}_{\PP^N}(-m),x)\\
 &=\chi_Y(\mathscr{O}_Y(-m),x)=0 .
 \end{aligned}
$$
Since the classes of the $\mathscr{O}_{\PP^N}(-m)$ generate $K_0(\PP^N)$,
the class of $\RRd\iota_*x$ is zero in $\Knum(\PP^N)$. Hence
$v_\iota(x)=0$ and $Z_Y^{a,b}(x)=Z_{\PP^N}^{a,b}(\RRd\iota_*x)=0$.

We first verify that the shift by $k$ carries $\PC(\phi)$ to
$\PC(\phi+k)$. We compute its effect on the cohesive differential
and on the central charge.
Fix a diagonal splitting of $\EQ:=(E^\bullet,\mathbb{E}'')$ as in
\eqref{eqn:CohesiveESheaf}. Write $D[k]^j:=D^{j+k}$ and let
$s_k\colon D^j\to D[k]^{j-k}$ be the reindexing. With the forms
written on the left, the shift of \cite[\S2.4]{Block2010} is given by
$$
 S_k(\eta\otimes v):=(-1)^{k|\eta|}\eta\otimes s_kv,\hspace{3mm}\text{ and }\hspace{2mm}
 \mathbb{E}''[k]:=(-1)^k S_k\mathbb{E}'' S_k^{-1}.
$$
Here $|\eta|$ denotes exterior degree. For a scalar $(0,q)$-form
$\eta$ and a section $w$ of the shifted module we have
$$
 \begin{aligned}
 \mathbb{E}''[k](\eta w)
 &=(-1)^{k+kq}S_k\bigl(\bar\partial\eta\wedge S_k^{-1}w
                   +(-1)^q\eta\,\mathbb{E}'' S_k^{-1}w\bigr)\\
 &=\bar\partial\eta\wedge w+(-1)^q\eta\,\mathbb{E}''[k]w,
 \end{aligned}
$$
and a straightforward calculation shows that the shifted flat superconnection is again flat i.e.
$$(\mathbb{E}''[k])^2=S_k(\mathbb{E}'')^2S_k^{-1}=0.$$
Thus $B(\EQ[k])\simeq(B\EQ)[k]$. On a section $v$ of $D^j$ the
component of exterior degree $q$ is
$$
 v_q[k](s_kv)=(-1)^{k(q+1)}(1\otimes s_k)v_q(v).
$$
In particular, $v_0$ acquires the sign $(-1)^k$, the $(0,1)$-connection
is reindexed with sign $+1$, and $v_2$ acquires the sign $(-1)^k$.

Give $D[k]^\bullet$ the shifted metric $h[k]_j:=h_{j+k}$. For
$q\ne1$ the sign $(-1)^{k(q+1)}$ is real, so the adjoint of the
$q$-th component acquires the same sign. The $(1,0)$-part of the unitary
connection is reindexed. Extending $S_k$ to all differential
forms by the same rule, we obtain, in the notation of
\S\ref{sec:projective-charge},
$$
 \mathbb{A}_{h[k]}=(-1)^k S_k \mathbb{A}_h S_k^{-1},\hspace{3mm}
 \mathbb{F}_{h[k]}=S_k \mathbb{F}_h S_k^{-1},\hspace{3mm}\text{ and }\hspace{2mm}
 e^{-\mathbb{F}_{h[k]}}=S_k e^{-\mathbb{F}_h}S_k^{-1}.
$$
Only the diagonal endomorphisms contribute to the supertrace.
In bidegree $(p,p)$ the sign from conjugation on the forms is
$(-1)^{2pk}=1$. Reindexing the sum gives
$$
 \begin{aligned}
 \Ch^{p,p}(\EQ[k],h[k])
 &=(2\pi i)^{-p}\sum_j(-1)^j
    \operatorname{tr}_{D^{j+k}}\bigl((e^{-\mathbb{F}_h})^{p,p}_{j+k,j+k}\bigr)\\
 &=(-1)^k(2\pi i)^{-p}\sum_\ell(-1)^\ell
    \operatorname{tr}_{D^\ell}\bigl((e^{-\mathbb{F}_h})^{p,p}_{\ell,\ell}\bigr)
    \\
   &=(-1)^k\Ch^{p,p}(\EQ,h).
 \end{aligned}
$$
Here the two lower indices denote the diagonal block. Passing to
Bott--Chern classes gives the sign in the integral of Thm.~\ref{thm:main-charge},
$$
 \begin{aligned}
 \ZLi(\EQ[k])
 &=-\int_X e^{-(b+ia)H_X}\ch_{\BC}(\EQ[k])\,\td_{\BC}(N_X)^{-1}\\
 &=(-1)^k\ZLi(\EQ).
 \end{aligned}
$$
For any input charge the triangle
$\EQ\to0\to\EQ[1]\to\EQ[1]$ gives $[\EQ[1]]=-[\EQ]$.
Applying the same identity to all translates of $\EQ$, we obtain
$$
 [\EQ[k]]=(-1)^k[\EQ],\hspace{3mm}\text{ and }\hspace{2mm} \ZC(\EQ[k])=(-1)^k\ZC(\EQ)
 \hspace{3mm}(k\in\ZZ).
$$
If $0\ne\EQ\in\PC(\phi)$, then
$\ZC(\EQ)=Z_Y(\alpha\EQ)=|Z_Y(\alpha\EQ)|e^{i\pi\phi}$.
The slicing fixes the real lift of the phase, since exactness of
$\alpha$ and the shift axiom for $\PY$ give
$$
 \EQ\in\PC(\phi)
 \ \Longleftrightarrow\ \alpha\EQ\in\PY(\phi)
 \ \Longleftrightarrow\ (\alpha\EQ)[k]\in\PY(\phi+k)
 \ \Longleftrightarrow\ \EQ[k]\in\PC(\phi+k).
$$
In particular $\PC(\phi+1)=\PC(\phi)[1]$.

We now verify the phase-order vanishing axiom. For
$0\ne\EQ_i\in\PC(\phi_i)$, $i=1,2$, with $\phi_1>\phi_2$, we must
prove that $\Hom_{\HC}(\EQ_1,\EQ_2)=0$.
Put
$$
 m_i:=\lceil\phi_i\rceil-1,\hspace{3mm} \psi_i:=\phi_i-m_i\in(0,1],
 \hspace{3mm}\text{ and }\hspace{2mm} A_i:=(\alpha\EQ_i)[-m_i]\in\PY(\psi_i).
$$
By \cite[Prop.~5.3]{Bridgeland2007}, $A_1,A_2$ are semistable
for $Z_Y$ in the bounded heart $\mathcal{A}_Y:=\PY((0,1])$.
Full faithfulness gives
$$
 \Hom_{\HC}(\EQ_1,\EQ_2)
 \simeq\Hom_{D_{\mathrm{coh}}^b(Y)}(A_1[m_1],A_2[m_2])
 \simeq\Hom_{D_{\mathrm{coh}}^b(Y)}(A_1,A_2[m_2-m_1]).
$$
Since $\phi_1>\phi_2$, we have $m_1\ge m_2$. If $m_1>m_2$, the
last group vanishes by negative-degree Hom vanishing in a heart.
If $m_1=m_2$, then $\psi_1>\psi_2$. Suppose that
$f\colon A_1\to A_2$ is nonzero and let $I:=\im f$ in $\mathcal{A}_Y$.
We have two short exact sequences
$$
 0\longrightarrow\ker f\longrightarrow A_1\longrightarrow I
    \longrightarrow0,\hspace{3mm}\text{ and }\hspace{2mm}
 0\longrightarrow I\longrightarrow A_2\longrightarrow
    \operatorname{coker}f\longrightarrow0.
$$
For $0\ne A\in\mathcal{A}_Y$ take $\arg Z_Y(A)\in(0,\pi]$.
Semistability of $A_1$ applied to $\ker f$ and of $A_2$ applied
to $I$ gives
$$
 \begin{aligned}
 \operatorname{Im}\!\left(\overline{Z_Y(A_1)}Z_Y(I)\right)
 &=-\operatorname{Im}\!\left(\overline{Z_Y(A_1)}Z_Y(\ker f)\right)
 \ge0,\\
 \operatorname{Im}\!\left(\overline{Z_Y(A_2)}Z_Y(I)\right)&\le0.
 \end{aligned}
$$
The first identity also covers $\ker f=0$. Since the differences of
the arguments lie in $(-\pi,\pi)$, their sines have the same signs
as the differences themselves. Thus
$$
 \pi\psi_1=\arg Z_Y(A_1)\le\arg Z_Y(I)
                    \le\arg Z_Y(A_2)=\pi\psi_2,
$$
a contradiction. This proves $\Hom_{\HC}(\EQ_1,\EQ_2)=0$.

To deduce the vanishing in degree $k$, we identify the degree-$k$
cohomology of the morphism complex with $\Hom_{\HC}(\EQ,\FQ[k])$
as in \eqref{eqn:CohesiveCohomSpaces}.
For $f\in\underline{\mathrm{Hom}}^{r}_{\CX}(\EQ,\FQ)$ write $f=\sum_{p\ge0}f_p$, where
$$
 f_p\in\Gamma\!\left(X,\mathscr{A}_X^{0,p}
         \bigl(\Hom^{r-p}(D^\bullet_{\EQ},D^\bullet_{\FQ})\bigr)\right).
$$
With $\mathbb{E}''_q$ and $\mathbb{F}''_q$ the components of exterior
degree $q$, we have
$$
 (\dHom f)_\ell
 =\sum_{p+q=\ell}\left(\mathbb{F}''_q f_p-(-1)^r f_p\mathbb{E}''_q\right).
$$
Let $S_k$ now denote reindexing on the target $\FQ$. The morphism
$S_k f$ has degree $r-k$ from $\EQ$ to $\FQ[k]$, and
$$
 \begin{aligned}
 d_{\Hom}(S_k f)
 &=\mathbb{F}''[k]S_k f-(-1)^{r-k}S_k f\mathbb{E}''\\
 &=(-1)^k S_k\left(\mathbb{F}'' f-(-1)^r f\mathbb{E}''\right)
 \\
 &=(-1)^k S_k\,\dHom f .
 \end{aligned}
$$
Hence postcomposition with $S_k$ identifies
$\underline{\mathrm{Hom}}^{\bullet}_{\CX}(\EQ,\FQ)[k]$ with
$\underline{\mathrm{Hom}}^{\bullet}_{\CX}(\EQ,\FQ[k])$ as complexes. Taking degree-zero
cohomology and using $B$ gives
$$
 \begin{aligned}
 H^k\underline{\mathrm{Hom}}^{\bullet}_{\CX}(\EQ,\FQ)
 &\simeq\Hom_{\HC}(\EQ,\FQ[k])\\
 &\simeq H^k\RRd\Gamma\!\left(X,
       \mathbf{R}\mathscr{H}\mathrm{om}_{\mathscr{O}_X}(B\EQ,B\FQ)\right).
 \end{aligned}
$$
As $\FQ[k]$ has phase $\phi_{\FQ}+k$, the preceding vanishing applies
whenever $\phi_{\EQ}>\phi_{\FQ}+k$. Explicitly, if $|f|=k$ and
$\dHom f=0$, then $S_kf=\dHom v$ for some
$v\in\underline{\mathrm{Hom}}^{-1}_{\CX}(\EQ,\FQ[k])$. Setting $u:=(-1)^kS_k^{-1}v$ gives
$$
 |u|=k-1,\hspace{3mm}\text{ and }\hspace{2mm} f=\dHom u=\mathbb{F}''u+(-1)^ku\mathbb{E}''.
$$
In particular, for $k=0$ the equality $f=\mathbb{F}''u+u\mathbb{E}''$
is precisely a null-homotopy of $f$.

We next construct the Harder--Narasimhan filtration of
$0\ne\EQ\in\HC$ by transporting that of $\alpha\EQ$ along the
quasi-inverse $\beta$. In $D_{\mathrm{coh}}^b(Y)$ write this filtration as
$$
 0=\mathscr{F}_0\longrightarrow\mathscr{F}_1\longrightarrow\cdots
   \longrightarrow\mathscr{F}_{\ell-1}
   \longrightarrow\mathscr{F}_\ell=\alpha\EQ .
$$
For $1\le j\le\ell$ the distinguished triangles are
$$
 \mathscr{F}_{j-1}\longrightarrow\mathscr{F}_j\longrightarrow A_j
  \longrightarrow\mathscr{F}_{j-1}[1],\hspace{3mm}
 0\ne A_j\in\PY(\phi_j),\hspace{3mm}\text{ and }\hspace{2mm} \phi_1>\cdots>\phi_\ell .
$$
Applying $\beta$ and using $\beta\alpha\EQ\simeq\EQ$ gives
$$
 \begin{gathered}
 0=\beta\mathscr{F}_0\longrightarrow\beta\mathscr{F}_1
 \longrightarrow\cdots\longrightarrow\beta\mathscr{F}_\ell\simeq\EQ,\\
 \beta\mathscr{F}_{j-1}\longrightarrow\beta\mathscr{F}_j
 \longrightarrow\beta A_j\longrightarrow(\beta\mathscr{F}_{j-1})[1].
 \end{gathered}
$$
Since $\alpha\beta A_j\simeq A_j$, we have
$0\ne\beta A_j\in\PC(\phi_j)$ and $\ZC(\beta A_j)=Z_Y(A_j)$.
Thus these are the Harder--Narasimhan triangles for $\EQ$. Applying
$\alpha$ to a second such filtration gives a Harder--Narasimhan
filtration of the same object $\alpha\EQ$. The isomorphism of the two
filtrations there lifts by full faithfulness. In particular, the factors
and their phases agree up to isomorphism. By additivity,
$$
 \ZC(\EQ)=\sum_{j=1}^{\ell}\ZC(\beta A_j)
          =\sum_{j=1}^{\ell}|Z_Y(A_j)|e^{i\pi\phi_j},
$$
and the masses satisfy
\begin{equation}\label{eq:mass}
 m_{\sC}(\EQ)=\sum_{j=1}^\ell|\ZC(\beta A_j)|
             =\sum_{j=1}^\ell|Z_Y(A_j)|=m_{\sigma_Y}(\alpha\EQ).
\end{equation}

The phases of these factors determine the transported heart.
For an interval $I$, an object belongs to $\PC(I)$ precisely when
all its Harder--Narasimhan factors have phases in $I$. The preceding
triangles give $\PC(I)=\alpha^{-1}(\PY(I))$. In particular,
$$
 \begin{aligned}
 \mathcal{D}_{\sC}^{\le0}&:=\PC((0,+\infty))
       =\alpha^{-1}\bigl(\PY((0,+\infty))\bigr),\\
 \mathcal{D}_{\sC}^{\ge0}&:=\PC((-\infty,1])
       =\alpha^{-1}\bigl(\PY((-\infty,1])\bigr).
 \end{aligned}
$$
These are the two halves of the bounded $t$-structure transported
from $D_{\mathrm{coh}}^b(Y)$. Indeed, applying $\beta$ to the truncation triangle
of $\alpha\EQ$ gives
$$
 \beta\tau^{\le0}_{\sigma_Y}(\alpha\EQ)\longrightarrow\EQ
 \longrightarrow\beta\tau^{\ge1}_{\sigma_Y}(\alpha\EQ)
 \longrightarrow\bigl(\beta\tau^{\le0}_{\sigma_Y}(\alpha\EQ)\bigr)[1].
$$
Orthogonality follows by full faithfulness, and the bounds for
$\alpha\EQ$ give the same bounds for $\EQ$. Intersecting the two
halves gives $\mathcal{A}_{\CX}=\PC((0,1])=\alpha^{-1}(\mathcal{A}_Y)$.

If $0\ne\EQ\in\mathcal{A}_{\CX}$, then
$1\ge\phi_1>\cdots>\phi_\ell>0$. By extension closure, all
$\beta\mathscr{F}_j$ lie in the heart. Each of the above triangles
therefore gives a short exact sequence
$$
 0\longrightarrow\beta\mathscr{F}_{j-1}\longrightarrow
 \beta\mathscr{F}_j\longrightarrow\beta A_j\longrightarrow0
 \hspace{3mm}\text{in }\mathcal{A}_{\CX}.
$$
Moreover,
$$
 \operatorname{Im}\ZC(\EQ)
   =\sum_{j=1}^{\ell}|Z_Y(A_j)|\sin(\pi\phi_j)\ge0.
$$
Equality forces every $\phi_j=1$, in which case
$\ZC(\EQ)=-\sum_j|Z_Y(A_j)|<0$. Thus $\ZC$ is a stability function
on the heart with the Harder--Narasimhan property.

We verify the support property for $\vC$ using the same norm and
constant as for $\vY$.
Fix a Euclidean norm on $\Gamma_{\mathbb{R}}$ and choose
$C>0$ such that
$$
   |Z_\Gamma(v_Y(A))|\geq C\|v_Y(A)\|
$$
for every $\sigma_Y$-semistable object $A$. If $0\ne\EQ\in\PC(\phi)$, then
$0\ne\alpha\EQ\in\PY(\phi)$. Hence
$$
 |\ZC(\EQ)|=|Z_\Gamma(\vY(\alpha\EQ))|
       \ge C\|\vY(\alpha\EQ)\|=C\|\vC(\EQ)\|.
$$
Extending $Z_\Gamma$ by real linearity, the quadratic form
$$
 Q(v):=|Z_\Gamma(v)|^2-C^2\|v\|^2
$$
is nonnegative on $\vC(\EQ)$ for every semistable $\EQ$ and satisfies
$Q(v)=-C^2\|v\|^2<0$ for $0\ne v\in\ker Z_\Gamma$.
This proves the support property for the specified class map $\vC$.

To prove local finiteness we use the support estimate to bound
the length of a strict filtration in a sufficiently short interval
of phases.
Fix $0<\varepsilon<1/2$ and let
$I:=(\psi-\varepsilon,\psi+\varepsilon)$ for $\psi\in\RR$.
Since $I$ has length less than one, $\PC(I)$ is quasi-abelian and
its strict short exact sequences are the distinguished triangles
with all three terms in $\PC(I)$ by \cite[Lem.~4.3]{Bridgeland2007}.
The equivalence with $\PY(I)$ identifies these sequences.

If $\Gamma=0$, the charge is zero and there are no nonzero
semistable objects, so the Harder--Narasimhan property forces
$\HC=0$. Otherwise, discreteness of the lattice gives
$$
 \delta:=\min_{0\ne v\in\Gamma}\|v\|>0,\hspace{3mm}\text{ and }\hspace{2mm}
 L_\psi(\AQ):=\operatorname{Re}\bigl(e^{-i\pi\psi}\ZC(\AQ)\bigr).
$$
Let $0\ne\AQ\in\PC(I)$ have Harder--Narasimhan factors
$\GQ_j\in\PC(\theta_j)$. Since $\ZC(\GQ_j)\ne0$, we have
$\vC(\GQ_j)\ne0$. The support estimate gives
$$
 \begin{aligned}
 L_\psi(\AQ)
 &=\sum_j|\ZC(\GQ_j)|\cos\bigl(\pi(\theta_j-\psi)\bigr)\\
 &\ge C\cos(\pi\varepsilon)\sum_j\|\vC(\GQ_j)\|
 \\
 &\ge C\delta\cos(\pi\varepsilon)>0.
 \end{aligned}
$$
For a strict filtration
$0=\AQ_0\subsetneq\AQ_1\subsetneq\cdots\subsetneq\AQ_l=\AQ$
in $\PC(I)$, put $\bm{\EuScript{Q}}_j:=\AQ_j/\AQ_{j-1}$.
Each quotient is nonzero and belongs to $\PC(I)$. Additivity gives
$$
 L_\psi(\AQ)=\sum_{j=1}^l L_\psi(\bm{\EuScript{Q}}_j)
      \ge l\,C\delta\cos(\pi\varepsilon),\hspace{3mm}\text{ and }\hspace{2mm}
 l\le\frac{\operatorname{Re}(e^{-i\pi\psi}\ZC(\AQ))}
               {C\delta\cos(\pi\varepsilon)} .
$$
The same bound applies to every finite segment of an ascending or
descending chain of strict subobjects of $\AQ$, by adjoining $0$
and $\AQ$ when necessary. Thus both chain conditions hold, and the
same $\varepsilon$ works for every $\psi$.
\end{proof}

\section{The mass-Hom bound for Block's category}\label{sec:mass}

In the \hyperref[setup:main]{Main~Setup}, we prove
Thm.~\ref{thm:main-mass} by showing that $\alpha$ preserves the
mass-Hom bound with the same constants (Prop.~\ref{prop:mass}).

The Hom space in the definition is the space of closed degree-zero
morphisms modulo homotopy. Write $\AQ:=(A^\bullet,\mathbb{A}'')$ and $\FQ:=(F^\bullet,\mathbb{F}'')$. Then
\begin{equation}\label{eq:quotient}
 \Hom_{\HC}(\AQ,\FQ)
 =H^0\underline{\mathrm{Hom}}^{\bullet}_{\CX}(\AQ,\FQ)
 =\frac{\{f\in\underline{\mathrm{Hom}}^{0}_{\CX}(\AQ,\FQ):\mathbb{F}''f=f\mathbb{A}''\}}
        {\{\mathbb{F}''u+u\mathbb{A}'':u\in\underline{\mathrm{Hom}}^{-1}_{\CX}(\AQ,\FQ)\}} .
\end{equation}

\begin{proposition}\label{prop:mass}
Let $\sigma_Y$ be a numerical pre-stability condition on $D_{\mathrm{coh}}^b(Y)$,
and let $\sC$ be its transport along $\alpha$. Then $\sC$ admits a
mass-Hom bound if and only if $\sigma_Y$ admits a mass-Hom bound.
The same constants work under $\alpha$.
\end{proposition}

\begin{proof}
Fix $\AQ\in\HC$. Since $Y$ is smooth, $A:=\alpha\AQ$ belongs to
$\Dperf(Y)$. Suppose that $\sigma_Y$ admits a mass-Hom bound.
Choose $C_A>0$ such that
$$
 \dim_{\CC}\Hom_{D_{\mathrm{coh}}^b(Y)}(A,\mathscr{F})\le C_A m_{\sigma_Y}(\mathscr{F})
 \hspace{3mm}\text{for every }\mathscr{F}\in D_{\mathrm{coh}}^b(Y).
$$
Put $C_{\AQ}:=C_A$. The calculation of the Harder--Narasimhan factors
in \eqref{eq:mass} uses only the slicing and the central charge.
For every $\FQ\in\HC$, \eqref{eqn:CohesiveCohomSpaces} and
\eqref{eq:mass} give
\begin{equation}\label{eq:mass-Hom}
 \begin{aligned}
 \dim_{\CC}\Hom_{\HC}(\AQ,\FQ)
 &=\dim_{\CC}H^0\underline{\mathrm{Hom}}^{\bullet}_{\CX}(\AQ,\FQ)\\
 &=\dim_{\CC}\Hom_{D_{\mathrm{coh}}^b(Y)}(A,\alpha\FQ)\\
 &\le C_A m_{\sigma_Y}(\alpha\FQ)
  = C_{\AQ} m_{\sC}(\FQ).
 \end{aligned}
\end{equation}
The constant is independent of $\FQ$. Conversely, for $A\in\Dperf(Y)$
take $\AQ:=\beta A$ and apply the cohesive bound to $\FQ:=\beta \mathscr{F}$ for
every $\mathscr{F}\in D_{\mathrm{coh}}^b(Y)$. Then $C_A:=C_{\beta A}$ works.
\end{proof}

It suffices to use a single constant for semistable targets of all phases.
Indeed, applying $\Hom_{\HC}(\AQ,-)$ to the Harder--Narasimhan triangles
of $\FQ$ with factors $\GQ_j$ gives
$$
 \dim_{\CC}\Hom_{\HC}(\AQ,\FQ)
 \le\sum_{j=1}^\ell\dim_{\CC}\Hom_{\HC}(\AQ,\GQ_j)
 \le C_{\AQ}\sum_{j=1}^\ell|\ZC(\GQ_j)|
 =C_{\AQ}m_{\sC}(\FQ).
$$

We can now state and prove Thm.~\ref{thm:main-mass} for the stability
condition $\sC$ obtained by transport along $\alpha$.
\restatetheorem{thm:main-mass}{\MassHomStatement}
\begin{proof}
By \cite[Thm.~7.5]{LLL}, every $\sigma_Y\in
\Stab^\dagger_{H_Y}(D_{\mathrm{coh}}^b(Y))$ admits a mass-Hom bound.
Prop.~\ref{prop:mass} proves the first assertion.
By Thm.~\ref{thm:full-support} applied to $Y$, there is a support
quadratic form $Q_Y$ on $K_{\mathrm{num}}(Y)_{\RR}$. Put
$$
 Q_{\CX}(u):=Q_Y\bigl(K_{\mathrm{num}}(\alpha)_{\RR}u\bigr)
 =C^2|\ZC(u)|^2-\sum_{i=1}^N\chi_{\CX}(\beta A_i,u)^2,
$$
with $A_i$ as in Thm.~\ref{thm:full-support}. This is nonnegative on
semistable classes since $\alpha$ preserves semistability, and negative
definite on $\ker\ZC$ by \eqref{eq:numerical}.
\end{proof}

\section{The projective central charge}\label{sec:projective-charge}

In the \hyperref[setup:main]{Main~Setup}, we express Li's central charge in terms of the Bott--Chern character and show that
$\dim Y+1$ Euler pairings determine it (Thm.~\ref{thm:main-charge}).

Fix a closed embedding $\iota\colon Y\hookrightarrow\PP^N$ with $N\ge1$. Here $n:=\dim Y$,
$h:=c_1(\mathscr{O}_{\PP^N}(1))$, and $H_Y:=\iota^*h$. Choose an elliptic curve
$E$ with origin $0$ and write $H_E:=\sum_{j=1}^N p_j^*[0]$ on $E^N$,
where $p_j\colon E^N\to E$ are the projections. For $u>0$ and $v\in\RR$,
the elliptic central charge is
$$
 Z_{E^N}^{u,v}(L):=-\int_{E^N} e^{-(v+iu)H_E}\ch(L).
$$
For $(u,v)\in\mathbb{Q}_{>0}\times\mathbb{Q}$, Liu's product
construction \cite[Thm.~5.9]{Liu2021} gives a stability condition
$\sigma_{E^N}^{u,v}$ with this central charge. For the support property
on the product lattice see \cite[Thm.~4.5]{Li2025}. The family extends
to real parameters $u>0$ and $v\in\RR$ by
\cite[Thm.~4.2 and Prop.~4.5]{LLL}. The quotient
$$
 \pi\colon E^N\longrightarrow
 E^N/\bigl((\ZZ/2\ZZ)^N\rtimes S_N\bigr)\cong\mathrm{Sym}^N(\PP^1)\cong\PP^N
$$
is finite flat of degree $D:=2^N N!$, and $\pi^*h=2H_E$. Indeed, the
hyperplane of effective divisors containing the image of the origin pulls
back to twice the sum of the coordinate divisors.
Li's construction of the pushforward along $\pi$ uses Polishchuk's
theorem on induced $t$-structures \cite[Thm.~2.1.2]{Polishchuk2007},
\cite[Prop.~3.4 and Thm.~6.3]{Li2026}. For $a>0$ and $b\in\RR$,
the pushforward $\sigma_{\PP^N}^{a,b}$ of
$\sigma_{E^N}^{2a,2b}$ has slicing and charge
\cite[Thm.~5.6 and (5.4)]{LLL}
$$
 \begin{aligned}
 \EuScript{P}_{\PP^N}^{a,b}(\phi)
 &:=\{M\in D_{\mathrm{coh}}^b(\PP^N):\LL\pi^*M\in\EuScript{P}_{E^N}^{2a,2b}(\phi)\},\\
 Z_{\PP^N}^{a,b}(M)&:=D^{-1}Z_{E^N}^{2a,2b}(\LL\pi^*M)
 =-\int_{\PP^N} e^{-(b+ia)h}\ch(M).
 \end{aligned}
$$
The last equality follows from the projection formula. By
\cite[Thm.~6.2]{LLL}, for all $a$ greater than a threshold $a_0$
depending only on the Hilbert polynomial of the embedding and all $b\in\RR$,
the induced slicing and charge are
\begin{equation}\label{XCharge}
 \begin{aligned}
 \PY^{a,b}(\phi)
 &:=\{\mathscr{F}\in D_{\mathrm{coh}}^b(Y):\RRd\iota_*\mathscr{F}\in\EuScript{P}_{\PP^N}^{a,b}(\phi)\},\\
 Z_Y^{a,b}(\mathscr{F})&:=Z_{\PP^N}^{a,b}(\RRd\iota_*\mathscr{F}).
 \end{aligned}
\end{equation}
In particular $\mathscr{O}_y\in\PY^{a,b}(1)$ and $Z_Y^{a,b}(\mathscr{O}_y)=-1$.
These conditions belong to $\Stab^\dagger_{H_Y}(D_{\mathrm{coh}}^b(Y))$
by \cite[Def.~6.4]{LLL}.
Grothendieck--Riemann--Roch for the closed embedding
\cite[Thm.~15.2]{Fulton} and the projection formula yield
\begin{equation}\label{eqn:LiChargeY}
 \begin{aligned}
 Z_Y^{a,b}(\mathscr{F})
 &=-\int_Y e^{-(b+ia)H_Y}\ch(\mathscr{F})
              \frac{\td(TY)}{\iota^*\td(T\PP^N)}\\
 &=-\int_Y e^{-(b+ia)H_Y}\ch(\mathscr{F})\td(N_{Y/\PP^N})^{-1}.
 \end{aligned}
\end{equation}
Equivalently, with the original unscaled charge on $E^N$ at parameters
$(u,v)$, the charge is
$$
 Z_{Y,\mathrm{un}}^{u,v}(\mathscr{F})
 :=Z_{E^N}^{u,v}(\LL\pi^*\RRd\iota_*\mathscr{F})=2^N N!\,Z_Y^{u/2,v/2}(\mathscr{F})
$$
whenever the induced stability condition is defined.

\subsection{The cohesive central charge}\label{sec:central-charge}
On the analytic space $X$ of the \hyperref[setup:main]{Main~Setup},
write $H_X:=c_1(\iota_{\mathrm{an}}^*\OO(1))$
and $N_X:=(N_{Y/\PP^N})^{\mathrm{an}}$. Let $\td_{\BC}(N_X)$ denote
the Bott--Chern Todd class. The transported normalized central charge
on cohesive modules is the homomorphism
\begin{equation}\label{eqn:TransportCharge}
 Z^{\bm{\EuScript{C}},\mathrm{Li}}_{a,b}\colon
 K_0(\HC)\xrightarrow[\sim]{K_0(\alpha)}K_0(Y)
 \xrightarrow{\ Z_Y^{a,b}\ }\CC .
\end{equation}
Explicitly,
\begin{equation}\label{eqn:Gamma}
 \begin{aligned}
 \ZLi(\EQ)
 &:=Z_Y^{a,b}(\alpha\EQ)\\
 &=-\int_X e^{-(b+ia)H_X}\ch_{\BC}(\EQ)\,\td_{\BC}(N_X)^{-1}\\
 &=-\sum_{k=0}^n(-ia)^{n-k}\Gamma^N_{k,H_X,b}(\EQ),
  \end{aligned}
\end{equation}
where we simplified the notation by introducing the following quantity:
$$\Gamma^N_{k,H_X,b}(\EQ)
 :=\int_X\bigl[e^{-bH_X}\ch_{\BC}(\EQ)
           \td_{\BC}(N_X)^{-1}\bigr]^{k,k}
                 \wedge\frac{H_X^{n-k}}{(n-k)!}.$$
We can now state and prove Thm.~\ref{thm:main-charge}, which recovers
the normalized central charge from the Euler pairings with the
twists of $\mathscr{O}_Y$.
\restatetheorem{thm:main-charge}{\CentralChargeStatement}
\begin{proof}
Represent $\alpha\EQ$, under the functor  \eqref{eqn: Alpha}, by a bounded complex $V^\bullet$ of algebraic
vector bundles on $Y$. By additivity and invariance of the Bott--Chern
Chern character \cite[Thms.~8.11, 8.12 and \S8.9]{BShW2023},
$$
 \ch_{\BC}(\EQ)=\sum_j(-1)^j\ch_{\BC}((V^j)^{\mathrm{an}})
 \longmapsto \sum_j(-1)^j\ch(V^j)=\ch(\alpha\EQ)
$$
under the natural map to de Rham cohomology followed by the de Rham isomorphism.
Now \eqref{eqn:LiChargeY} gives the integral in \eqref{eqn:Gamma}.
Expanding $e^{-iaH_X}$ and taking the component of bidegree $(n,n)$
gives the stated coefficients.

The class map supplied by the construction is
$$
 v_\iota\colon K_0(Y)\twoheadrightarrow\Lambda_\iota,\hspace{3mm}\text{ and }\hspace{2mm}
 \Lambda_\iota:=\im\bigl(K_0(Y)\xrightarrow{\iota_*}
                       K_{\mathrm{num}}(\PP^N)\bigr).
$$
In rational coordinates it is the image of the map sending $[\alpha\EQ]$ to
$$
 \left(\int_X H_X^s\,\ch_{\BC}(\EQ)\td_{\BC}(TX)\right)_{0\le s\le n}.
$$
Indeed, the Hilbert polynomial of $\alpha\EQ$ is
\begin{equation}\label{eq:Hilbert}
 \begin{aligned}
 P_{\EQ}(m)
 &:=\chi_{\CX}\bigl(\alpha^{-1}\mathscr{O}_Y(-m),\EQ\bigr)
  \\
  &=\chi(Y,(\alpha\EQ)(m))\\
 &=\int_X e^{mH_X}\ch_{\BC}(\EQ)\td_{\BC}(TX)
  \\
  &=\sum_{s=0}^n\frac{m^s}{s!}
             \int_X H_X^s\ch_{\BC}(\EQ)\td_{\BC}(TX).
 \end{aligned}
\end{equation}
The classes of $\mathscr{O}_{\PP^N}(-m)$, $0\le m\le N$, generate $K_0(\PP^N)$.
By adjunction their Euler pairings with $\RRd\iota_*\alpha\EQ$ are
$P_{\EQ}(m)$. Thus the Hilbert polynomial records the ambient numerical
class. The $n+1$ polynomials $m\mapsto\chi(Y,\mathscr{O}_Y(m+j))$ for
$0\le j\le n$ span the rational polynomials of degree at most $n$.
Indeed, successive finite differences of the Hilbert polynomial of
$\mathscr{O}_Y$ have respective degrees $n,n-1,\ldots,0$ and nonzero leading
coefficients. Hence $\Lambda_\iota$ is free of rank $n+1$.

To write the charge solely in terms of these numerical data, put
$$
 d_s(w):=[z^s]\,e^{-wz}\left(\frac{1-e^{-z}}{z}\right)^{N+1}.
$$
The Euler sequence on $\PP^N$ and the normal exact sequence give
$$
 \td_{\BC}(N_X)^{-1}=\td_{\BC}(TX)
       \left(\frac{1-e^{-H_X}}{H_X}\right)^{N+1},
$$
where the power series is truncated in degree $n$. Substituting in
\eqref{eqn:Gamma} and using \eqref{eq:Hilbert} gives
\begin{equation}\label{eq:coefficients}
 \begin{aligned}
 \Gamma^N_{k,H_X,b}(\EQ)
 &=\frac{1}{(n-k)!}\sum_{j=0}^k d_j(b)\,P_{\EQ}^{(n-k+j)}(0),\\
 \ZLi(\EQ)&=-\sum_{s=0}^n d_s(b+ia)\,P_{\EQ}^{(s)}(0).
 \end{aligned}
\end{equation}
Finally,
$$
 P_{\EQ}(t)=\sum_{m=0}^n
 \chi_{\CX}\bigl(\alpha^{-1}\mathscr{O}_Y(-m),\EQ\bigr)
 \prod_{\substack{0\le r\le n\\r\ne m}}\frac{t-r}{m-r}.
$$
This proves the last assertion.
\end{proof}

\begin{remark}\label{rem:charge-kernel}
The functionals $\Gamma^N_{k,H_X,b}$ and $\ZLi$ in
\eqref{eq:coefficients} vanish on the right kernel
of $\chi_{\CX}$. The lattice $\Lambda_\iota$ is a quotient of
$K_{\mathrm{num}}(\HC)$. Thm.~\ref{thm:main-mass} gives support on the full numerical
group, including when this quotient has nonzero kernel.
\end{remark}

\subsection{Homotopy invariance and Bott--Chern transgression}
\label{subsec:bc-v5}

The charge in \eqref{eqn:Gamma} is defined on the Grothendieck group.
For two metrized cohesive representatives of the same object, we
relate their Chern forms by two transgressions on the mapping cone. One uses its acyclicity, the
other its deformation to the split cone. Their difference gives a
primitive for the difference of the two Chern forms.

This transgression formula holds on any compact complex manifold $X$ of
dimension $n$. We return to the \hyperref[setup:main]{Main~Setup}
with the embedding of \S\ref{sec:central-charge} only to evaluate the charge. Fix a diagonal splitting of $\EQ$ and a pure
graded Hermitian metric $h$ on $D^\bullet$. Let $\mathbb{A}_h$ and
$\mathbb{F}_h$ be as in Def.~\ref{def:chern-superconnection}.
By Lem.~\ref{lem:chern-supercurvature}, a component of
$e^{-\mathbb{F}_h}$ of type $(p,q)$ has internal degree $p-q$,
so only diagonal types contribute to the supertrace. With the
normalization of \cite[\S8]{BShW2023}, write
$$
 \Ch^{p,p}(\EQ,h):=(2\pi i)^{-p}\bigl[\STr(e^{-\mathbb{F}_h})\bigr]^{p,p},
 \hspace{3mm}\text{ and }\hspace{2mm} \ch_{\BC}(\EQ):=[\Ch(\EQ,h)]_{\BC}.
$$
Thus $\Ch(\EQ,h)=\beta_{\BC}\STr(e^{-\mathbb{F}_h})$, where $\beta_{\BC}$
acts on $(p,p)$-forms by $(2\pi i)^{-p}$. We put
$\mathcal{D}:=\bar\partial\partial/(2\pi i)$.

\subsubsection{Metric variation}
Since $\mathbb{E}''$ and $\mathbb{E}'_h$ square to zero, each commutes
with $\mathbb{F}_h$ in the graded sense. Under the supertrace their commutators
with endomorphism-valued forms induce $\bar\partial$ and $\partial$,
respectively. Hence $\Ch(\EQ,h)$ is both $\partial$- and
$\bar\partial$-closed. For a smooth path $h(\tau)$ of pure graded
metrics, set $s:=h^{-1}\dot h$. Metric compatibility gives
$$
 \dot{\mathbb{E}}'_h=[\mathbb{E}'_h,s],\hspace{3mm}\text{ and }\hspace{2mm}
 \dot{\mathbb{F}}_h=[\mathbb{E}'',[\,\mathbb{E}'_h,s\,]].
$$
Differentiating the exponential under the supertrace and using
graded cyclicity, we obtain
$$
 \begin{aligned}
 \frac{d}{d\tau}\STr(e^{-\mathbb{F}_h})
 &=-\STr(\dot{\mathbb{F}}_h e^{-\mathbb{F}_h})\\
 &=-\STr\bigl([\mathbb{E}'',[\,\mathbb{E}'_h,s e^{-\mathbb{F}_h}\,]]\bigr)
   =-\bar\partial\partial\STr(s e^{-\mathbb{F}_h}).
 \end{aligned}
$$
As $\beta_{\BC}\bar\partial\partial=\mathcal{D}\beta_{\BC}$ on
diagonal forms, this gives
$$
 \frac{d}{d\tau}\Ch(\EQ,h)
       =-\mathcal{D}\,\beta_{\BC}\STr(s e^{-\mathbb{F}_h}).
$$
Integration along a path of metrics proves metric independence of
the class. See \cite[Cor.~3.13]{Qiang2016},
\cite[Thm.~8.2]{BShW2023} and
\cite{KTY2026} for the case of Higgs fields.

\begin{lemma}
\label{lem:cohesive-cone-numerical-charge}
Let $\varphi\colon\EQ\to\EQ'$ be a closed degree-zero homotopy
equivalence of cohesive modules on $X$, with arbitrary pure graded
metrics $h,h'$. For every $1\le p\le n$ there exists
$T_\varphi^{p-1,p-1}\in\Gamma(X,\mathscr{A}_X^{p-1,p-1})$ such that
$$
 \Ch^{p,p}(\EQ',h')-\Ch^{p,p}(\EQ,h)
       =\bar\partial\partial T_\varphi^{p-1,p-1}.
$$
The degree-zero components agree. In particular,
$\ch_{\BC}(\EQ')=\ch_{\BC}(\EQ)$. In the \hyperref[setup:main]{Main~Setup},
with the notation of \S\ref{sec:central-charge}, we also have
$$
 \Gamma^N_{k,H_X,b}(\EQ')=\Gamma^N_{k,H_X,b}(\EQ)
 \quad(0\le k\le n),\hspace{3mm}\text{ and }\hspace{2mm}
 \ZLi(\EQ')=\ZLi(\EQ).
$$
\end{lemma}

\begin{proof}
We first show that the cone $Q(\varphi)$ of $\varphi$ is acyclic
on each fibre. We equip it with the orthogonal sum metric.
Let $D^\bullet,{D'}^\bullet$ be the graded bundles of the source and
target. Write $v_0,v'_0$ for the form-degree-zero components of their
superconnections and put $d_x:=(v_0)_x$, $d'_x:=(v'_0)_x$. A closed homotopy inverse $\psi$
gives degree-$(-1)$ endomorphisms $u,v$ satisfying
$$
 \psi\varphi-\mathrm{id}=d_{\mathrm{Hom}}u,\hspace{3mm}\text{ and }\hspace{2mm}
 \varphi\psi-\mathrm{id}=d_{\mathrm{Hom}}v.
$$
Write $\varphi_p,\psi_p,u^{(p)},v^{(p)}$ for the components of
exterior degree $p$. Since $\varphi$ and $\psi$ are closed, their
components of exterior degree zero are chain maps on each fibre,
$$
 d'_x\varphi_{0,x}=\varphi_{0,x}d_x,\hspace{3mm}\text{ and }\hspace{2mm}
 d_x\psi_{0,x}=\psi_{0,x}d'_x .
$$
In exterior degree zero the two homotopies are given in degree $j$ by
$$
\begin{tikzcd}[column sep=4.25em,row sep=3.65em]
 D_x^{j-1}\arrow[r,"{d_x^{j-1}}"]\arrow[d]
 &D_x^j\arrow[r,"{d_x^j}"]
       \arrow[d,"{(\psi_{0,x}\varphi_{0,x}-\mathrm{id})^j}" description]
       \arrow[dl,dashed,"{u_x^{(0),j}}"']
 &D_x^{j+1}\arrow[d]\arrow[dl,dashed,"{u_x^{(0),j+1}}"]\\
 D_x^{j-1}\arrow[r,"{d_x^{j-1}}"']
 &D_x^j\arrow[r,"{d_x^j}"']&D_x^{j+1}
\end{tikzcd}\hspace{3mm}\text{ and }\hspace{2mm}
\begin{tikzcd}[column sep=4.25em,row sep=3.65em]
 {D'}_x^{j-1}\arrow[r,"{{d'}_x^{j-1}}"]\arrow[d]
 &{D'}_x^j\arrow[r,"{{d'}_x^j}"]
       \arrow[d,"{(\varphi_{0,x}\psi_{0,x}-\mathrm{id})^j}" description]
       \arrow[dl,dashed,"{v_x^{(0),j}}"']
 &{D'}_x^{j+1}\arrow[d]\arrow[dl,dashed,"{v_x^{(0),j+1}}"]\\
 {D'}_x^{j-1}\arrow[r,"{{d'}_x^{j-1}}"']
 &{D'}_x^j\arrow[r,"{{d'}_x^j}"']&{D'}_x^{j+1}
\end{tikzcd}
$$
The unlabelled vertical arrows in degrees $j-1$ and $j+1$ are
$\psi_{0,x}\varphi_{0,x}-\mathrm{id}$ and
$\varphi_{0,x}\psi_{0,x}-\mathrm{id}$ in the first and second
diagrams, respectively. The solid squares commute by the chain map identities.
Each central vertical arrow is the sum of the two paths through a
dashed arrow, giving
$$
 \begin{aligned}
 \psi_{0,x}^j\varphi_{0,x}^j-\mathrm{id}_{D_x^j}
 &=d_x^{j-1}u_x^{(0),j}+u_x^{(0),j+1}d_x^j,\\
 \varphi_{0,x}^j\psi_{0,x}^j-\mathrm{id}_{{D'}_x^j}
 &={d'}_x^{j-1}v_x^{(0),j}+v_x^{(0),j+1}{d'}_x^j .
 \end{aligned}
$$
For $z\in\ker d_x^j$, the first difference sends $z$ to
$d_x^{j-1}u_x^{(0),j}z$. The second identity gives the same
conclusion for $z'\in\ker {d'}_x^j$. Hence
$$
 H^j(\psi_{0,x})H^j(\varphi_{0,x})=\mathrm{id}_{H^j(D_x^\bullet)},
 \hspace{3mm}\text{ and }\hspace{2mm}
 H^j(\varphi_{0,x})H^j(\psi_{0,x})=\mathrm{id}_{H^j({D'}_x^\bullet)} .
$$
The fibre complex of $Q(\varphi)$ is $\operatorname{Cone}(\varphi_{0,x})$.
The long exact cohomology sequence of the triangle
$$
 D_x^\bullet\xrightarrow{\varphi_{0,x}}{D'}_x^\bullet
 \longrightarrow\operatorname{Cone}(\varphi_{0,x})
 \longrightarrow D_x^\bullet[1]
$$
therefore shows that this complex is acyclic for every $x$. Its
finite-dimensional Laplacian is positive definite on every nonzero
fibre, with a uniform lower bound by compactness. By
\cite[Thm.~5.10]{BShW2023} the cohesive cone is acyclic.
Together with \cite[Thms.~8.9 and~8.11]{BShW2023}, this gives
$$
 0=\ch_{\BC}(Q(\varphi))=\ch_{\BC}(\EQ')-\ch_{\BC}(\EQ).
$$
We now construct the two primitives underlying these equalities.

We begin by studying the acyclic-cone formula, following \cite{Qiang2016}.
We first describe the rescaling for an arbitrary metrized cohesive
module $\EQ$. Write $v_q:=\mathbb{E}''_q$, $w_q:=\mathbb{E}'_{h,q}$,
$d:=v_0$, $\nabla_h:=v_1+w_1$ and $N|_{D^j}:=j\,\mathrm{id}_{D^j}$.
For $t>0$ set
$$
 \mathbb{E}''_t:=t^{N/2}\mathbb{E}''t^{-N/2}
              =\sum_{q\ge0}t^{(1-q)/2}v_q,\hspace{3mm}\text{ and }\hspace{2mm}
 \mathbb{A}_t:=\sum_{q\ge0}t^{(1-q)/2}(v_q+w_q).
$$
Here $\mathbb{A}_t$ is the Chern superconnection for $\mathbb{E}''_t$ and the
fixed metric $h$. For $J=1,N$ put
$$
 C_J(t):=\beta_{\BC}\STr(J e^{-\mathbb{A}_t^2}).
$$
Pulling the metric back by $t^{N/2}$ gives $h_t:=h\,t^N$ on the
original module, with $h_t^{-1}\dot h_t=N/t$. As $N$ commutes
with $t^{N/2}$, metric variation gives
$$
 t\,C_1'(t)=-\mathcal{D} C_N(t),\hspace{3mm}\text{ and }\hspace{2mm} C_1(1)=\Ch(\EQ,h).
$$

Suppose for the moment that $(D^\bullet,d)$ is acyclic on each fibre.
Write $R_t:=\mathbb{A}_t^2-t\Delta_h$, where
$\Delta_h:=dd^{\dagger_h}+d^{\dagger_h}d\ge\delta\,\mathrm{id}$
for some $\delta>0$ and $R_t$ has positive exterior degree. The
coefficients of $R_t$ and their derivatives grow at most polynomially
for $t\ge1$. With $\Sigma_j:=\{s_i\ge0:\sum_{i=0}^j s_i=1\}$,
the following expansion then terminates in exterior degree $2n$,
$$
 e^{-\mathbb{A}_t^2}=\sum_{j=0}^{2n}(-1)^j
 \int_{\Sigma_j}e^{-s_0t\Delta_h}R_t e^{-s_1t\Delta_h}
        \cdots R_t e^{-s_jt\Delta_h}\,ds_1\cdots ds_j,
$$
where we note that the term for $j=0$ is $e^{-t\Delta_h}$. Differentiating a factor in the
heart kernel has the effect of inserting a derivative of $\Delta_h$, which further subdivides its time
interval. Thus for every $\ell$, there are constants $c_\ell,M_\ell$
such that
$$
 \|e^{-\mathbb{A}_t^2}\|_{C^\ell}\le
 c_\ell(1+t)^{M_\ell}e^{-\delta t}\hspace{3mm}(t\ge1).
$$
In particular $C_1(t)$ tends to zero and $C_N(t)$ is (smoothly) integrable
against $dt/t$ on $[1,\infty)$. By integrating, we have the identities
$$
 \Ch(\EQ,h)=\mathcal{D} I_{\EQ},\hspace{3mm}\text{ and }\hspace{2mm}
 I_{\EQ}:=\int_1^\infty C_N(t)\,\frac{dt}{t},
$$
which should be compared with those obtained by \cite[Thm.~4.21]{Qiang2016}. Our heat parameter here is
$t=s^2$ in terms of the rescaling parameter $s$, so $dt/t=2\,ds/s$ and we apply the normalization of \cite{KTY2026}.
Applying it to the cone with its orthogonal metric gives
$$
 \Ch^{p,p}(Q(\varphi))=\bar\partial\partial U^{p-1,p-1},
 \hspace{3mm}\text{ and }\hspace{2mm} U^{p-1,p-1}:=\frac{1}{2\pi i}
             [I_{Q(\varphi)}]^{p-1,p-1}.
$$
We next deform the cone of $\varphi$ to the split cone.
Here $\varphi$ may be any closed degree-zero morphism. Consider the distinguished triangles
$$
 \EQ\xrightarrow{r\varphi}\EQ'\longrightarrow Q_r
                  \longrightarrow\EQ[1],\hspace{3mm}\text{ and }\hspace{2mm}
 Q_r:=\operatorname{Cone}(r\varphi),\quad 0\le r\le1.
$$
All the cones have underlying graded bundle
${D'}^\bullet\oplus D^\bullet[1]$, with the fixed orthogonal sum
metric. Write $P$ for projection onto the first summand and
$\mathbb{F}_{Q_r}$ for the corresponding curvature. For $r>0$ the map
$g_r:=\operatorname{diag}(r,1)$ is an isomorphism $Q_1\to Q_r$.
The pullback metric on $Q_1$ has logarithmic derivative $2P/r$.
Since $P$ commutes with $g_r$, metric variation yields
$$
 \frac{d}{dr}\Ch(Q_r)=-\frac{2}{r}\mathcal{D}\,b_\varphi(r),
 \hspace{3mm}\text{ and }\hspace{2mm}
 b_\varphi(r):=\beta_{\BC}\STr(Pe^{-\mathbb{F}_{Q_r}}).
$$
At $r=0$ the cone splits and $b_\varphi(0)=\Ch(\EQ',h')$ is
closed. Hence we may subtract $b_\varphi(0)$ inside $\mathcal{D}$.
The difference is $O(r)$ in every smooth norm, since the family of
superconnections on the fixed graded bundle is smooth at zero.

For the shifted metric, let
$S(\alpha\otimes v):=(-1)^{\deg\alpha}\alpha\otimes sv$, where
$s$ reindexes the fibre. Both $\mathbb{E}''$ and $\mathbb{E}'_h$
transform by $\mathbb{A}\mapsto-S\mathbb{A}S^{-1}$. The curvature is conjugated by
$S$ and the grading involution changes sign. Consequently
$$
 \Ch(Q_0)=\Ch(\EQ',h')-\Ch(\EQ,h).
$$
Integrating from $0$ to $1$ gives the cone-to-split formula
$$
 \Ch^{p,p}(Q(\varphi))-
  \bigl(\Ch^{p,p}(\EQ',h')-\Ch^{p,p}(\EQ,h)\bigr)
  =\bar\partial\partial V^{p-1,p-1},
$$
where
$$
 V^{p-1,p-1}:=-\frac{2}{2\pi i}
   \left[\int_0^1\bigl(b_\varphi(r)-b_\varphi(0)\bigr)
                         \frac{dr}{r}\right]^{p-1,p-1}.
$$
For the homotopy equivalence $\varphi$, subtracting the two formulas
now gives
$$
 T_\varphi^{p-1,p-1}
 :=U^{p-1,p-1}-V^{p-1,p-1}
 =\frac{1}{2\pi i}\left[I_{Q(\varphi)}
   +2\int_0^1\bigl(b_\varphi(r)-b_\varphi(0)\bigr)\frac{dr}{r}
   \right]^{p-1,p-1}.
$$
In degree zero there is no incoming $\bar\partial\partial$. The
two components agree because the fibre complexes have equal Euler
characteristics, hence equal virtual ranks.

To now compute the numerical charge we return to the \hyperref[setup:main]{Main~Setup}.
Choose $\partial$- and $\bar\partial$-closed forms for $H_X$
and $\td_{\BC}(N_X)^{-1}$. Using the same symbols for these
representatives, put
$
 W:=e^{-(b+ia)H_X}\td_{\BC}(N_X)^{-1},
 T_\varphi:=\sum_{p=1}^n T_\varphi^{p-1,p-1}$ and thus we see every component of $W$ has even total degree, so 
$$
 W\wedge\bigl(\Ch(\EQ',h')-\Ch(\EQ,h)\bigr)
    =\bar\partial\partial(W\wedge T_\varphi).
$$
In particular, for each $0\le j\le n$,
$$
 \bigl[[W\wedge\Ch(\EQ',h')]^{j,j}\bigr]_{\mathrm{BC}}
 =\bigl[[W\wedge\Ch(\EQ,h)]^{j,j}\bigr]_{\mathrm{BC}}
 \quad\text{in }H_{\mathrm{BC}}^{j,j}(X;\mathbb{C}).
$$
For $n\ge1$, taking the top degree, using $d_X\partial=\bar\partial\partial$,
and applying Stokes' theorem on compact $X$ gives
$$
 \begin{aligned}
 \ZLi(\EQ')-
 \ZLi(\EQ)
  &=-\int_X\bar\partial\partial
            [W\wedge T_\varphi]^{n-1,n-1}\\
  &=-\int_X d_X\!\left(\partial[W\wedge T_\varphi]^{n-1,n-1}\right)=0 .
 \end{aligned}
$$
For $n=0$ the assertion follows from equality of the virtual ranks. Using
the closed coefficient forms of \eqref{eqn:Gamma} instead gives
$\Gamma^N_{k,H_X,b}(\EQ')=\Gamma^N_{k,H_X,b}(\EQ)$ for every $k$.
For any transported charge, $\alpha\varphi$ is an isomorphism, whence
$[\,\alpha\EQ'\,]=[\,\alpha\EQ\,]$ in $K_0(Y)$ and
$Z_{\CX}(\EQ')=Z_{\CX}(\EQ)$.
\end{proof}
Independence of metrizations and additivity of Bott–Chern classes for triangles and cohesive cones are given by the following.
\begin{corollary}\label{cor:character-additive}
The class $\ch_{\BC}(\EQ)$ depends only on the isomorphism class of
$B(\EQ)$. For every distinguished triangle
$\EQ_1\to\EQ_2\to\EQ_3\to\EQ_1[1]$ in $\HC$,
$$
 \ch_{\BC}(\EQ_2)=\ch_{\BC}(\EQ_1)+\ch_{\BC}(\EQ_3).
$$
If $\omega$ is a K\"ahler form, the numbers
$$
 \gamma_{p,\omega}(\EQ)
   :=\int_X\Ch^{p,p}(\EQ,h)\wedge\frac{\omega^{n-p}}{(n-p)!},
 \hspace{3mm} 0\le p\le n,
$$
are invariant under weak equivalences and additive on triangles.
\end{corollary}
\begin{proof}
A change of diagonal splitting gives a closed isomorphism of the
two split models. More generally, full faithfulness of $B$ lifts any
isomorphism of derived objects to an isomorphism in $\HC$, hence
to a closed morphism with a homotopy inverse.
Lem.~\ref{lem:cohesive-cone-numerical-charge} applies with arbitrary
metrics. The cone-to-split formula in its proof holds for every
closed degree-zero morphism. It gives the asserted identity since
every distinguished triangle is isomorphic to a cone triangle.
See \cite[Prop.~4.24 and Thm.~4.25]{Qiang2016} and
\cite[Thms.~8.11--8.12]{BShW2023}.
The assertion for $\gamma_{p,\omega}$ follows by integration against
the closed form $\omega^{n-p}/(n-p)!$.
\end{proof}

\subsubsection{The heat integral with cohomology}
For an acyclic cone the heat operator tends to zero. In the presence
of cohomology, the grading operator weights the limiting Chern form
of each cohomology bundle by its degree. We subtract this limit
before integrating.
\begin{remark}
Under the constant-rank hypothesis of Prop.~\ref{prop:bc-heat-cohomology},
the integral in \eqref{eq:v5-tail} converges in $C^\infty$.
For a holomorphic resolution of the direct image of a vector bundle
under a closed complex immersion, Bismut obtains large-time limits
of the superconnection Chern forms as currents supported on the image
\cite[Thms.~3.2, 4.1 and~4.3]{Bismut1990}.
For the associated Bott--Chern current see
\cite[Thms.~1.5 and~2.5]{BismutGilletSoule1990}.
For Chern currents of generically exact complexes of holomorphic
vector bundles see \cite[Thm.~5.1]{LarkangWulcan2022}.
\end{remark}

Suppose that each $d_j\colon D^j\to D^{j+1}$ has locally constant
rank. On a connected compact K\"ahler manifold this holds for every
solution of the scalar equation by
Thm.~\ref{thm:hym-parallelism}, and hence for every representative of an object admitting
a solution. Indeed the fibre cohomology groups are preserved by weak
equivalences, as in the proof of
Lem.~\ref{lem:cohesive-cone-numerical-charge}. Starting in the lowest
degree, use
$$
 \operatorname{rk}d_j=\operatorname{rk}D^j
   -\dim H^j(D_x^\bullet,d_x)-\operatorname{rk}d_{j-1}
$$
as in \cite{KTY2026}.

Put $L:=d+d^{\dagger_h}$, $H:=\ker L$ and let $P_H$ be orthogonal
projection onto $H$. Fibrewise Hodge theory identifies $H^j$ with
$\ker d_j/\operatorname{im}d_{j-1}$. The connection $\nabla_D''$
preserves cycles and boundaries, and its square $-[d,v_2]$ induces
zero on their quotient. The exterior filtration of $B(\EQ)$ has
first page $\mathscr{A}_X^{0,p}(H^j)$ with this induced Dolbeault
operator. The Dolbeault lemma leaves only the column $p=0$ on the
second page, identifying the sheaf of holomorphic sections of $H^j$
with $\mathscr{H}^j(B(\EQ))$. The Chern connection of $H$ with the
induced metric is $\nabla^H:=P_H\nabla_h|_H$
\cite[Prop.~8.7]{BShW2023}.
The following result describes first-transgression formulae in the non-acyclic case.
\begin{proposition}\label{prop:bc-heat-cohomology}
Under the constant-rank hypothesis above, let $C_J(t)$ be as in the
proof of Lem.~\ref{lem:cohesive-cone-numerical-charge} and set
$$
 C_J^H:=\beta_{\BC}\STr_H\bigl(J|_H e^{-(\nabla^H)^2}\bigr),
 \hspace{3mm} J=1,N.
$$
Then $C_J(t)=C_J^H+O_{C^\ell}(t^{-1/2})$ for every $\ell\ge0$.
In particular, with convergence in $C^\infty$,
\begin{equation}\label{eq:v5-tail}
 \Ch(\EQ,h)-C_1^H=\mathcal{D} I_{\EQ},\hspace{3mm}\text{ and }\hspace{2mm}
 I_{\EQ}:=\int_1^\infty\bigl(C_N(t)-C_N^H\bigr)\frac{dt}{t}.
\end{equation}
\end{proposition}

\begin{proof}
For $J=1$ the estimate is \cite[Thm.~8.9, (8.40)]{BShW2023}.
We give the argument for both insertions. Put $\varepsilon:=t^{-1/2}$
and write
$$
 \mathbb{B}_\varepsilon:=\varepsilon \mathbb{A}_t
 =L+\varepsilon\nabla_h+\sum_{q\ge2}\varepsilon^q(v_q+w_q),
 \hspace{3mm}\text{ and }\hspace{2mm}
 \mathbb{B}_\varepsilon^2=L^2+\sum_{j\ge1}\varepsilon^j R_j,
$$
where $R_j$ has exterior degree $j$. Compactness and constant ranks
give a uniform spectral gap on $H^\perp$. For a small positively
oriented circle $\gamma$ enclosing only the zero spectral cluster, set
$$
 P_\varepsilon:=\frac{1}{2\pi i}
   \oint_\gamma(z-\mathbb{B}_\varepsilon^2)^{-1}\,dz,\hspace{3mm}\text{ and }\hspace{2mm}
 U_\varepsilon:=P_\varepsilon P_H+(1-P_\varepsilon)(1-P_H).
$$
If $H^\perp=0$ take $P_\varepsilon:=1$. The resolvent expansion about
$(z-L^2)^{-1}$ terminates since the ideal of forms of positive degree
is nilpotent. The resolvent identity gives
$P_\varepsilon^2=P_\varepsilon$, and the Bianchi identity gives
$[\mathbb{B}_\varepsilon,P_\varepsilon]=0$. Moreover
$P_\varepsilon=P_H+O(\varepsilon)$ in every smooth norm.
As $U_\varepsilon-1$ has positive exterior degree, $U_\varepsilon$
has a finite inverse series. The identity
$P_\varepsilon U_\varepsilon=U_\varepsilon P_H$ shows that
$U_\varepsilon^{-1}\mathbb{B}_\varepsilon U_\varepsilon$ preserves
$H\oplus H^\perp$ blockwise.

The coefficient of $\varepsilon$ in the conjugated superconnection
is $\nabla_h+[L,U'_0]$. Since $P_H L=LP_H=0$, the commutator
has zero $H$-block. Dividing by $\varepsilon$ shows that the
$H$-block of $U_\varepsilon^{-1}\mathbb{A}_tU_\varepsilon$ is
$\nabla^H+O(\varepsilon)$ with tensorial error. On $H^\perp$ its
square has the form $tL^2|_{H^\perp}+R_t^+$, where $R_t^+$ has
positive exterior degree and at most polynomial growth in $t$
in each smooth norm. The finite estimate in the proof of
Lem.~\ref{lem:cohesive-cone-numerical-charge} gives exponential
decay on this block. Finally,
$U_\varepsilon^{-1}JU_\varepsilon=J+O(\varepsilon)$ for $J=1,N$.
Taking the supertrace therefore proves the two estimates without
requiring $N$ to commute with $U_\varepsilon$.

Since $\nabla^H$ preserves the grading, $C_N^H$ is closed. Thus
$$
 t\,C_1'(t)=-\mathcal{D}\bigl(C_N(t)-C_N^H\bigr).
$$
The estimate for $J=N$ gives integrability in every smooth norm
against $dt/t$. Integrating from $1$ to infinity and using the limit
for $J=1$ gives \eqref{eq:v5-tail}.
\end{proof}

\begin{lemma}\label{lem:additive-classes}
For $\Upsilon(z):=\sum_{j\ge0}a_jz^j$ assume convergence of the matrix
series in $C^\infty$ for the curvatures being compared. This holds for
every entire function. On a compact K\"ahler manifold we have
$$
 \left[\beta_{\BC}\STr\Upsilon(\mathbb{F}_h)\right]_{\BC}^{p,p}
       =(-1)^p p!a_p\,\ch_{\BC,p}(B(\EQ))
$$
as in \cite{KTY2026}.
\end{lemma}
\begin{proof}
Write $K:=\mathbb{A}_h-\nabla_h$, $\mathbb{A}_s:=\nabla_h+sK$ and $\mathbb{F}_s:=\mathbb{A}_s^2$.
For $j\ge1$ the Bianchi identity gives
$$
 \frac{d}{ds}\STr(\mathbb{F}_s^j)
          =j\,d_X\STr(K\mathbb{F}_s^{j-1}).
$$
Thus only $j=p$ contributes to de Rham cohomology in degree $2p$,
since $\mathbb{F}_0$ is an ordinary curvature. Comparing with $e^{-\mathbb{F}_h}$
gives the formula in de Rham cohomology for polynomials, including degree zero. At $s=1$
the forms are of diagonal type and are separately closed, so injectivity
of the Bott--Chern map on a compact K\"ahler manifold
\cite[\S1.b]{Schweitzer2007} gives the
identity in Bott--Chern cohomology. For a convergent series take Taylor
polynomials and pass to the limit under the continuous de Rham harmonic
projection. The formula and Cor.~\ref{cor:character-additive} give
independence of the metric and the representative and additivity on triangles.
\end{proof}

\section{A direct calculation of the mass-Hom bound}\label{sec:direct}

Assume now that we are in the \hyperref[setup:main]{Main~Setup}.
For a fixed source we bound the sum of the dimensions of the Ext
groups by a constant times the mass of the target, first for
Li's family (Prop.~\ref{prop:graded}) and then throughout the
distinguished component (Cor.~\ref{cor:component}).

Let $\sigma_Y^{a,b}$ be the stability condition in \eqref{XCharge}
and $\sC^{a,b}$ its transport to $\HC$. We use the algebraic heart
of \cite[Thm.~5.4]{LLL}.

\begin{proposition}\label{prop:graded}
For every $\AQ\in\HC$ there exists a constant $C_{\AQ}>0$ such that
$$
 \sum_{j\in\ZZ}\dim_{\CC}H^j\underline{\mathrm{Hom}}^{\bullet}_{\CX}(\AQ,\FQ)
       \le C_{\AQ}\,m_{\sC^{a,b}}(\FQ)$$
       for every object $\FQ\in\HC.$
\end{proposition}

\begin{proof}
Write $\pi=q\circ f$, where $f\colon E^N\to W:=(\PP^1)^N$ is the
quotient by coordinate involutions and $q\colon W\to\PP^N$ is the
symmetric quotient. Put $\tau:=\sigma_W^{a,b}$ to ease some of the notation. Then, by \cite[(5.2) and (5.4)]{LLL}:
$$
 Z_\tau(\LL q^*M)
 =2^{-N}Z_{E^N}^{2a,2b}(\LL\pi^*M)
 =N!\,Z_{\PP^N}^{a,b}(M).
$$
The defining slicings show that $\LL q^*\RRd\iota_*$ takes each
semistable factor of $\mathscr{F}$ to a semistable object of the same phase.
The resulting triangles are therefore the Harder--Narasimhan
triangles of $\LL q^*\RRd\iota_*\mathscr{F}$. Hence
\begin{equation}\label{eq:mass-W}
 m_\tau(\LL q^*\RRd\iota_*\mathscr{F})=N!\,m_{\sigma_Y^{a,b}}(\mathscr{F}).
\end{equation}

By \cite[Prop.~5.1 and Thm.~5.4]{LLL}, $\tau$ lies in the same
connected component as a stability condition $\rho$ with heart
$$
 \mathcal{A}_{\mathrm{alg}}
 :=\langle S_I:I\subseteq\{1,\ldots,N\}\rangle_{\mathrm{ext}},
 \hspace{3mm}\text{ and }\hspace{2mm} S_I:=\mathscr{O}_W(I)[N-|I|],
$$
where $\mathscr{O}_W(I)$ has degree one on the factors in $I$ and zero on the
others. Indeed, one varies the two parameters continuously and then
rotates the slicing. By the definition of Bridgeland's distance
\cite[\S8]{Bridgeland2007},
$$
 m_\rho(T)\le e^{d(\rho,\tau)}m_\tau(T),\hspace{3mm}\text{ and }\hspace{2mm} d(\rho,\tau)<\infty.
$$
The finitely many $Z_\rho(S_I)$ have arguments in $(0,\pi]$. Choose
$\theta$ midway between the least and greatest of these arguments. Then
$$
 \delta:=\min_I\Re\bigl(e^{-i\theta}Z_\rho(S_I)\bigr)>0 .
$$
If $T\in\mathcal{A}_{\mathrm{alg}}$ has a filtration of length $\ell$
with factors among the $S_I$, additivity gives
$$ \ell\delta\le\Re(e^{-i\theta}Z_\rho(T))\le |Z_\rho(T)|. $$

For objects $L,T$ of the same derived category, write
$
h(L,T):=\sum_{j\in\ZZ}\dim_{\CC}\Hom(L,T[j]).
$
For a triangle $T'\to T\to T''\to T'[1]$, exactness of
$$
 \Hom(L,T'[j])\longrightarrow\Hom(L,T[j])
                  \longrightarrow\Hom(L,T''[j])
$$
gives $h(L,T)\le h(L,T')+h(L,T'')$. Applying $\Hom(-,L[j])$ gives
the analogous inequality in the first variable. Both sums are unchanged
by shifts.

For $m\ge0$, put $L_m:=q^*\mathscr{O}_{\PP^N}(-m)=\mathscr{O}_W(-m,\ldots,-m)$.
By the K\"unneth formula,
$$
 h(L_m,S_I)
 =\sum_j\dim_{\CC} H^j\bigl(W,\mathscr{O}_W(m,\ldots,m)\otimes\mathscr{O}_W(I)\bigr)
 =(m+2)^{|I|}(m+1)^{N-|I|}\le(m+2)^N .
$$
If $T$ is $\rho$-semistable, shift it into $\mathcal{A}_{\mathrm{alg}}$.
Its filtration gives $h(L_m,T)\le(m+2)^N|Z_\rho(T)|/\delta$.
Summing over the Harder--Narasimhan factors gives, for arbitrary $T$,
$$
 h(L_m,T)\le\frac{(m+2)^N}{\delta}\,m_\rho(T)
       \le\frac{(m+2)^N e^{d(\rho,\tau)}}{\delta}\,m_\tau(T).
$$
Since $q$ is finite flat of degree $N!$, the trace divided by $N!$
splits $\mathscr{O}_{\PP^N}\to q_*\mathscr{O}_W$. By the projection formula
$M$ is a direct summand of $\RRd q_*\LL q^*M$. Thus, with $M:=\RRd\iota_*\mathscr{F}$,
adjunction and \eqref{eq:mass-W} give
\begin{equation}\label{eq:line-bound}
 \begin{aligned}
 h(\mathscr{O}_Y(-m),\mathscr{F})&=h(\mathscr{O}_{\PP^N}(-m),M)
 \\
 &\le h(L_m,\LL q^*M)\\
 &\le C_m\,m_{\sigma_Y^{a,b}}(\mathscr{F}),
 \end{aligned}
\end{equation}
where we have that $C_m:=N!(m+2)^N e^{d(\rho,\tau)}/\delta.$
Represent $\alpha\AQ$ by a bounded complex $V^\bullet$ of vector bundles.
For each nonzero $V^r$, successive applications of Serre's theorem on
global generation give an exact sequence
$$
 0\longrightarrow K_r\longrightarrow P_{r,n}\longrightarrow\cdots
 \longrightarrow P_{r,0}\longrightarrow V^r\longrightarrow0,
 \hspace{3mm}\text{ and }\hspace{2mm} P_{r,i}:=\bigoplus_{m\ge0}\mathscr{O}_Y(-m)^{\oplus b_{r,i,m}},
$$
where the sums are finite. All the kernels are locally free. The complex
$P_r:=[P_{r,n}\to\cdots\to P_{r,0}]$ in degrees $-n,\ldots,0$ fits into
a triangle
$$
 K_r[n]\longrightarrow P_r\longrightarrow V^r
               \longrightarrow K_r[n+1].
$$
The last arrow vanishes since
$\Ext^{n+1}_Y(V^r,K_r)=H^{n+1}(Y,(V^r)^\vee\otimes K_r)=0$.
Hence $V^r$ is a direct summand of $P_r$. Using the filtrations by
terms of $V^\bullet$ and $P_r$, we obtain
$$
 \begin{aligned}
 \sum_j\dim_{\CC}H^j\underline{\mathrm{Hom}}^{\bullet}_{\CX}(\AQ,\FQ)
 &=h(\alpha\AQ,\alpha\FQ)
 \\
 &\le\sum_r h(V^r,\alpha\FQ)\\
 &\le\sum_{r,i,m}b_{r,i,m}\,h(\mathscr{O}_Y(-m),\alpha\FQ)\\
 &\le\left(\sum_{r,i,m} b_{r,i,m}C_m\right)
                         m_{\sC^{a,b}}(\FQ)
 \end{aligned}
$$
by \eqref{eq:line-bound} and \eqref{eq:mass}. Taking
$C_{\AQ}:=\max\{1,\sum_{r,i,m}b_{r,i,m}C_m\}$ proves the assertion.
In particular the term $j=0$ gives precisely the mass-Hom bound.
\end{proof}

\begin{corollary}\label{cor:component}
In the \hyperref[setup:main]{Main~Setup}, let $H_Y$ be the numerical
class of an ample line bundle on $Y$ and let
$\sigma_Y\in\Stab^\dagger_{H_Y}(D_{\mathrm{coh}}^b(Y))$. For every
$\AQ\in\HC$ there exists $C_{\AQ,\sC}>0$ such that
$$
 \sum_{j\in\ZZ}\dim_{\CC}H^j\underline{\mathrm{Hom}}^{\bullet}_{\CX}(\AQ,\FQ)
 \le C_{\AQ,\sC}\,m_{\sC}(\FQ)
 \hspace{3mm}\text{for every }\FQ\in\HC.
$$
\end{corollary}

\begin{proof}
Choose a projective embedding whose hyperplane class is a positive
multiple of $H_Y$ and take $\sigma_Y^{a,b}$ as in \eqref{XCharge}.
The two stability conditions lie in the same connected component.
Thus \eqref{eq:mass} and \cite[Rem.~7.3]{LLL} give
$$
 m_{\sC^{a,b}}(\FQ)=m_{\sigma_Y^{a,b}}(\alpha\FQ)
 \le e^{d(\sigma_Y^{a,b},\sigma_Y)}\,m_{\sC}(\FQ).
$$
Taking $C_{\AQ,\sC}:=e^{d(\sigma_Y^{a,b},\sigma_Y)}C_{\AQ}$ in
Prop.~\ref{prop:graded} proves the assertion.
\end{proof}

\section{Hermitian--Yang--Mills representatives and projective flatness}\label{sec:hym}
We return to a connected compact K\"ahler manifold $(X,\omega)$.
To prove Thm.~\ref{thm:pf-main} we first determine the cohomology
bundles of a solution of \eqref{eq:linear-hym}. The fibre differential
is parallel, so the equation restricts to the Hermitian--Einstein
equation on these bundles. Conversely we realize the connecting
morphisms in exterior degrees at least two. These terms do not enter
\eqref{eq:linear-hym}. Their products with their adjoints in
\eqref{eq:PF-mixed-coeff} determine the additional restrictions
imposed by projective flatness.

\begin{theorem}\label{thm:hym-parallelism}
Let $(X,\omega)$ be a connected compact K\"ahler manifold of complex
dimension $n\ge1$, let $\mathscr{F}\in D_{\mathrm{coh}}^b(X)$, and
fix $c_0,\lambda\in\RR$. Suppose that $\mathscr{F}$ admits an HYM
representative in the sense of Def.~\ref{def:hym-representative}.
Thus there exist
a cohesive module $\EQ:=(E^\bullet,\mathbb{E}'')\in\CX$, an isomorphism
$$
 \phi\colon B(\EQ)\xrightarrow{\ \sim\ }\mathscr{F}
             \quad\text{in }D_{\mathrm{coh}}^b(X),
$$
a diagonal splitting
$\mathscr{C}_X^\infty(E^\bullet)\simeq\mathscr{A}_X^{0,\bullet}(D^\bullet)$
and a positive graded Hermitian metric
$h:=\bigoplus_j h_j$ on $D^\bullet$ such that
\begin{equation}\label{eq:linear-hym}
 i\Lambda_\omega F_{\nabla_h}^{1,1}+c_0\Delta_h
 =\lambda\,\mathrm{id}_{D^\bullet},
 \hspace{3mm}\text{ and }\hspace{2mm} \Delta_h:=dd^{\dagger_h}+d^{\dagger_h}d .
\end{equation}
Here $d:=\mathbb{E}''_0=v_0$, $d^{\dagger_h}$ is its fibrewise adjoint,
and $\nabla_h:=\partial_h+\nabla_D''$ is the unitary connection with
$(0,1)$-part $\mathbb{E}''_1=\nabla_D''$.

Then the following hold.
\begin{enumerate}
\item For every such metrized representative, the differential $d$ is
parallel. More precisely, for every $j$, the map
$d_j:=d|_{D^j}\colon D^j\to D^{j+1}$ satisfies
$$
 D_h d_j
 =\nabla_{h_{j+1}}\circ d_j-(1\otimes d_j)\circ\nabla_{h_j}=0 .
$$
\item Each cohomology sheaf $\mathscr{H}^j(\mathscr{F})$ is locally
free. Every nonzero $\mathscr{H}^j(\mathscr{F})$ is slope-polystable
with respect to $\omega$, of slope
$$
 \mu_\omega\bigl(\mathscr{H}^j(\mathscr{F})\bigr)
 =\frac{\lambda}{2\pi}\operatorname{Vol}_\omega(X).
$$
\end{enumerate}
Here $\operatorname{Vol}_\omega(X):=\int_X\omega^n/n!$ and
$\deg_\omega(\mathscr{G}):=\int_X c_1(\mathscr{G})\wedge
\omega^{n-1}/(n-1)!$.
\end{theorem}

\begin{proof}
Let $D_h$ be the connection induced by $\nabla_h$ on
$\End(D^\bullet)$. By \eqref{eqn:SqZero2}, $D_h''d=0$ and $d^2=0$.
In particular,
$$
 \Delta_h d=dd^{\dagger_h}d=d\Delta_h,\hspace{3mm}\text{ and }\hspace{2mm}
 [i\Lambda_\omega F_{\nabla_h}^{1,1},d]
       =[\lambda\,\mathrm{id}-c_0\Delta_h,d]=0.
$$
The K\"ahler identity $(D_h')^*=i[\Lambda_\omega,D_h'']$ gives
$$
 (D_h')^*D_h'd
 =i\Lambda_\omega D_h''D_h'd
 =[i\Lambda_\omega F_{\nabla_h}^{1,1},d]=0.
$$
Taking the $L^2$-inner product with $d$ gives $\|D_h'd\|_{L^2}^2=0$.
Thus $D_hd=0$, which proves (1).

Both $d^{\dagger_h}$ and $\Delta_h$ are now parallel. Fibrewise
Hodge theory gives the orthogonal parallel splitting
$$
 D^j=\im d_{j-1}\oplus V^j\oplus\im d_j^{\dagger_h},
 \hspace{3mm}\text{ and }\hspace{2mm} V^j:=\ker\Delta_h|_{D^j}
            =\ker d_j\cap\ker d_{j-1}^{\dagger_h}
 \xrightarrow{\ \sim\ }\ker d_j/\im d_{j-1}
$$
with the last isomorphism induced by the quotient map. Write $P$ for
the projection onto $V^\bullet$.
Since $Pd=dP=0$, \eqref{eqn:SqZero2} gives
$$
 (\nabla_D''|_{V^\bullet})^2=-P[d,v_2]P=0.
$$
To identify the holomorphic bundles thus obtained, filter $B(\EQ)$ by
exterior degree. The first page and its differential are
$$
 E_1^{p,j}=\mathscr{A}_X^{0,p}(V^j),\hspace{3mm}\text{ and }\hspace{2mm}
 d_1^{p,j}=\nabla_D''|_{V^j}.
$$
By the Dolbeault lemma the second page is concentrated in $p=0$.
It follows that $\mathscr{H}^j(\mathscr{F})\simeq\mathscr{O}_X(V^j)$.
Restricting \eqref{eq:linear-hym} to $V^j$ gives
$i\Lambda_\omega F_{V^j}=\lambda\,\mathrm{id}_{V^j}$.
Thm.~\ref{thm:duy-classical} gives polystability, and taking
the trace and integrating gives
$2\pi\deg_\omega(V^j)=\lambda\,\operatorname{rk}(V^j)
\operatorname{Vol}_\omega(X)$.
\end{proof}
The existence of HYM-representatives on a fixed $\mathscr{F}$ in $D_{\mathrm{coh}}^b(X)$ is provided by the following
\begin{proposition}
\label{prop:hym-existence}
Let $(X,\omega)$ be a connected compact K\"ahler manifold of complex
dimension $n\ge1$, let $\mathscr{F}\in D_{\mathrm{coh}}^b(X)$, and fix
$c_0,\lambda\in\RR$. Suppose that every nonzero cohomology sheaf
$\mathscr{V}^j:=\mathscr{H}^j(\mathscr{F})$ is locally free and
slope-polystable with respect to $\omega$, of slope
$$
 \mu_\omega(\mathscr{V}^j)
       =\frac{\lambda}{2\pi}\operatorname{Vol}_\omega(X).
$$
Then $\mathscr{F}$ admits an HYM representative in the sense of
Thm.~\ref{thm:hym-parallelism}. More precisely, if $V^j$ denotes
the underlying smooth bundle of $\mathscr{V}^j$, one may choose
$\EQ:=(E^\bullet,\mathbb{E}'')\in\CX$ and an isomorphism
$\phi\colon B(\EQ)\xrightarrow{\sim}\mathscr{F}$ such that
$$
 D^j=V^j,\hspace{3mm}
 \mathbb{E}''_0=0,\hspace{3mm}\text{ and }\hspace{2mm}
 \mathbb{E}''_1=\bigoplus_j\bar\partial_{V^j}.
$$
The direct sum of Hermitian--Einstein metrics on the $V^j$ then
solves \eqref{eq:linear-hym} for every $c_0\in\RR$.
\end{proposition}

\begin{proof}
The zero object is represented by the zero cohesive module. Otherwise,
choose $m\le M$ to be the smallest and largest indices for which
$\mathscr{V}^j\ne0$, and put $\mathscr{F}_j:=\tau_{\le j}\mathscr{F}$.
We have
$$
 0\simeq\mathscr{F}_{m-1}\longrightarrow\mathscr{F}_m
 \longrightarrow\mathscr{F}_{m+1}\longrightarrow\cdots
 \longrightarrow\mathscr{F}_M\simeq\mathscr{F}.
$$
For each $m\le j\le M$ the truncation triangle
\eqref{eq:truncation-intro} is
\begin{equation}\label{eq:hym-truncation}
 \mathscr{F}_{j-1}\xrightarrow{\ i_j\ }\mathscr{F}_j
 \xrightarrow{\ p_j\ }\mathscr{V}^j[-j]
 \xrightarrow{\ \delta_j\ }\mathscr{F}_{j-1}[1].
\end{equation}
By the quotient description in \S\ref{sec:derived-notation},
this triangle is functorial in $\mathscr{F}$. In particular, $\mathscr{H}^k(i_j)$ is an isomorphism for $k<j$, and
$\mathscr{H}^j(p_j)$ identifies $\mathscr{H}^j(\mathscr{F}_j)$ with
$\mathscr{V}^j$. Hence $\mathscr{F}_m\simeq\mathscr{V}^m[-m]$.
Although $\mathscr{H}^k(\delta_j)=0$ for every $k$, the morphism
$\delta_j$ itself may be nonzero.

Let $\bm{\EuScript{L}}_j$ be the cohesive module with $V^j$ in
internal degree $j$ and superconnection $\bar\partial_{V^j}$. Its
associated complex $\mathscr{L}_j^\bullet:=B(\bm{\EuScript{L}}_j)$
is given by
$$
 \mathscr{L}_j^{j+p}=\mathscr{A}_X^{0,p}(V^j),\hspace{3mm}\text{ and }\hspace{2mm}
 d_{\mathscr{L}_j}=\bar\partial_{V^j},\hspace{3mm} 0\le p\le n .
$$
By the Dolbeault lemma, inclusion of holomorphic sections gives a
quasi-isomorphism $\mathscr{V}^j[-j]\to\mathscr{L}_j^\bullet$.
Write $\rho_j$ for its inverse in $D_{\mathrm{coh}}^b(X)$.
Equivalently, the usual shifted Dolbeault resolution, with
differential $(-1)^j\bar\partial_{V^j}$, maps isomorphically to
$\mathscr{L}_j^\bullet$ by multiplication by $(-1)^{jp}$ on
$(0,p)$-forms.
In particular we may take $\EQ_{\le m}:=\bm{\EuScript{L}}_m$.

Suppose that we have constructed $\EQ_{\le j-1}$ with diagonal
bundle $\bigoplus_{k=m}^{j-1}V^k$ with $V^k$ in degree $k$,
zero differential in exterior degree zero, and diagonal Dolbeault
operator in exterior degree one. Write
$\mathscr{E}_{j-1}^\bullet:=B(\EQ_{\le j-1})$ and fix the isomorphism
$\phi_{j-1}\colon\mathscr{E}_{j-1}^\bullet\xrightarrow{\sim}
\mathscr{F}_{j-1}$ already constructed. If $\mathscr{V}^j=0$,
\eqref{eq:hym-truncation} gives $\mathscr{F}_j\simeq\mathscr{F}_{j-1}$
and we keep the same model. Otherwise, consider the composite
$$
 u_j\colon\mathscr{L}_j^\bullet
 \xrightarrow{\ \rho_j\ }\mathscr{V}^j[-j]
 \xrightarrow{\ \delta_j\ }\mathscr{F}_{j-1}[1]
 \xrightarrow{\ (\phi_{j-1}[1])^{-1}\ }\mathscr{E}_{j-1}^\bullet[1].
$$
By \cite[Thm.~6.9]{BShW2023} and the shift in $\CX$,
$$
 H^1\underline{\mathrm{Hom}}^{\bullet}_{\CX}(\bm{\EuScript{L}}_j,\EQ_{\le j-1})
 \simeq\Hom_{\HC}(\bm{\EuScript{L}}_j,\EQ_{\le j-1}[1])
 \simeq\Hom_{D_{\mathrm{coh}}^b(X)}
       (\mathscr{L}_j^\bullet,\mathscr{E}_{j-1}^\bullet[1]).
$$
Choose a cocycle $\xi_j$ representing the class corresponding to
$u_j$. Since $|\xi_j|=1$, closedness means
\begin{equation}\label{eq:hym-cocycle}
 0=\dHom\xi_j
   =\mathbb{E}''_{\le j-1}\circ\xi_j+\xi_j\circ\bar\partial_{V^j}.
\end{equation}
Write $\xi_{kj}$ for its component from $V^j$ to $V^k$. A term of
exterior degree $q$ has total degree $q+k-j$. Consequently
\begin{equation}\label{eq:hym-exterior-degree}
 q+k-j=1,\hspace{3mm}\text{ and }\hspace{2mm}
 \xi_{kj}\in\Gamma\!\left(X,\mathscr{A}_X^{0,1+j-k}
                  \bigl(\Hom(V^j,V^k)\bigr)\right),\hspace{3mm} k<j.
\end{equation}
In particular $q=1+j-k\ge2$, and the component is zero if $q>n$.

On the direct sum of the underlying graded modules define
$$
 \mathbb{E}''_{\le j}:=
 \begin{pmatrix}
  \mathbb{E}''_{\le j-1}&\xi_j\\
  0&\bar\partial_{V^j}
 \end{pmatrix}.
$$
The off-diagonal entry satisfies
$\xi_j(\beta s)=(-1)^p\beta\wedge\xi_j(s)$ for a $(0,p)$-form $\beta$.
Thus this is a superconnection and, by \eqref{eq:hym-cocycle},
$$
 (\mathbb{E}''_{\le j})^2=
 \begin{pmatrix}
  (\mathbb{E}''_{\le j-1})^2&
    \mathbb{E}''_{\le j-1}\xi_j+\xi_j\bar\partial_{V^j}\\
  0&\bar\partial_{V^j}^{\,2}
 \end{pmatrix}=0.
$$
This defines $\EQ_{\le j}$. We check that it represents the required
truncation. Put $\mathscr{E}_j^\bullet:=B(\EQ_{\le j})$. The inclusion
and projection give a termwise split exact sequence of complexes
$$
 0\longrightarrow\mathscr{E}_{j-1}^\bullet
 \xrightarrow{\ \iota_j\ }\mathscr{E}_j^\bullet
 \xrightarrow{\ \pi_j\ }\mathscr{L}_j^\bullet\longrightarrow0 .
$$
For the graded splitting $s_j(t):=(0,t)$ one has
$$
 d_{\mathscr{E}_j}s_j(t)-s_jd_{\mathscr{L}_j}(t)
       =(\xi_jt,0)=\iota_j(\xi_jt).
$$
By \eqref{eq:split-boundary} the connecting morphism is represented
by $\xi_j$, viewed as a
chain map $\mathscr{L}_j^\bullet\to\mathscr{E}_{j-1}^\bullet[1]$.
Explicitly, if $\widetilde\xi_j$ denotes this chain map, then
$$
 \mathscr{E}_j^\bullet
 =\operatorname{Cone}\!\left(
 \mathscr{L}_j^\bullet[-1]\xrightarrow{\ \widetilde\xi_j[-1]\ }
                  \mathscr{E}_{j-1}^\bullet\right).
$$
The connecting map for the canonical inclusion and projection
therefore has class $u_j$. We obtain a morphism of
distinguished triangles
\begin{equation}
    \label{eqn: DistTrianglDiag}
\begin{tikzcd}[column sep=3.1em,row sep=2.7em]
 \mathscr{E}_{j-1}^\bullet
 \arrow[r,"\iota_j"]\arrow[d,"\phi_{j-1}"',"\sim"]
 &\mathscr{E}_j^\bullet
 \arrow[r,"\pi_j"]\arrow[d,dashed,"\phi_j"]
 &\mathscr{L}_j^\bullet
 \arrow[r,"u_j"]\arrow[d,"\rho_j"',"\sim"]
 &\mathscr{E}_{j-1}^\bullet[1]\arrow[d,"{\phi_{j-1}[1]}","\sim"']\\
 \mathscr{F}_{j-1}\arrow[r,"i_j"']
 &\mathscr{F}_j\arrow[r,"p_j"']
 &\mathscr{V}^j[-j]\arrow[r,"\delta_j"']
 &\mathscr{F}_{j-1}[1].
\end{tikzcd}
\end{equation}
Indeed, the right square in \eqref{eqn: DistTrianglDiag} commutes by the choice of $u_j$. Rotating
both triangles to put this square first and applying the morphism
axiom for triangles gives $\phi_j$. The upper cohomology sequence
gives
$$
 \begin{aligned}
 \mathscr{H}^k(\mathscr{E}_{j-1}^\bullet)
      &\xrightarrow[\sim]{\ \mathscr{H}^k(\iota_j)\ }
          \mathscr{H}^k(\mathscr{E}_j^\bullet) &&(k<j),\\
 \mathscr{H}^j(\mathscr{E}_j^\bullet)
      &\xrightarrow[\sim]{\ \mathscr{H}^j(\pi_j)\ }
          \mathscr{H}^j(\mathscr{L}_j^\bullet)\simeq\mathscr{V}^j,\\
 \mathscr{H}^k(\mathscr{E}_j^\bullet)&=0 &&(k>j).
 \end{aligned}
$$
Together with \eqref{eq:hym-truncation} these identities show that
$\mathscr{H}^k(\phi_j)$ is an isomorphism for every $k$. Hence
$\phi_j$ is an isomorphism in $D_{\mathrm{coh}}^b(X)$.

Taking $j=M$ gives $\EQ:=\EQ_{\le M}$ and
$\phi\colon B(\EQ)\xrightarrow{\sim}\mathscr{F}$. By
\eqref{eq:hym-exterior-degree} the resulting superconnection is
$$
 \mathbb{E}''=\bigoplus_j\bar\partial_{V^j}+\sum_{q=2}^n v_q,
 \hspace{3mm}\text{ and }\hspace{2mm}
 v_q:=\sum_{j-k=q-1}\xi_{kj}.
$$
Thus $d=0$ even when some of the extensions are nontrivial. Indeed, if $m<M$ the connecting map $\delta_{m+1}$ belongs to
$$
 \Hom(\mathscr{V}^{m+1}[-m-1],\mathscr{V}^m[-m+1])
 \simeq\Ext^2(\mathscr{V}^{m+1},\mathscr{V}^m)
 \simeq H^{0,2}_{\bar\partial}(X,\Hom(V^{m+1},V^m)),
$$
and is represented by the component $\xi_{m,m+1}$ of $v_2$.
In the next step, if $m+2\le M$, the superconnection takes the form
$$
 \mathbb{E}''_{\le m+2}=
 \begin{pmatrix}
 \bar\partial_{V^m}&\xi_{m,m+1}&\xi_{m,m+2}\\
 0&\bar\partial_{V^{m+1}}&\xi_{m+1,m+2}\\
 0&0&\bar\partial_{V^{m+2}}
 \end{pmatrix}.
$$
The entries on the first superdiagonal have exterior degree two.
The upper right entry has exterior degree three and satisfies
$$
 \bar\partial_{V^m}\xi_{m,m+2}
 +\xi_{m,m+2}\bar\partial_{V^{m+2}}
 +\xi_{m,m+1}\xi_{m+1,m+2}=0
$$
by \eqref{eq:hym-cocycle}. Thus it is the whole column $\xi_{m+2}$
that represents the connecting morphism to the previous truncation.

Finally, Thm.~\ref{thm:duy-classical} gives Hermitian--Einstein
metrics $h_j$ with
$$
 i\Lambda_\omega F_{h_j}
 =\frac{2\pi\mu_\omega(\mathscr{V}^j)}
        {\operatorname{Vol}_\omega(X)}\,\mathrm{id}_{V^j}
 =\lambda\,\mathrm{id}_{V^j}
$$
on the nonzero summands. For $h:=\bigoplus_j h_j$ the unitary connection
with $(0,1)$-part $\mathbb{E}''_1$ is the direct sum of these Chern
connections. Since $\Delta_h=0$,
$$
 i\Lambda_\omega F_{\nabla_h}^{1,1}+c_0\Delta_h
 =\bigoplus_j i\Lambda_\omega F_{h_j}
 =\lambda\,\mathrm{id}_{D^\bullet}.
$$
This proves the proposition.
\end{proof}

We can now state and prove Thm.~\ref{thm:derived-duy}.
\restatetheorem{thm:derived-duy}{\DerivedDUYStatement}
\begin{proof}
Thm.~\ref{thm:hym-parallelism} proves necessity and parallelism.
Prop.~\ref{prop:hym-existence} constructs the required representative.
\end{proof}

\subsection{The metric functional}\label{sec:metric-functional}
We give the variational formula for \eqref{eq:linear-hym} on a fixed cohesive module
with a fixed diagonal splitting, cf.~\cite{KTY2026}.
Write $d_j:=d|_{D^j}$, $dV_\omega:=\omega^n/n!$ and
$s:=h^{-1}\dot h$. The one-form on the space of pure graded metrics
$$
 \alpha_h(\dot h):=\int_X\operatorname{STr}
 \left(s\big(i\Lambda_\omega F_{\nabla_h}^{1,1}
           +c_0\Delta_h-\lambda\operatorname{id}_{D^\bullet}\big)\right)dV_\omega
$$
is closed. In fact, for a fixed metric $h_*$ its integral from $h_*$ to $h$ is
$$
 \sum_j(-1)^j M_{j,\lambda}(h_{*,j},h_j)
 +c_0\sum_j(-1)^{j+1}
       \big(\|d_j\|_{L^2,h}^2-\|d_j\|_{L^2,h_*}^2\big),
$$
where $M_{j,\lambda}$ is the integral of the ordinary trace term on $D^j$
with $c_0=0$.

To prove path independence of the latter integral, work on one summand
and write $D',D''$ for the operators on endomorphisms induced by $\nabla_h$.
For a two-parameter family set $s:=h^{-1}\partial_u h$ and
$t:=h^{-1}\partial_v h$. Then $\partial_u t-\partial_v s=-[s,t]$ and
$\partial_u F_{\nabla_h}^{1,1}=D''D's$. By Stokes' theorem, with
$\Omega:=\omega^{n-1}/(n-1)!$, we have
$$
\begin{aligned}
 \int_X\operatorname{tr}(tD''D's-sD''D't)\wedge\Omega
 &=-\int_X\operatorname{tr}\big(s(D'D''+D''D')t\big)\wedge\Omega\\
 &=-\int_X\operatorname{tr}\big(s[F_{\nabla_h}^{1,1},t]\big)\wedge\Omega\\
 &=\int_X\operatorname{tr}\big([s,t]F_{\nabla_h}^{1,1}\big)\wedge\Omega .
\end{aligned}
$$
This cancels the contribution of $\partial_u t-\partial_v s$.
The scalar term is closed since $\operatorname{tr}[s,t]=0$.
Only the $(1,1)$-component of the curvature enters, so the argument
applies also when $(\nabla_D'')^2\ne0$. The space of metrics is convex.
Moreover,
$$
 \frac{d}{du}\|d_j\|_{L^2,h}^2
 =\int_X\left(\operatorname{tr}(s_{j+1}d_jd_j^{\dagger_h})
       -\operatorname{tr}(s_jd_j^{\dagger_h}d_j)\right)dV_\omega.
$$
Multiplication by $(-1)^{j+1}$ and summation give the asserted formula.
Taking $s_j$ to be $(-1)^j$ times the difference of the two sides
of \eqref{eq:linear-hym} on $D^j$ proves that the critical metrics are precisely the solutions.

On the representative of Prop.~\ref{prop:hym-existence}, $d=0$ and $D^j=V^j$.
In this case we may take the ordinary sum $M^+:=\sum_j M_{j,\lambda}$.
Along $h_j(u):=h_j(0)e^{us_j}$, with $s_j$ self-adjoint for $h_j(0)$,
differentiation and integration by parts give
$$
 \frac{d^2}{du^2}M^+
 =\sum_j\int_X i\operatorname{tr}
       (s_jD''D's_j)\wedge\Omega
 =\sum_j\|\bar\partial_{\operatorname{End}V^j}s_j\|_{L^2,h_j(u)}^2 .
$$
Here $D's_j=(D''s_j)^{\dagger_{h_j(u)}}$.
Any two metrics are joined by such a path, taking the logarithm
of the positive endomorphism relating them. The ordinary trace pairing is nondegenerate on each summand, so
the critical points are the solutions of \eqref{eq:linear-hym}. By convexity these are
precisely the minima of $M^+$ on this representative.
The alternating sum need not be convex. On two trivial lines in degrees
zero and one with $d=0$, its second derivative along $h_j(u):=e^{uf_j}$
is $\|\bar\partial f_0\|_{L^2}^2-\|\bar\partial f_1\|_{L^2}^2$.

The condition on the representative is essential, as the following example desmontrates.
\begin{example}Consider an
elliptic curve and take a nonsplit extension
$0\to\mathscr{O}_X\to\mathscr{U}\xrightarrow{p}\mathscr{O}_X\to0$,
which exists since $H^1(X,\mathscr{O}_X)\ne0$, cf.~\cite{KTY2026}.
The complex $[\mathscr{U}\xrightarrow{p}\mathscr{O}_X]$ in degrees zero
and one represents $\mathscr{O}_X$. With the diagonal splitting defined by this complex of holomorphic
bundles, a solution of \eqref{eq:linear-hym} would make $p$
parallel by Thm.~\ref{thm:hym-parallelism}. The smooth orthogonal complement of
$\ker p$ would then be parallel, hence holomorphic, and $p$ would map it
isomorphically onto $\mathscr{O}_X$. This would split the extension
holomorphically. The representative $\mathscr{O}_X$ in degree zero
admits the flat metric.
\end{example}

\subsection{The Bogomolov--Gieseker inequality and projective flatness}
\label{sec:cohesive-BG}

Suppose that $n\ge2$. To relate this inequality to Bridgeland stability,
assume that we are in the \hyperref[setup:main]{Main~Setup} with
$[\omega]=H_X$. Put $\mathscr{F}:=B(\EQ)$ and write
$
 r:=\ch_{0,\BC}(\EQ)$ and $
 \ch_{k,\BC}(\EQ)=\sum_j(-1)^j\ch_{k,\BC}(\mathscr{H}^j(\mathscr{F})).$
With $c_1:=\ch_{1,\BC}(\EQ)$ and
$c_2:=\tfrac12c_1^2-\ch_{2,\BC}(\EQ)$, set
\begin{equation}\label{eq:cohesive-discriminant}
 \begin{aligned}
 \Delta_\omega(\EQ)
 &:=\int_X\bigl(2r c_2-(r-1)c_1^2\bigr)
                     \wedge\frac{\omega^{n-2}}{(n-2)!}\\
 &=\int_X\bigl(c_1^2-2r\ch_{2,\BC}(\EQ)\bigr)
                     \wedge\frac{\omega^{n-2}}{(n-2)!}.
 \end{aligned}
\end{equation}
In particular, $\Delta_\omega(\EQ[1])=\Delta_\omega(\EQ)$.

Let $\sigma_Y$ be as in
Thm.~\ref{thm:main-mass}. For every semistable object $\EQ$ of the transported
stability condition, the full numerical support property gives
\begin{equation}\label{eq:BG-support-bound}
 |\Delta_\omega(\EQ)|\le C_1\|[\EQ]\|^2\le C_2|\ZC(\EQ)|^2 .
\end{equation}
Indeed, by Riemann--Roch \cite{BShW2023} the Chern character identifies the rational
numerical Grothendieck group with cycles modulo numerical equivalence
with rational coefficients. Thus \eqref{eq:cohesive-discriminant}
is a quadratic form on the finite-dimensional numerical space.
The first inequality follows by taking its maximum in absolute value
on the unit sphere. The second is the support property.

The estimate \eqref{eq:BG-support-bound} does not imply that
\eqref{eq:cohesive-discriminant} is nonnegative.
For instance, let $Y:=\PP^3$ with the identity embedding and take
$m\ge4$ an integer, $b:=m/2$, $a:=m/(2\sqrt3)>a_0$. Then
$$
 Z_Y^{a,b}(\mathscr{O}_Y(k))=-\tfrac16(k-b-ia)^3,\hspace{3mm}\text{ and }\hspace{2mm}
 Z_Y^{a,b}(\mathscr{O}_Y)=Z_Y^{a,b}(\mathscr{O}_Y(m)).
$$
Both line bundles are stable. Indeed, their pullbacks to the product
of elliptic curves are stable by \cite[\S4.2]{LLL}, and the finite
faithfully flat pullback preserves the slices and detects nonzero
objects. Their phases differ by an even integer. The nonzero maps
$\mathscr{O}_Y\to\mathscr{O}_Y(m)$ and $\mathscr{O}_Y(m)\to\mathscr{O}_Y[3]$ give
$0<\phi(\mathscr{O}_Y(m))-\phi(\mathscr{O}_Y)<3$ by stability and Serre duality.
Consequently
$$
 \alpha\EQ\simeq\mathscr{O}_Y[2]\oplus\mathscr{O}_Y(m)
 \quad\text{is polystable},\hspace{3mm}\text{ and }\hspace{2mm}
 \Delta_\omega(\EQ)=m^2-2\cdot2\cdot\tfrac{m^2}{2}=-m^2.
$$
The two cohomology bundles have different slopes, so
Thm.~\ref{thm:hym-parallelism} excludes an HYM representative.
Even a stable object need not admit one, as the skyscraper sheaves
are stable by \cite[Thm.~6.2]{LLL} and fail to be locally free.
Conversely,
$\mathscr{O}_X\oplus\mathscr{O}_X[1]$ admits a flat representative with $\lambda=0$
and has zero central charge, so it cannot be semistable.

\subsection{The full projective curvature of a cohesive module}
\label{sec:full-cohesive-curvature}

We return to the compact K\"ahler case with $n\ge2$ and
$D^\bullet\ne0$. The discriminant in \eqref{eq:cohesive-discriminant} is computed
from the alternating sum of the Chern characters. For an HYM
representative of a nonzero object, the cohomology bundles have
a common Einstein constant. We may therefore apply the
Chern--Weil identity to their ordinary direct sum. This gives
the nonnegative discriminant $\Delta_\omega^+$ of
\eqref{eq:BG-positive}.

Fix a diagonal splitting and
a positive graded Hermitian metric $h:=\bigoplus_j h_j$ on $D^\bullet$.
Write
$$
 v_0:=d,\hspace{3mm} v_1:=\nabla_D'',\hspace{3mm}
 w_0:=d^{\dagger_h},\hspace{3mm} w_1:=\partial_h,\hspace{3mm}\text{ and }\hspace{2mm}
 w_p:=v_{p,h}^*\quad(p\ge2),
$$
where $w_p$ denotes the $(p,0)$-part of $\mathbb{E}'_h$.
By Prop.~\ref{prop:chern-superconnection} and Def.~\ref{def:chern-superconnection},
$$
 \mathbb{E}''=\sum_{q=0}^n v_q,\hspace{3mm}
 \mathbb{E}'_h=\sum_{p=0}^n w_p,\hspace{3mm}\text{ and }\hspace{2mm}
 \mathbb{A}_h:=\mathbb{E}''+\mathbb{E}'_h .
$$
By Lem.~\ref{lem:chern-supercurvature}, the full curvature is
\begin{equation}\label{eq:all-supercurvature}
 \mathbb{F}_h:=\mathbb{A}_h^2=[\mathbb{E}'',\mathbb{E}'_h]
               =\sum_{p,q=0}^n \mathbb{F}_h^{p,q},\hspace{2mm}\text{ where }\hspace{2mm}
 \mathbb{F}_h^{p,q}:=[v_q,w_p]\in
 \Gamma\!\left(X,\mathscr{A}_X^{p,q}
                       (\End^{p-q}D^\bullet)\right).
\end{equation}
Indeed, the internal degrees of $v_q$ and $w_p$ are $1-q$ and $p-1$,
respectively. Both operators are odd for the total parity. Thus
$[v_q,w_p]=v_qw_p+w_pv_q$, with the Koszul rule for the products.
In particular, the first components, with $p$ indexing the rows and
$q$ the columns, are
\begin{equation}\label{eq:supercurvature-table}
 \left(\mathbb{F}_h^{p,q}\right)_{0\le p,q\le2}=
 \begin{pmatrix}
 \Delta_h & [\nabla_D'',d^{\dagger_h}] & [v_2,d^{\dagger_h}]\\
 [\partial_h,d]&F_{\nabla_h}^{1,1}&[v_2,\partial_h]\\
 [d,w_2]&[\nabla_D'',w_2]&[v_2,w_2]
 \end{pmatrix}.
\end{equation}
Thus the part of exterior degree two is
$[v_2,d^{\dagger_h}]+F_{\nabla_h}^{1,1}+[d,w_2]$.
The HYM equation \eqref{eq:linear-hym} uses only $\mathbb{F}_h^{0,0}$ and
the contraction of $\mathbb{F}_h^{1,1}$.

\begin{definition}\label{def:pf}
A metrized cohesive module $(\EQ,h)$ on $X$ is \emph{projectively flat}
if the full curvature of $\mathbb{A}_h$ vanishes modulo scalar endomorphisms.
\end{definition}
There are a few equivalent formulations of this condition. A convenient one states that
there are scalar forms
$\eta_q\in\Gamma(X,\mathscr{A}_X^{q,q})$ such that
\begin{equation}\label{eq:PF-full}
\mathbb{F}_h=\eta\,\mathrm{id}_{D^\bullet},\hspace{3mm}\text{ and }\hspace{2mm}
 \eta:=\sum_{q=0}^n\eta_q .
\end{equation}
Indeed, a scalar endomorphism has internal degree zero. Thus the
component equations are
\begin{equation}\label{eq:PF-full-components}
 \begin{cases}
 [v_q,w_p]=0 & (p\ne q),\\
 dd^{\dagger_h}+d^{\dagger_h}d=\eta_0\,\mathrm{id},\\
 F_{\nabla_h}^{1,1}=\eta_1\,\mathrm{id},\\
 [v_q,v_{q,h}^*]=\eta_q\,\mathrm{id} & (2\le q\le n).
 \end{cases}
\end{equation}
The scalar form is the same on all graded summands. The induced
superconnection on endomorphisms satisfies
$[\mathbb{A}_h,[\mathbb{A}_h,u]]=[\mathbb{F}_h,u]$. To check its flatness, first test
$[\mathbb{F}_h,u]=0$ on the projections onto the $D^j$. This forces
$\mathbb{F}_h^{p,q}=0$ for $p\ne q$. The remaining coefficients have even
exterior degree, so their brackets with all local matrix units are
ordinary commutators. Vanishing of these commutators is equivalent
to \eqref{eq:PF-full}. The Bianchi identity $[\mathbb{A}_h,\mathbb{F}_h]=0$ then gives
$d_X\eta=0$, where $d_X$ is the exterior derivative. By bidegree,
$\partial\eta_q=\bar\partial\eta_q=0$ for every $q$.

Put $r_j:=\operatorname{rk}D^j$,
$r:=\sum_j(-1)^jr_j$ and $R_D:=\sum_j r_j$. For $r\ne0$,
\eqref{eq:PF-full} is precisely the vanishing of the
\emph{supertrace-free part} of the curvature,
\begin{equation}\label{eq:PF-str}
 \mathbb{F}_h^\circ:=\mathbb{F}_h-\frac{1}{r}\STr(\mathbb{F}_h)\,\mathrm{id}_{D^\bullet}=0,
 \hspace{3mm}\text{ and }\hspace{2mm} \STr(\mathbb{F}_h):=\sum_j(-1)^j\operatorname{tr}(\mathbb{F}_h|_{D^j\to D^j}).
\end{equation}
Here $\STr(\mathrm{id})=r$. In particular, requiring
$\STr(\mathbb{F}_h)=0$ would impose a different equation. When $r=0$, every
scalar endomorphism already has supertrace zero. In this case we use
the quotient by the scalar line, or equivalently, for $R_D>0$,
$$
 \mathbb{F}_h-\frac{1}{R_D}\operatorname{tr}_{D^\bullet}(\mathbb{F}_h)\,
                \mathrm{id}_{D^\bullet}=0,
$$
where the trace is the ordinary trace on the direct sum.

\subsubsection{The diagonal components}\label{sec:diagonal-components}
For $q\ne1$, $v_q$ and $w_q$ are tensorial. Graded cyclicity gives
$\STr[v_q,w_q]=0$. The off-diagonal components have nonzero
internal degree and hence have zero supertrace as well. Consequently
\begin{equation}\label{eq:PF-determinant}
 \STr \mathbb{F}_h=\STr F_{\nabla_h}^{1,1}=F_{\det D^\bullet},\hspace{3mm}\text{ and }\hspace{2mm}
 \det D^\bullet:=\bigotimes_j(\det D^j)^{(-1)^j}.
\end{equation}
Indeed, the $(0,2)$-curvature of the determinant vanishes by
$(\nabla_D'')^2=-[d,v_2]$, and similarly in bidegree $(2,0)$.
Taking the supertrace of \eqref{eq:PF-full-components} gives
$$
 r\eta_q=0\quad(q\ne1),\hspace{3mm}\text{ and }\hspace{2mm} r\eta_1=F_{\det D^\bullet}.
$$
Thus for a pure graded metric and $r\ne0$ the scalar $(1,1)$-form
in the ordinary projective flatness equation is forced by the full
system.

For the remaining components, choose a local unitary basis of $(1,0)$-forms and write,
for $q\ge2$,
$$
 v_q=\sum_{|J|=q}\bar\theta^J T_{q,J},\hspace{3mm}
 w_q=\varepsilon_q\sum_{|I|=q}\theta^I T_{q,I}^{\dagger_h},
 \hspace{3mm}\text{ and }\hspace{2mm} \varepsilon_q:=(-1)^{q(q+1)/2}.
$$
The sign follows from \cite[(4.33)--(4.35), (7.15)]{BShW2023}.
The same notation applies to $q=0$ with $T_{0,\varnothing}:=d$.
For $p,q\ne1$ the coefficient of $\theta^I\wedge\bar\theta^J$ is
\begin{equation}\label{eq:PF-mixed-coeff}
 (\mathbb{F}_h^{p,q})_{I\bar J}=\varepsilon_p
 \left((-1)^p T_{q,J}T_{p,I}^{\dagger_h}
       +(-1)^{(p-1)q}T_{p,I}^{\dagger_h}T_{q,J}\right).
\end{equation}
In the first product the signs from passing the endomorphism through
$\theta^I$ and then reordering the forms multiply to
$(-1)^{(1-q)p+pq}=(-1)^p$. In particular, for $q\ne1$,
\begin{equation}\label{eq:PF-diag-coeff}
 (\mathbb{F}_h^{q,q})_{I\bar J}=\varepsilon_q
 \left(T_{q,I}^{\dagger_h}T_{q,J}
              +(-1)^q T_{q,J}T_{q,I}^{\dagger_h}\right).
\end{equation}
For odd $q\ge3$ the right hand side is an ordinary commutator.
Its ordinary trace vanishes, so scalarity implies $\mathbb{F}_h^{q,q}=0$.
For even $q\ge2$ it is an anticommutator. At virtual rank zero,
nonzero scalar anticommutators are possible.

There is a further restriction on the graded ranks in this case.
Suppose $T:=T_{q,I}\ne0$ at $x$ for some even $q\ge2$ and write
$T^\dagger:=T^{\dagger_h}$. By scalarity and the ordinary trace,
$$
 T^\dagger T+TT^\dagger=c\,\mathrm{id},\hspace{3mm}\text{ and }\hspace{2mm}
 c:=\frac{2}{R_D}\operatorname{tr}(T^\dagger T)>0.
$$
Commuting this identity with $T$ gives $[T^2,T^\dagger]=0$.
Thus $T^2$ is normal and, since $T$ lowers degree, nilpotent.
Hence $T^2=0$. For $K:=\ker T$ we have
$D_x^\bullet=K\oplus T^\dagger K$ orthogonally, since
$u=c^{-1}TT^\dagger u+c^{-1}T^\dagger Tu$ and $Tu\in K$.
Moreover $TT^\dagger|_K=c\,\mathrm{id}_K$. As $T^\dagger$ raises
degree by $q-1$, we obtain
$$
 \sum_j r_j t^j=(1+t^{q-1})\sum_j\dim(K\cap D_x^j)t^j .
$$
We are now ready to characterize the existence of a projectively flat HYM representative.
\begin{theorem}\label{thm:cohesive-PF}
Suppose that $0\ne\mathscr{F}$ admits an HYM representative as in
Thm.~\ref{thm:hym-parallelism}. Let $V:=\bigoplus_j V^j$ be the
direct sum of its harmonic bundles, with the induced connection, and
put $R:=\operatorname{rk}V$. Then
\begin{equation}\label{eq:BG-positive}
 \begin{aligned}
 \Delta_\omega^+(\mathscr{F})
 &:=\int_X\bigl(2R c_2(V)-(R-1)c_1(V)^2\bigr)
                           \wedge\frac{\omega^{n-2}}{(n-2)!}\\
 &=\frac{R}{4\pi^2}\int_X
 \left|F_V-\frac{\operatorname{tr}F_V}{R}\,\mathrm{id}_V\right|^2
                                  \frac{\omega^n}{n!}\ge0.
 \end{aligned}
\end{equation}
If the nonzero cohomology sheaves occur in degrees of one parity,
then $\Delta_\omega^+(\mathscr{F})=\Delta_\omega(\EQ)$.

For every projectively flat representative with a pure graded metric,
$d=0$, $F_{\nabla_h}=\eta_1\,\mathrm{id}$ and
$\Delta_\omega^+(\mathscr{F})=0$. If $r\ne0$, then $\mathscr{F}$
admits a projectively flat HYM representative if and only if
\begin{equation}\label{eq:PF-criterion}
 \Delta_\omega^+(\mathscr{F})=0
 \hspace{3mm}\text{ and }\hspace{2mm}
 \mathscr{F}\simeq\bigoplus_j\mathscr{H}^j(\mathscr{F})[-j]
                     \quad\text{in }D_{\mathrm{coh}}^b(X).
\end{equation}
For arbitrary $r$, \eqref{eq:PF-criterion} characterizes existence
of a projectively flat HYM representative with $\eta_q=0$ for $q\ne1$.
\end{theorem}
\begin{proof}
Put $F_V^\circ:=F_V-R^{-1}\operatorname{tr}(F_V)\,\mathrm{id}_V$.
All summands have the same Einstein constant, so
$\Lambda_\omega F_V^\circ=0$. By Chern--Weil theory,
$$
 \begin{aligned}
 c_1(V)^2-2R\ch_2(V)
 &=\frac{1}{4\pi^2}
  \left[R\operatorname{tr}(F_V\wedge F_V)
        -\operatorname{tr}F_V\wedge\operatorname{tr}F_V\right]\\
 &=\frac{R}{4\pi^2}
        \left[\operatorname{tr}(F_V^\circ\wedge F_V^\circ)\right].
 \end{aligned}
$$
Here the brackets denote cohomology classes. Since $F_V^\circ$ is a
skew-Hermitian primitive $(1,1)$-form,
$$
 *F_V^\circ=-F_V^\circ\wedge\frac{\omega^{n-2}}{(n-2)!},\hspace{3mm}\text{ and }\hspace{2mm}
 -\operatorname{tr}(F_V^\circ\wedge *F_V^\circ)
          =|F_V^\circ|^2\,\frac{\omega^n}{n!}.
$$
This proves \eqref{eq:BG-positive}. In one parity,
$\ch_{\BC}(\EQ)=\pm\ch_{\BC}(V)$, and the sign disappears in
\eqref{eq:cohesive-discriminant}.

Let now $\mathbb{F}_h=\eta\,\mathrm{id}$. The function $\eta_0$ is constant
by the Bianchi identity and nonnegative since $\Delta_h\ge0$.
If $\eta_0>0$, then $s:=\eta_0^{-1}d^{\dagger_h}$ satisfies
$ds+sd=\mathrm{id}$. The first page of the exterior degree
filtration of $B(\EQ)$ would vanish, contrary to $\mathscr{F}\ne0$.
Thus $\Delta_h=0$ and $d=0$. In particular $(\nabla_D'')^2=0$.
The bundle $D^j$ with this holomorphic structure represents
$\mathscr{H}^j(\mathscr{F})$ by the same filtration argument as in
Thm.~\ref{thm:hym-parallelism}. Its Chern connection has curvature
$\eta_1\,\mathrm{id}_{D^j}$. The trace-free curvature of their
direct sum is zero, so the Chern--Weil formula gives
$\Delta_\omega^+(\mathscr{F})=0$.

If $\mathbb{F}_h^{q,q}=0$ for some $q\ge2$, then $v_q=0$. Indeed, fix a point
and suppose that some $T_{q,I}$ is nonzero there. Choose the largest
$j$ on which one of these coefficients is nonzero. Each coefficient
has degree $1-q<0$, whence $T_{q,I}^{\dagger_h}|_{D^j}=0$ for all $I$.
Taking $J=I$ in \eqref{eq:PF-diag-coeff} and restricting to $D^j$ gives
$$
 0=\varepsilon_q\,(T_{q,I}|_{D^j})^{\dagger_h}(T_{q,I}|_{D^j})
 \quad\text{for every }I,
$$
a contradiction. Thus all higher operations vanish if $r\ne0$, or
more generally if all the higher scalar components vanish. The
associated complex is then the direct sum of the shifted Dolbeault
resolutions, proving necessity in \eqref{eq:PF-criterion}.

Conversely, equip the split representative in \eqref{eq:PF-criterion}
with the direct sum of the Hermitian--Einstein metrics on its
cohomology bundles. Since $d=0$ and $v_q=0$ for $q\ge2$,
\eqref{eq:BG-positive} gives
$\mathbb{A}_h^2=F_V=R^{-1}\operatorname{tr}(F_V)\,\mathrm{id}_V$.
\end{proof}
Let $\mathscr{F}\ne0$ have a projectively flat representative
and put $\gamma:=[i\eta_1/(2\pi)]_{\BC}$. We will compute its numerical classes. To this end, notice that we have
\begin{equation}\label{eq:PF-chern-all}
 \ch_{\BC}(\mathscr{H}^j(\mathscr{F}))=r_j e^\gamma,\hspace{2mm}\text{ with }\hspace{2mm}
 \ch_{\BC}(\EQ)=\sum_j(-1)^j r_j e^\gamma=r e^\gamma
 \end{equation}
 with $k$-th Bott--Chern given by
 $\ch_{k,\BC}(\EQ)=\frac{r}{k!}\gamma^k$ and with $c_{k,\BC}(\EQ)=\binom{r}{k}\gamma^k.$
Each summand has the same scalar curvature and the total
Chern class of the virtual bundle is $\prod_j(1+\gamma)^{(-1)^jr_j}$.
For $r\ne0$, these identities give
$$
 \gamma=\frac{c_{1,\BC}(\EQ)}r,\hspace{3mm}\text{ and }\hspace{2mm}
 k!\,r^{k-1}\ch_{k,\BC}(\EQ)=c_{1,\BC}(\EQ)^k\quad(1\le k\le n).
$$
In particular $2r c_{2,\BC}(\EQ)-(r-1)c_{1,\BC}(\EQ)^2=0$
as a Bott--Chern class. In the HYM case
$$
 \int_X\gamma\wedge\frac{\omega^{n-1}}{(n-1)!}
       =\frac{\lambda}{2\pi}\operatorname{Vol}_\omega(X).
$$
In the \hyperref[setup:main]{Main~Setup}, \eqref{eqn:Gamma}, \eqref{eq:Hilbert} and
Riemann--Roch for $\AQ^\vee\otimes^{\mathbf{L}}\EQ$ give the following numerical identities which we summarize for convenience:
\begin{equation}\label{eq:PF-charge-all}
 \begin{aligned}
 \Gamma^N_{k,H_X,b}(\EQ)
 &=r\int_X\!\left[e^{\gamma-bH_X}
     \td_{\BC}(N_X)^{-1}\right]^{k,k}
                     \wedge\frac{H_X^{n-k}}{(n-k)!},\\
 \ZLi(\EQ)&=-r\int_X e^{\gamma-(b+ia)H_X}\td_{\BC}(N_X)^{-1},\\
 P_{\EQ}(m)&=r\int_X e^{\gamma+mH_X}\td_{\BC}(TX),\\
 \chi_{\CX}(\AQ,\EQ)&=r\int_X\ch_{\BC}(\AQ^\vee)e^\gamma\td_{\BC}(TX).
 \end{aligned}
\end{equation}
Here $\AQ^\vee$ denotes the derived dual under \eqref{eqn:CohesiveESheaf}. In particular,
$\chi_{\CX}(\EQ,\EQ)=r^2\chi(X,\mathscr{O}_X)$. When $r=0$, the numerical
class is zero. Thus a nonzero object of this kind cannot be
semistable for any numerical stability condition.

\subsubsection{Higher scalar curvature at virtual rank zero}\label{sec:higher-scalar-curvature}
On an abelian surface take $D^0:=D^1:=\mathscr{O}_X$ with the same standard flat metric,
all other terms zero, and let $T$ be the identity from $D^1$ to $D^0$ and
zero on $D^0$. For a nonzero invariant $(0,2)$-form $\beta$, set
$$
 \mathbb{E}'':=\bar\partial+\beta T,\hspace{3mm}\text{ and }\hspace{2mm}
 \mathbb{E}'_h:=\partial-\bar\beta T^{\dagger_h}.
$$
Both operators square to zero. The mixed derivative terms vanish
and $T^{\dagger_h}T+TT^{\dagger_h}=\mathrm{id}$. Hence
\begin{equation}\label{eq:PF-abelian}
 \mathbb{F}_h=-\bar\beta\wedge\beta\,\mathrm{id}_{D^\bullet}\ne0 .
\end{equation}
This is a projectively flat HYM representative with $\lambda=0$
and scalar curvature entirely in bidegree $(2,2)$. The triangle
$$
 \mathscr{O}_X\longrightarrow B(\EQ)\longrightarrow\mathscr{O}_X[-1]
          \xrightarrow{\ [\beta]\ }\mathscr{O}_X[1]
$$
does not split, since $[\beta]\ne0$ in $H^2(X,\mathscr{O}_X)$. This explains
the virtual rank hypothesis in the formality assertion.

The numerical identities are necessary and cannot alone characterize
projective flatness. For example, adjoining a flat copy of
$\mathscr{O}_X\oplus\mathscr{O}_X[-1]$ to \eqref{eq:PF-abelian} gives curvature
$\operatorname{diag}(-\bar\beta\wedge\beta\,\mathrm{id}_2,0_2)$.
Its supertrace vanishes and its numerical class is zero, but the
curvature is no longer scalar. Even existence on a representative
cannot be read from the numerical class. The objects $\mathscr{O}_X$ and
$\mathscr{O}_X\oplus\mathscr{O}_x\oplus\mathscr{O}_x[1]$ have the same Grothendieck class,
whereas the latter has a cohomology sheaf which is not locally free.

\subsubsection{Form-valued metrics}\label{sec:form-valued-metrics}
For completeness, allow a generalized metric $h$ in the sense of
\cite[Def.~4.4]{BShW2023}. Write $h=h_0g$, where $h_0$ is the
positive graded metric of exterior degree zero and $g-1$ has positive
exterior degree. Projective flatness is still given by \eqref{eq:PF-full}.
The operator $\mathbb{E}'_h$ is given by
$$
 \mathbb{E}'_h=g^{-1}\mathbb{E}'_{h_0}g
   =\mathbb{E}'_{h_0}+T,\hspace{3mm}\text{ and }\hspace{2mm}
 T:=g^{-1}[\mathbb{E}'_{h_0},g].
$$
In the grading $q-p+\text{internal degree}$ the two superconnections
have degrees $1$ and $-1$. Thus $T^{p,q}$ has internal degree $p-q-1$,
and the full equations, with $w_p$ taken for $h_0$, are
$$
 \mathbb{F}_h^{p,q}=[v_q,w_p]+\sum_{\ell=0}^q[v_\ell,T^{p,q-\ell}]
       =\begin{cases}
          0 & p\ne q,\\
          \eta_p\,\mathrm{id} & p=q.
        \end{cases}
$$
The logarithm of $g$ is a finite series. Graded cyclicity applied to
$g^{-1}[\mathbb{E}'_{h_0},g]$ gives
$\STr T=\partial\STr(\log g)$, since only the connection term
contributes to the supertrace of a commutator with $\mathbb{E}'_{h_0}$.
It follows that
$$
 \STr \mathbb{F}_h=F_{\det D^\bullet,h_0}+\bar\partial\partial\STr(\log g).
$$
In particular, for $r\ne0$ every higher scalar component $\eta_q$,
$q\ge2$, is $\bar\partial\partial$-exact. These forms need not vanish.
On the trivial line take $h_0:=1$, $g:=e^\zeta$, $\zeta:=i f\omega$ for
a real smooth function $f$ and $\mathbb{E}'':=\bar\partial$. The form
$\zeta$ is self-adjoint in the convention of \cite[(4.33)--(4.34)]{BShW2023}.
Then $\mathbb{E}'_h=\partial+\partial\zeta$ and
$\mathbb{F}_h=\bar\partial\partial\zeta$, a scalar $(2,2)$-form which can be
nonzero when $n\ge2$.

Whenever the full curvature satisfies \eqref{eq:PF-full}, the
normalized form of \S\ref{subsec:bc-v5} is
$$
 \Ch(\EQ,h)
  =r\exp\!\left(-\sum_{q=0}^n\frac{\eta_q}{(2\pi i)^q}\right).
$$
For $r\ne0$, $\eta_0=0$ and the exact higher terms disappear in
Bott--Chern cohomology. For $r=0$ the entire form is zero.
Thus the virtual formulas in \eqref{eq:PF-chern-all} and
\eqref{eq:PF-charge-all} persist. In fact, for $B(\EQ)\ne0$ the
same argument with $\mathbb{F}_h^{0,0}=\Delta_{h_0}$ gives $d=0$. Then $T$
starts in exterior degree two, so $\mathbb{F}_h^{1,1}=F_{\nabla_{h_0}}^{1,1}$
and the cohomology bundles again have common scalar curvature.
In what follows the HYM equation uses pure graded metrics.

\begin{remark}\label{rem:BG-sign}
The parity hypothesis cannot simply be omitted. On
$X:=\PP^1\times\PP^1$ take the product Fubini--Study form with
$[\omega]=H_1+H_2$ and
$L:=\mathscr{O}_X(1,-1)$, where $H_i$ are the two hyperplane classes.
The product metrics on $\mathscr{O}_X^{\oplus2}\oplus L[1]$ solve
\eqref{eq:linear-hym} with $\lambda=0$. Yet $r=1$ and
$\Delta_\omega(\EQ)=2\int_X(H_1-H_2)^2=-4$.
\end{remark}

\begin{remark}\label{rem:BG-splitting}
On a surface the splitting in \eqref{eq:PF-criterion} is automatic
in one parity by Lem.~\ref{lem:amplitude-split}. Indeed, for two
occupied degrees $k<j$ one has $j-k+1\ge3$. The groups
$\Ext^{j-k+1}(\mathscr{H}^j(\mathscr{F}),\mathscr{H}^k(\mathscr{F}))$
therefore vanish since the sheaves are locally free on a surface.
On an abelian threefold take trivial lines $D^0,D^2$, with all other
terms zero, and put $\mathbb{E}'':=\bar\partial+v_3$, where
$v_3\in\Gamma(X,\mathscr{A}_X^{0,3}(\Hom(D^2,D^0)))$ is a nonzero
translation-invariant form. Then $\bar\partial v_3=v_3^2=0$.
The flat metrics solve \eqref{eq:linear-hym} and
$\Delta_\omega(\EQ)=0$. But the connecting map in
$$
 \mathscr{O}_X\longrightarrow B(\EQ)\longrightarrow\mathscr{O}_X[-2]
            \xrightarrow{\ [v_3]\ }\mathscr{O}_X[1]
$$
is the nonzero Dolbeault class of $v_3$ in $H^3(X,\mathscr{O}_X)$.
Thus no projectively flat HYM representative exists.
\end{remark}
\subsection{Standard truncations}\label{sec:v5-cuts}
For the standard $t$-structure on $D_{\mathrm{coh}}^b(X)$ put
$$
 \mathscr{F}_{[a,b]}:=\tau_{\ge a}\tau_{\le b}\mathscr{F},\hspace{3mm}\text{ and }\hspace{2mm}
 \mathscr{V}^j:=\mathscr{H}^j(\mathscr{F}),\hspace{3mm} a\le b.
$$
We compute the behaviour of HYM-representatives under cohomological truncation. 
\begin{proposition}\label{prop:scalar-cuts}
Suppose that $\mathscr{F}$ admits a scalar HYM representative with
Einstein constant $\lambda$. Every nonzero truncation
$\tau_{\le b}\mathscr{F}$, $\tau_{\ge a}\mathscr{F}$ or
$\mathscr{F}_{[a,b]}$ admits one with the same $\lambda$.
\end{proposition}
\begin{proof}
By Prop.~\ref{prop:hym-existence} choose $B(\EQ)\simeq\mathscr{F}$ with
$$
 D^\bullet=V^\bullet,\quad
 \mathscr{O}_X(V^j)=\mathscr{V}^j,\quad
 \mathbb{E}''=\bar\partial_V+\sum_{q\ge2}v_q,\hspace{3mm}\text{ and }\hspace{2mm}
 v_q\in A^{0,q}(X,\End^{1-q}V^\bullet).
$$
Each $v_q$ lowers internal degree by $q-1$. The sum of the
degrees $\le b$ is a cohesive submodule $\EQ_{\le b}$. Put
$\EQ_{\ge a}:=\EQ/\EQ_{\le a-1}$ and
$\EQ_{[a,b]}:=\EQ_{\le b}/\EQ_{\le a-1}$. For any such interval $I$,
possibly unbounded on one side, write $K_I:=B(\EQ_I)$ and $K:=B(\EQ)$.
If $\pi_I,\iota_I$ are the graded projection and inclusion, then
$$
 K_I^k=\bigoplus_{\substack{p+j=k\\j\in I}}
       \mathscr{A}_X^{0,p}(V^j),\hspace{3mm}
 \mathbb{D}_I:=\pi_I\mathbb{E}''\iota_I,\hspace{3mm}\text{ and }\hspace{2mm}
 \mathbb{D}_I^2=\pi_I(\mathbb{E}'')^2\iota_I=0.
$$
Indeed, a term leaving $I$ can only enter a lower degree and cannot
return. The finite filtration by exterior degree gives
$$
 E_1^{p,j}=\mathscr{A}_X^{0,p}(V^j),\quad
 d_1=\bar\partial_{V^j},\hspace{3mm}\text{ and }\hspace{2mm}
 E_2^{p,j}=E_\infty^{p,j}=
 \begin{cases}\mathscr{V}^j & p=0,\ j\in I,\\0&\text{otherwise},\end{cases}
$$
where $V^j:=0$ outside $I$. Here we use the Dolbeault lemma, as
in Thm.~\ref{thm:hym-parallelism}. The inclusions of the lower-degree subcomplexes and the
corresponding quotient projections are morphisms of filtered
complexes. On the second page of the exterior-degree spectral
sequence they induce the identity in every common degree.
Consequently, the same holds on cohomology. We obtain the
following short exact sequences of complexes:
$$
0\longrightarrow K_{\le b}\longrightarrow K\longrightarrow K_{\ge b+1}\longrightarrow0,\hspace{2mm}\text{ and }\hspace{2mm}
0\longrightarrow K_{\le a-1}\longrightarrow K_{\le b}\longrightarrow K_{[a,b]}\longrightarrow0.
$$
The two termwise split sequences of sheaf complexes give the upper
triangles below \cite[\href{https://stacks.math.columbia.edu/tag/014I}{Tag 014I}]{stacks-project} and \cite[\href{https://stacks.math.columbia.edu/tag/0154}{Tag 0154}]{stacks-project}. Their outer terms have
the requisite cohomological bounds. By the orthogonality
$\Hom(D^{\le k},D^{\ge k+1})=0$, the left term has the universal
property of $\tau_{\le k}$ and the right term that of $\tau_{\ge k+1}$.
Applying this first at $k=b$ to $\mathscr{F}$ and then at $k=a-1$ to
$\tau_{\le b}\mathscr{F}$ gives the vertical isomorphisms
\cite[\href{https://stacks.math.columbia.edu/tag/08J5}{Tag 08J5}]{stacks-project}.
$$
 \begin{tikzcd}[column sep=1.42em,row sep=1.4em]
 K_{\le b}\arrow[r]\arrow[d,"\sim"']&
 K\arrow[r]\arrow[d,"\sim"']&
 K_{\ge b+1}\arrow[r]\arrow[d,"\sim"']&
 K_{\le b}[1]\arrow[d,"\sim"]\\
 \tau_{\le b}\mathscr{F}\arrow[r]&
 \mathscr{F}\arrow[r]&\tau_{\ge b+1}\mathscr{F}\arrow[r]&
 (\tau_{\le b}\mathscr{F})[1]
 \end{tikzcd}\hspace{5mm}
 \begin{tikzcd}[column sep=1.42em,row sep=1.4em]
 K_{\le a-1}\arrow[r]\arrow[d,"\sim"']&
 K_{\le b}\arrow[r]\arrow[d,"\sim"']&
 K_{[a,b]}\arrow[r]\arrow[d,"\sim"']&
 K_{\le a-1}[1]\arrow[d,"\sim"]\\
 \tau_{\le a-1}\mathscr{F}\arrow[r]&
 \tau_{\le b}\mathscr{F}\arrow[r]&
 \mathscr{F}_{[a,b]}\arrow[r]&
 (\tau_{\le a-1}\mathscr{F})[1]
 \end{tikzcd}
$$
On $h_I:=\bigoplus_{j\in I}h_j$ the scalar equation \eqref{eq:linear-hym} reduces to
$$
 i\Lambda_\omega F_{\nabla_{h_I}}^{1,1}+c_0\Delta_{h_I}
 =\bigoplus_{j\in I}i\Lambda_\omega F_{h_j}+0
 =\lambda\,\mathrm{id}_{V_I}.
$$
In particular the assertion holds for every $c_0\in\mathbb{R}$.
\end{proof}

For projective flatness, a single truncation at either end of the
cohomological range suffices to test preservation under all truncations.
\begin{theorem}\label{thm:pf-cuts}
Let $0\ne\mathscr{F}$ admit a projectively flat HYM representative
for a pure graded metric on a connected compact K\"ahler manifold.
Then the following are equivalent.
\begin{enumerate}
\item Every nonzero $\tau_{\le k}\mathscr{F}$ admits such a representative.
\item Every nonzero $\tau_{\ge k}\mathscr{F}$ admits such a representative.
\item Every nonzero $\mathscr{F}_{[a,b]}$ admits such a representative.
\item Either $\mathscr{F}$ is formal or exactly two of its cohomology
sheaves are nonzero.
\end{enumerate}
In fact, let $m<M$ be the extreme occupied degrees when there are
at least two. Each of the following conditions alone is equivalent
to the four above.
\begin{enumerate}
\setcounter{enumi}{4}
\item $\tau_{\le M-1}\mathscr{F}$ admits such a representative.
\item $\tau_{\ge m+1}\mathscr{F}$ admits such a representative.
\end{enumerate}
\end{theorem}

\begin{proof}
Write $r_j:=\operatorname{rk} V^j$, $R:=\sum_j r_j$ and
$r(\mathscr{F}):=\sum_j(-1)^jr_j$. On the given model, Bianchi and
\eqref{eq:PF-full-components} give
$$
 d_X\eta_0=0,\hspace{3mm}\text{ and }\hspace{2mm} dd^\dagger+d^\dagger d=\eta_0\,\mathrm{id}.
$$
If $\eta_0>0$, then $d(\eta_0^{-1}d^\dagger)+(\eta_0^{-1}d^\dagger)d
=\mathrm{id}$. The fibre complex is acyclic, so $\mathscr{F}=0$
by \cite[Thm.~5.10]{BShW2023}. Thus $\eta_0=0$ and $d=0$.
As in Thm.~\ref{thm:cohesive-PF}, $F_{V^j}=\eta_1\,\mathrm{id}_{V^j}$ for every $j$.
If $\mathscr{F}$ is formal, then
$$
 \mathscr{F}_{[a,b]}\simeq
 \bigoplus_{a\le j\le b}\mathscr{V}^j[-j],\hspace{3mm}\text{ and }\hspace{2mm}
 \mathbb{A}_{h_{[a,b]}}^2=\eta_1\,\mathrm{id}
$$
on the split model. For exactly two occupied degrees a nonzero interval
truncation is isomorphic to $\mathscr{F}$ or to a single shifted bundle. Hence
$(4)\Rightarrow(3)\Rightarrow(1),(2)$ by boundedness, and
$(1)\Rightarrow(5)$, $(2)\Rightarrow(6)$ when $m<M$.
We have to describe the two extreme truncations. To this end, suppose that $\mathscr{F}$ is nonformal. Then $n\ge2$, since $d=0$
and a curve has no higher components. By Thm.~\ref{thm:cohesive-PF}, $r(\mathscr{F})=0$.
The canonical triangles \cite[\href{https://stacks.math.columbia.edu/tag/08J5}{Tag 08J5}]{stacks-project}
$$
 \begin{tikzcd}[column sep=1.5em,row sep=.8em]
 \tau_{\le M-1}\mathscr{F}\arrow[r]&\mathscr{F}\arrow[r]&
 \mathscr{V}^M[-M]\arrow[r,"\delta_M"]&\tau_{\le M-1}\mathscr{F}[1]\\
 \mathscr{V}^m[-m]\arrow[r]&\mathscr{F}\arrow[r]&
 \tau_{\ge m+1}\mathscr{F}\arrow[r,"\delta_m^+"]&\mathscr{V}^m[1-m]
 \end{tikzcd}
$$
give
$$
 r(\tau_{\le M-1}\mathscr{F})=-(-1)^M r_M\ne0,\hspace{3mm}\text{ and }\hspace{2mm} r(\tau_{\ge m+1}\mathscr{F})=-(-1)^m r_m\ne0.
$$
By \eqref{eq:PF-criterion}, (5) implies $\tau_{\le M-1}\mathscr{F}$ is formal and (6) implies $\tau_{\ge m+1}\mathscr{F}$ is formal.
We now consider the first nonzero higher component.
Let $q:=\min\{p\ge2:v_p\ne0\}$ and $s:=q-1$. For the induced connection
on $\End V$, \eqref{eq:PF-full-components} and the K\"ahler identities give
$$
 F_{\End V}=[\eta_1\,\mathrm{id},-]=0,\hspace{3mm}
 \partial_{\End}v_q=0,\hspace{3mm}\text{ and }\hspace{2mm}
 \Delta_{\bar\partial_{\End}}v_q
 =\Delta_{\partial_{\End}}v_q=0,
$$
since $\partial_{\End}^*$ vanishes on forms of type $(0,q)$.
Choose a nonzero coefficient $T:=T_{q,I}(x)$ in \eqref{eq:PF-diag-coeff}. If $q$ is odd,
$T^\dagger T-TT^\dagger$ is scalar of trace zero. Then $T$ is normal
and nilpotent, a contradiction. Thus $q$ is even and
$$
 T^\dagger T+TT^\dagger=c\,\mathrm{id},\hspace{3mm}\text{ and }\hspace{2mm}
 c:=\frac{2}{R}\operatorname{tr}(T^\dagger T)>0.
$$
Writing $T_k\colon V_x^k\to V_x^{k-s}$ for the blocks, we obtain
$$
 T_k^\dagger T_k+T_{k+s}T_{k+s}^\dagger=c\,\mathrm{id}_{V_x^k},
 \hspace{3mm}\text{ and }\hspace{2mm}
 \begin{cases}
 T_{m+s}T_{m+s}^\dagger=c\,\mathrm{id}_{V_x^m},\\
 T_M^\dagger T_M=c\,\mathrm{id}_{V_x^M}.
 \end{cases}
$$
In particular $s\le M-m$. Both $(v_q)_{m,m+s}$ and
$(v_q)_{M-s,M}$ are nonzero harmonic forms.
We now consider the connecting classes. 
Take $(i,j)=(m,m+s)$ or $(M-s,M)$. Since $j-i=s$, the sole higher
entry on $[i,j]$ is $\alpha_{ij}:=(v_q)_{ij}$. In the standard triangle
$$
 \underbrace{\mathscr{F}_{[i,j-1]}}_{\displaystyle
   \simeq\bigoplus_{k=i}^{j-1}\mathscr{V}^k[-k]}
 \longrightarrow\mathscr{F}_{[i,j]}\longrightarrow
 \mathscr{V}^j[-j]\xrightarrow{\delta_{ij}}\mathscr{F}_{[i,j-1]}[1]
$$
use the graded splitting $\sigma(u):=(0,u)$ of the projection onto the
last column. With $\operatorname{pr}_i$ the projection to degree $i$,
the formula for the connecting morphism in \eqref{eq:split-boundary}
and the degree calculation in
\eqref{eq:hym-cocycle}--\eqref{eq:hym-exterior-degree} give
$
\operatorname{pr}_i(\mathbb{D}_{[i,j]}\sigma-\sigma\bar\partial_{V^j})(u)
    =\alpha_{ij}u$ and 
    $$\operatorname{pr}_i[1]\circ\delta_{ij}
    =[\alpha_{ij}]\in
 \Hom(\mathscr{V}^j[-j],\mathscr{V}^i[1-i])\simeq\Ext_X^q(\mathscr{V}^j,\mathscr{V}^i)
     \simeq H^{0,q}_{\bar\partial}(X,\Hom(V^j,V^i)).
$$
Here $j-i+1=q$ and the Dolbeault shift sign $(-1)^{iq}$ is $+1$.
If $\alpha_{ij}=\bar\partial_{\End}u$, then
$\|\alpha_{ij}\|^2=\langle\bar\partial_{\End}^*\alpha_{ij},u\rangle=0$.
Thus $\delta_{ij}\ne0$. Neither interval is formal, since the standard
triangles of a direct sum of shifted sheaves split. Every interval of
width $<s$ has only its diagonal Dolbeault operator. Consequently
$$
 s=\min\{b-a:\mathscr{F}_{[a,b]}\ \text{is nonformal}\}.
$$

If $s<M-m$, functoriality of truncation gives
$$
 (\tau_{\le M-1}\mathscr{F})_{[m,m+s]}\simeq\mathscr{F}_{[m,m+s]},\hspace{3mm}\text{ and }\hspace{2mm}
 (\tau_{\ge m+1}\mathscr{F})_{[M-s,M]}\simeq\mathscr{F}_{[M-s,M]}.
$$
Both right-hand sides are nonformal. Thus either (5) or (6) forces
$s=M-m$. For $m<k<M$ we then have
$$
 k-s<m,\quad k+s>M,\quad
 c\,\mathrm{id}_{V_x^k}=T_k^\dagger T_k+T_{k+s}T_{k+s}^\dagger=0.
$$
Connectedness gives $V^k=0$ for all such $k$. This proves (4).
\end{proof}

\begin{remark}
    To illustrate the situation, one may consider an abelian surface.
Let $\mathscr{B}$ be the nonsplit object of \eqref{eq:PF-abelian}.
The shifted model has the same scalar curvature, so
$\mathscr{F}:=\mathscr{B}\oplus\mathscr{B}[-1]$ has a projectively
flat HYM representative. The standard triangles give
$$
 \tau_{\le1}\mathscr{F}\simeq\mathscr{B}\oplus\mathscr{O}_X[-1],
 \hspace{3mm}\text{ and }\hspace{2mm}
 \tau_{\ge1}\mathscr{F}\simeq\mathscr{O}_X[-1]\oplus\mathscr{B}[-1].
$$
Both cuts have virtual rank $-1$ and a nonzero connecting
class. They admit scalar HYM representatives with $\lambda=0$,
and neither admits a projectively flat HYM representative.
\end{remark}
\subsection{The phase-one slice on a surface}\label{sec:phase-one}
We return to the \hyperref[setup:main]{Main~Setup} with $\dim Y=2$
and $H:=H_X=[\omega]$. We compare \eqref{eq:BG-positive} with the
phase-one slice of $\sC^{a,b}$ for $a>a_0$ and $b\in\RR$. Put
$$
 s_b:=bH^2+\tfrac12H\cdot c_1(N_X).
$$
By \eqref{eqn:Gamma} and $\td_{\BC}(N_X)^{-1}=1-\tfrac12 c_1(N_X)+\cdots$,
$$
 \operatorname{Im}\ZLi(\EQ)=a(H\cdot c_1-rs_b).
$$
Thus a prescribed Einstein constant $\lambda$ determines the parameter
$$
 b=\frac{1}{H^2}\left(\frac{\lambda}{2\pi}\operatorname{Vol}_\omega(X)
                   -\tfrac12 H\cdot c_1(N_X)\right)
$$
for which a bundle of this slope has real central charge.
The next result establishes the phase-one slice under Block's equivalence.
\begin{theorem}\label{thm:BG-phase-one}
Let $\EQ\in\PC^{a,b}(1)$ for the transported stability condition
$\sC^{a,b}$ on a smooth projective surface, and suppose $r=-R<0$.
Write the Jordan--H\"older graded object, under \eqref{eqn:CohesiveESheaf}, as
$$
 B(\operatorname{gr}_{\sC^{a,b}}\EQ)
 \simeq\mathscr{W}[1]\oplus\bigoplus_{\nu=1}^{\ell}\mathscr{O}_{x_\nu}.
$$
Here $\mathscr{W}$ is a slope-polystable bundle of rank $R$ and
slope $s_b$. Let $W$ be its underlying bundle with the direct sum
Hermitian--Einstein connection. Then
\begin{equation}\label{eq:BG-phase-one}
 \int_X\!\left(c_{1,\BC}(\EQ)^2-2r\ch_{2,\BC}(\EQ)\right)
 =\frac{R}{4\pi^2}\|F_W^\circ\|_{L^2}^2+2R\ell\ge0,
\end{equation}
where $F_W^\circ:=F_W-R^{-1}\operatorname{tr}(F_W)\,\mathrm{id}_W$.
Moreover, the following are equivalent.
\begin{enumerate}
\item $\EQ$ is $\sC^{a,b}$-polystable and $\Delta_\omega(\EQ)=0$.
\item $B(\EQ)$ admits a projectively flat HYM representative.
\item $B(\EQ)\simeq\mathscr{W}[1]$ and $F_W^\circ=0$.
\end{enumerate}
In this case $\lambda=2\pi s_b/\operatorname{Vol}_\omega(X)$, and
$\EQ$ is stable if and only if the connection on $W$ is irreducible.
\end{theorem}

\begin{proof}
Identify $\HC$ with $D_{\mathrm{coh}}^b(X)$ via $B$ and write
$\mathcal{A}:=\PC^{a,b}((0,1])$ and $\mathcal{P}:=\PC^{a,b}(1)$.
By \cite[Thm.~6.2]{LLL} the skyscraper sheaves are stable of
phase one, with charge $-1$ by \eqref{eqn:Gamma}. We recall the
description of the stable factors on the vertical wall, with a common
shift by $[1]$ relative to \cite[Prop.~2.2(ii)--(iii)]{Tajakka2023}.
By \cite[Thm.~5.5(2)]{Dell2025}, the heart is the tilt of
$\operatorname{Coh}(X)$ at the torsion pair
$(\mathcal{T}_{s_b},\mathcal{F}_{s_b})$ determined by
$$
 \begin{aligned}
 \mathcal{F}_{s_b}
 &:=\{\mathscr{G}\ \text{torsion-free}:
                         \mu_{\max}(\mathscr{G})\le s_b\},\\
 \mathcal{T}_{s_b}
 &:=\{\mathscr{G}:\mathscr{G}/\mathscr{G}_{\mathrm{tor}}=0
 \ \text{or}\ \mu_{\min}(\mathscr{G}/\mathscr{G}_{\mathrm{tor}})>s_b\}.
 \end{aligned}
$$
We include zero in both subcategories. Here $\mu_{\max}$ and
$\mu_{\min}$ denote the largest and smallest slopes of the
Harder--Narasimhan factors with respect to $H=[\omega]$. Indeed, for a torsion-free sheaf $\mathscr{G}$ of positive rank the charge of
\eqref{eqn:Gamma} satisfies
$$
 \operatorname{Im} Z(\mathscr{G})
 =a\,\operatorname{rk}(\mathscr{G})
       \bigl(\mu_\omega(\mathscr{G})-s_b\bigr),
 \hspace{3mm}\text{ and }\hspace{2mm} Z:=\ZLi\circ K_0(B^{-1}).
$$

We first determine the objects of $\mathcal{P}$. For
$0\ne\mathscr{G}\in\mathcal{A}$ the only possibly nonzero cohomology
sheaves are $\mathscr{U}:=\mathscr{H}^{-1}(\mathscr{G})\in\mathcal{F}_{s_b}$
and $\mathscr{T}:=\mathscr{H}^0(\mathscr{G})\in\mathcal{T}_{s_b}$.
With the tilt convention of \S\ref{sec:derived-notation}, the
standard truncation triangle gives the short exact sequence
\begin{equation}\label{eq:slice-truncation}
 0\longrightarrow\mathscr{U}[1]\longrightarrow\mathscr{G}
       \longrightarrow\mathscr{T}\longrightarrow0
       \hspace{3mm}\text{in }\mathcal{A}.
\end{equation}
A nonzero object of $\mathcal{A}$ lies in $\mathcal{P}$ precisely when
its central charge has zero imaginary part. Indeed, its
Harder--Narasimhan factors have phases in $(0,1]$ and each contributes
a nonnegative imaginary part, which vanishes only at phase one.
In particular, if $\mathscr{G}\in\mathcal{P}$, then
$$
 0=\operatorname{Im} Z(\mathscr{G})
  =\operatorname{Im} Z(\mathscr{U}[1])+\operatorname{Im} Z(\mathscr{T})
$$
forces both terms to vanish. If $\mathscr{U}\ne0$, this gives
$\mu_\omega(\mathscr{U})=s_b$. All its Harder--Narasimhan slopes
are at most $s_b$ and their weighted average is $s_b$, so
$\mathscr{U}$ is slope-semistable. The torsion-free quotient of
$\mathscr{T}$ must vanish, since each of its nonzero factors would
contribute strictly positive imaginary part. A torsion sheaf with
one-dimensional support has nonzero effective first Chern cycle and
hence $aH\cdot c_1>0$. Thus $\mathscr{T}$ is supported in dimension
zero. Conversely, these conditions place both terms of
\eqref{eq:slice-truncation} in $\mathcal{P}$, which is closed under
extensions.

Suppose now that $\mathscr{G}$ is simple in $\mathcal{P}$. By
\eqref{eq:slice-truncation}, either $\mathscr{G}=\mathscr{T}$ or
$\mathscr{G}=\mathscr{U}[1]$. A finite length sheaf has a filtration
with factors $\mathscr{O}_x$, exact also in $\mathcal{P}$. In the first case
simplicity therefore gives $\mathscr{G}\simeq\mathscr{O}_x$.

In the second case consider the canonical exact sequence
$$
 0\longrightarrow\mathscr{U}\longrightarrow\mathscr{U}^{\vee\vee}
       \longrightarrow\mathscr{Q}\longrightarrow0 .
$$
The quotient $\mathscr{Q}$ is supported at finitely many points,
since $\mathscr{U}$ is torsion-free on a smooth surface. Thus
$\mathscr{U}^{\vee\vee}$ has the same rank and degree as $\mathscr{U}$.
For any positive-rank subsheaf $\mathscr{S}\subset\mathscr{U}^{\vee\vee}$
the quotient $\mathscr{S}/(\mathscr{S}\cap\mathscr{U})$ embeds in
$\mathscr{Q}$. It follows that
$$
 \mu_\omega(\mathscr{S})
   =\mu_\omega(\mathscr{S}\cap\mathscr{U})\le s_b.
$$
Hence $\mathscr{U}^{\vee\vee}$ is slope-semistable of slope $s_b$.
Rotating the associated triangle gives
$$
 0\longrightarrow\mathscr{Q}\longrightarrow\mathscr{U}[1]
       \longrightarrow\mathscr{U}^{\vee\vee}[1]\longrightarrow0
       \hspace{3mm}\text{in }\mathcal{P}.
$$
The last term is nonzero. Simplicity forces $\mathscr{Q}=0$.
Thus $\mathscr{U}$ is reflexive and hence locally free on the smooth
surface $X$. Indeed, at a closed point a reflexive module has depth
at least two, and the Auslander--Buchsbaum formula over the regular
local ring of dimension two gives projective dimension zero.

If $\mathscr{U}$ were strictly slope-semistable, we could choose a
saturated subsheaf $\mathscr{S}\subset\mathscr{U}$ of the same slope
and smaller positive rank. Indeed, saturation can only increase the
degree, and semistability excludes a strict increase. Put
$\mathscr{R}:=\mathscr{U}/\mathscr{S}$. Both $\mathscr{S}$ and
$\mathscr{R}$ are torsion-free of slope $s_b$. The former is
semistable by inclusion in $\mathscr{U}$. A subsheaf of $\mathscr{R}$
of slope greater than $s_b$ would have inverse image in $\mathscr{U}$
of slope greater than $s_b$, by additivity of degree and rank. Thus
$\mathscr{R}$ is semistable as well. Shifting by one gives
$$
 0\longrightarrow\mathscr{S}[1]\longrightarrow\mathscr{U}[1]
       \longrightarrow\mathscr{R}[1]\longrightarrow0
       \hspace{3mm}\text{in }\mathcal{P},
$$
contrary to simplicity. This proves that $\mathscr{U}$ is slope-stable.

Conversely, let $\mathscr{U}$ be a slope-stable bundle of slope $s_b$.
Then $\mathscr{U}\in\mathcal{F}_{s_b}$, so $\mathscr{U}[1]\in\mathcal{A}$
and
$$
 \operatorname{Im} Z(\mathscr{U}[1])
 =-a\,\operatorname{rk}(\mathscr{U})
           \bigl(\mu_\omega(\mathscr{U})-s_b\bigr)=0.
$$
Since $Z$ is a stability function on $\mathcal{A}$, its value on
$\mathscr{U}[1]$ is strictly negative real. Thus
$\mathscr{U}[1]\in\mathcal{P}$. Local finiteness of the slicing implies
that $\mathcal{P}$ is a finite length abelian category. Choose a
simple subobject $\mathscr{S}\hookrightarrow\mathscr{U}[1]$.
For every $x\in X$, Serre duality on the surface and local freeness
of $\mathscr{U}$ give
$$
 \begin{aligned}
 \Hom_{D_{\mathrm{coh}}^b(X)}(\mathscr{O}_x,\mathscr{U}[1])
 &=\Ext^1_X(\mathscr{O}_x,\mathscr{U})\\
 &\simeq\Ext^1_X(\mathscr{U},\mathscr{O}_x\otimes K_X)^\vee\\
 &\simeq H^1(X,\mathscr{U}^\vee\otimes\mathscr{O}_x\otimes K_X)^\vee=0,
 \end{aligned}
$$
since a sheaf supported at a point has no higher cohomology.
Consequently $\mathscr{S}\simeq\mathscr{U}'[1]$ for a slope-stable
bundle $\mathscr{U}'$ of slope $s_b$. By full faithfulness of the
shift, the inclusion is $f[1]$ for a nonzero sheaf morphism
$f\colon\mathscr{U}'\to\mathscr{U}$.

Put $\mathscr{K}:=\ker f$ and $\mathscr{I}:=\im f$ in $\Coh(X)$.
The image has positive rank because $\mathscr{U}$ is torsion-free.
If $\mathscr{K}\ne0$, stability of $\mathscr{U}'$ and the exact
sequence $0\to\mathscr{K}\to\mathscr{U}'\to\mathscr{I}\to0$ give
$$
 \operatorname{rk}(\mathscr{I})
       \bigl(\mu_\omega(\mathscr{I})-s_b\bigr)
 =\operatorname{rk}(\mathscr{K})
       \bigl(s_b-\mu_\omega(\mathscr{K})\bigr)>0.
$$
On the other hand $\mu_\omega(\mathscr{I})\le s_b$. For smaller
rank the inequality is strict by stability of $\mathscr{U}$, and
for full rank it follows from
$\deg_\omega(\mathscr{U}/\mathscr{I})\ge0$ since the quotient is
torsion. Hence $\mathscr{K}=0$. Now
$\mu_\omega(\mathscr{I})=\mu_\omega(\mathscr{U}')=s_b$, so
$\mathscr{I}$ must have full rank in $\mathscr{U}$. In particular
the two bundles have equal rank and degree.

Since $f$ has full rank at the generic point,
$$
 0\ne s:=\det f\in H^0(X,L),\hspace{3mm}
 L:=\det\mathscr{U}\otimes(\det\mathscr{U}')^\vee,\hspace{3mm}\text{ and }\hspace{2mm}
 H\cdot c_1(L)=\deg_\omega\mathscr{U}-\deg_\omega\mathscr{U}'=0 .
$$
We work on the algebraic surface via GAGA. Since $X$ is integral,
in every local trivialization of $L$ the section $s$ is a non-zero-divisor.
Thus $D:=Z(s)$ is an effective Cartier divisor and
$L\simeq\mathscr{O}_X(D)$ \cite[\href{https://stacks.math.columbia.edu/tag/01X0}{Tag 01X0}]{stacks-project}.
If $D$ is nonempty, the principal ideal theorem gives irreducible
components of codimension one. Write $[D]=\sum_i m_i[C_i]$ with
$m_i>0$ and $C_i$ integral curves. Ampleness of $H$ gives
$H\cdot C_i>0$ for every $i$ \cite[\href{https://stacks.math.columbia.edu/tag/0BEV}{Tag 0BEV}]{stacks-project}, whence
$$
 0=H\cdot c_1(L)=H\cdot D=\sum_i m_i(H\cdot C_i)>0 ,
$$
a contradiction. Thus $\det f$ is nowhere vanishing.
The adjugate formula $f^{-1}=(\det f)^{-1}\operatorname{adj}(f)$
shows that $f$ is an isomorphism. The inclusion
$\mathscr{S}\hookrightarrow\mathscr{U}[1]$ is therefore an isomorphism.
Since $\mathscr{S}$ is simple in $\mathcal{P}$, so is $\mathscr{U}[1]$.
This proves stability.

Finally, choose a Jordan--H\"older filtration in $\mathcal{P}$,
$$
 0=\EQ_0\subset\EQ_1\subset\cdots\subset\EQ_t=\EQ,\hspace{3mm}\text{ and }\hspace{2mm}
 0\longrightarrow\EQ_{i-1}\longrightarrow\EQ_i
   \longrightarrow\GQ_i\longrightarrow0 .
$$
After reordering the factors, their images under \eqref{eqn:CohesiveESheaf} are
$\mathscr{U}_1[1],\ldots,\mathscr{U}_p[1]$ and
$\mathscr{O}_{x_1},\ldots,\mathscr{O}_{x_\ell}$, with $p+\ell=t$.
Each $\mathscr{U}_i$ is a slope-stable bundle of slope $s_b$.
Hence $\mathscr{W}:=\bigoplus_{i=1}^p\mathscr{U}_i$ is
slope-polystable and
$$
 B(\operatorname{gr}_{\sC^{a,b}}\EQ)
 \simeq\bigoplus_{i=1}^t B(\GQ_i)
 \simeq\mathscr{W}[1]\oplus\bigoplus_{\nu=1}^{\ell}\mathscr{O}_{x_\nu}.$$
 Therefore, taking $K$-theory classes in analytic complexes \cite{BShW2023}, we have an equality
 $$
 [B(\EQ)]=\sum_{i=1}^t[B(\GQ_i)]
       =-[\mathscr{W}]+\sum_{\nu=1}^{\ell}[\mathscr{O}_{x_\nu}]
                    \quad\text{in }K_0(D_{\mathrm{coh}}^b(X)).
$$
In particular $\ell$ counts the point factors with multiplicity.
Such a factor can also arise from the quotient
$\mathscr{U}^{\vee\vee}/\mathscr{U}$ above, so $\ell$ need not equal
the length of $\mathscr{H}^0(B(\EQ))$.
A shift by one changes the sign of the Chern character and
$\ch(\mathscr{O}_x)=(0,0,[x])$ on a smooth surface. Therefore
$$
 r=-\operatorname{rk}(\mathscr{W})=-R,\hspace{3mm}
 c_1=-c_1(W),\hspace{3mm}\text{ and }\hspace{2mm}
 \int_X\ch_{2,\BC}(\EQ)=-\int_X\ch_2(W)+\ell .
$$
Give $W$ the direct sum Hermitian--Einstein connection. By
\eqref{eq:cohesive-discriminant} and \eqref{eq:BG-positive},
$$
 \begin{aligned}
 \Delta_\omega(\EQ)
 &=\int_X\bigl(c_1(W)^2-2R\ch_2(W)\bigr)+2R\ell\\
 &=\frac{R}{4\pi^2}\|F_W^\circ\|_{L^2}^2+2R\ell .
 \end{aligned}
$$
This proves \eqref{eq:BG-phase-one}. Since $R>0$, equality holds
precisely when $\ell=0$ and $F_W^\circ=0$. Under (1), polystability
identifies $\EQ$ with its graded object, giving (3). Under (3),
the shifted Dolbeault resolution of $\mathscr{W}$ with the above
metric has $d=0$, all higher operations zero, and scalar curvature.
This proves (2).

Suppose that (2) holds. By \eqref{eq:slice-truncation},
$\mathscr{H}^0(B(\EQ))$ is supported in dimension zero. By
Thm.~\ref{thm:hym-parallelism} it is locally free, hence zero.
Thus $B(\EQ)\simeq\mathscr{H}^{-1}(B(\EQ))[1]$, where the sheaf
is a slope-polystable bundle of slope $s_b$. Its stable summands
shifted by one are stable of phase one by the converse just proved.
It follows that $\EQ$ is polystable. Since there is only one
cohomological degree, Thm.~\ref{thm:cohesive-PF} gives
$\Delta_\omega(\EQ)=\Delta_\omega^+(B(\EQ))=0$. This proves (1).
Finally, $\lambda=2\pi s_b/\operatorname{Vol}_\omega(X)$ by
Thm.~\ref{thm:hym-parallelism}. In the equality case under (1),
$\EQ$ is stable precisely when $\mathscr{W}$ has a single stable
summand, equivalently when its Hermitian--Einstein connection is
irreducible by Donaldson--Uhlenbeck--Yau.
\end{proof}

\subsection{Projective flatness and the connecting morphisms}
\label{subsec:duyPFextensions}
We return to a connected compact K\"ahler manifold $(X,\omega)$ of
dimension $n\geq2$. In the proof of Thm.~\ref{thm:cohesive-PF} the hypothesis
$r\ne0$ allows us to deduce from scalarity that $\mathbb{F}_h^{q,q}=0$
for $q\ge2$. At virtual rank zero the supertrace vanishes on every
scalar endomorphism. We use the relations among the coefficients
of the $v_q$ and their adjoints in
\eqref{eq:PF-mixed-coeff} and \eqref{eq:PF-diag-coeff}.
All metrics on the diagonal are pure graded metrics.

Let $0\ne\mathscr{F}\in D_{\mathrm{coh}}^b(X)$ satisfy the
criterion of Thm.~\ref{thm:derived-duy} and suppose that $\Delta_\omega^+(\mathscr{F})=0$.
As in Prop.~\ref{prop:hym-existence} write $\mathscr{V}^j:=\mathscr{H}^j(\mathscr{F})$,
$\mathscr{O}_X(V^j)=\mathscr{V}^j$ and $V^\bullet:=\bigoplus_j V^j$.
We take the holomorphic direct sum with Dolbeault operator $\bar\partial_V:=\bigoplus_j\bar\partial_{V^j}$.
Let $V$ denote the same bundle with the grading forgotten and set
$R:=\operatorname{rk}V$. Choose Hermitian--Einstein metrics on the
$V^j$ with the same Einstein constant $\lambda$. By \eqref{eq:BG-positive} their direct
sum has curvature $F_V=\eta_1\operatorname{id}_V$. In particular the
induced connection on $\operatorname{End}V$ is unitary flat.

The connection on $V$ is independent of the choice of these metrics.
Indeed, for two such choices the identity is a holomorphic section of the
Hom bundle from the first Hermitian bundle to the second. The contracted
curvature of this Hom bundle vanishes. The K\"ahler identity on sections,
as in the proof of Thm.~\ref{thm:hym-parallelism}, makes the identity parallel. Thus the two
connections agree. The same argument applies to a holomorphic isomorphism
between two choices of the cohomology bundles.

Write
$$
 A^{p,b}:=\mathcal{H}^{0,p}(X,\operatorname{End}^{b}V^\bullet),
 \hspace{3mm}
 A^k:=\bigoplus_{p+b=k}A^{p,b},
$$
where $\mathcal{H}^{0,p}$ denotes the space of $\bar\partial_{\operatorname{End}}$-harmonic
forms. The product is the one in \eqref{eqn:SqZero2}. For a $(0,p)$-form $a$ with
coefficients in $\operatorname{End}V$ we have
\begin{equation}\label{eq:duyPFharm}
 a\text{ is harmonic}\ \Longleftrightarrow\
               \partial_{\operatorname{End}}a=0.
\end{equation}
In fact the two Laplacians agree by flatness, and
$\partial_{\operatorname{End}}^*a=0$ by type. Thus the product of
two harmonic forms is harmonic by the Leibniz rule. In particular
$A^\bullet$ is a finite-dimensional graded algebra.

\begin{lemma}\label{lem:duyPFharm}
There is a representative of $\mathscr{F}$ of the form
\begin{equation}\label{eq:duyPFreduced}
 D^\bullet:=V^\bullet,\hspace{3mm}
 \mathbb{E}'':=\bar\partial_V+v,\hspace{3mm}
 v:=\sum_{q=2}^n v_q,\hspace{3mm}v_q\in A^{q,1-q},\hspace{3mm}v^2=0.
\end{equation}
Two such representatives on $V^\bullet$, with higher terms $v$ and $w$,
give isomorphic objects if and only if $w=gvg^{-1}$ for a unit
$g\in A^0$.
\end{lemma}

\begin{proof}
Start with the representative of Prop.~\ref{prop:hym-existence}. Suppose that the terms
of exterior degrees $2,\ldots,q-1$ are harmonic. In exterior degree $q+1$
the flatness equation reads
$$
 \bar\partial_{\operatorname{End}}v_q
      =-\sum_{\substack{a+b=q+1\\a,b\geq2}}v_av_b.
$$
The right hand side is harmonic and exact, hence zero. The assertion
includes $q=2$ with the empty sum. By the Dolbeault Hodge decomposition
write $v_q=v_q^{\mathrm{harm}}+\bar\partial_{\operatorname{End}}u$,
where $u$ has bidegree $(0,q-1)$ and internal degree $1-q$.
The inverse of $1+u$ is a finite sum. Conjugation of $\mathbb{E}''$
by $1+u$ adds $-\bar\partial_{\operatorname{End}}u$ in exterior degree
$q$, since $[u,\bar\partial_V]=-\bar\partial_{\operatorname{End}}u$.
All other new terms have exterior degree at least $q+1$.
This gives \eqref{eq:duyPFreduced} by induction, since now
$\bar\partial_{\operatorname{End}}v=0$.

Suppose the two objects are isomorphic. By \cite[Thm.~6.9]{BShW2023}
there is a closed morphism $f=\sum_{p\geq0}f_p$ of total degree zero
which is a homotopy equivalence. Its differential on a homogeneous
morphism $a$ is
$$
 \mathbb{D}_{w,v}a:=\bar\partial_{\operatorname{End}}a+wa-(-1)^{|a|}av .
$$
Since the fibre differentials vanish, the degree-zero form components
of the two homotopy inverse identities are inverse identities for $f_0$.
Moreover $\bar\partial_{\operatorname{End}}f_0=0$, so $f_0$ is parallel.
If $f_i$ is harmonic for $i<p$, then
$$
 \bar\partial_{\operatorname{End}}f_p
   =\sum_{q=2}^{p+1}(f_{p+1-q}v_q-w_qf_{p+1-q})
$$
is harmonic and exact, hence zero. For $p\geq1$ write
$f_p=f_p^{\mathrm{harm}}+\bar\partial_{\operatorname{End}}b$
with $b$ of exterior degree $p-1$ and internal degree $-p$.
Replacing $f$ by $f-\mathbb{D}_{w,v}b$ preserves its class and its lower
components and makes $f_p$ harmonic. We obtain $g\in A^0$ with
$wg=gv$. Its component $g_0=f_0$ has a parallel inverse. Factoring
out $g_0$ and using nilpotence in positive exterior degree gives
$g^{-1}\in A^0$. Conversely, such a $g$ is a strict isomorphism of the
two cohesive modules.
\end{proof}

Fix $x\in X$ and set $U^\bullet:=V_x^\bullet$ and $U:=V_x$ with the grading forgotten. For $v$ as in
\eqref{eq:duyPFreduced} let $W_q(v)_x\subseteq\operatorname{End}^{1-q}U^\bullet$
be the linear span of
$$
 P_\gamma^{-1}v_q(y)(\bar u_1,\ldots,\bar u_q)P_\gamma,
 \hspace{3mm} y\in X,\quad \bar u_i\in T_y^{0,1}X,
$$
where $P_\gamma:V_x\to V_y$ is parallel transport along any piecewise
smooth path from $x$ to $y$. The span is invariant under holonomy at $x$
since we allow all such paths. Parallel transport therefore gives a
well-defined smooth parallel subbundle $W_q(v)$ of
$\operatorname{End}^{1-q}V^\bullet$. In a local parallel trivialization it is a fixed
subspace, so it is a holomorphic unitary flat subbundle. Put
$W(v):=\bigoplus_{q\geq2}W_q(v)$, with $W_q(v)$ in degree $1-q$.
For $W:=W(v)$ write $WU:=\sum_{S\in W_x}S(U)$.
We use the ordinary exterior algebra on the underlying vector space,
with the internal degree of a wedge equal to the sum of the internal
degrees of its factors.

\begin{theorem}\label{thm:duyPFexterior}
The following statements are equivalent:
\begin{enumerate}
\item\label{it:duyProjective} $\mathscr{F}$ admits a projectively flat HYM representative.
\item\label{it:duyRelations} The $(A^0)^\times$-orbit of $v$ contains an element $w$ such that
$w_q=0$ for odd $q$ and, writing $W:=W(w)$ and $m:=\operatorname{rk}W$,
\begin{equation}\label{eq:duyPFtest}
 ST+TS=0\quad(S,T\in W_x),\hspace{5mm}
 R=2^m\dim_{\mathbb{C}}(U/WU).
\end{equation}
\item\label{it:duyFree} For some $w$ in the same orbit the odd components vanish and
the action of $W(w)_x$ makes $U^\bullet$ a free graded module over
$\Lambda^\bullet W(w)_x$.
\end{enumerate}
For such a $w$ the action gives a parallel holomorphic isomorphism
\begin{equation}\label{eq:duyPFwedge}
 \Lambda^\bullet W\otimes K^\bullet\xrightarrow{\ \sim\ }V^\bullet,
 \hspace{4mm} K^\bullet:=(WV^\bullet)^\perp .
\end{equation}
The orthogonal complement here is taken for the initially chosen
Hermitian--Einstein metric. There is a pure graded metric solving
\eqref{eq:linear-hym} and \eqref{eq:PF-full-components} on
$\bar\partial_V+w$ for which $W$ acts by exterior multiplication
on the first factor of \eqref{eq:duyPFwedge} with its exterior metric.
In particular every $0\ne S\in W_x$ satisfies
$\ker S=\operatorname{im}S$ and $\operatorname{rk}S=R/2$.
\end{theorem}

\begin{proof}
Assume (\ref{it:duyProjective}). By Thms.~\ref{thm:cohesive-PF}
and~\ref{thm:hym-parallelism}, $d=0$ and the holomorphic diagonal
is $V^\bullet$. Its connection is the one fixed above. For the
solution metric, \eqref{eq:PF-full-components} gives
$\partial_{\End}w_q=0$ for $q\ge2$. Thus $w$ belongs to the orbit
of $v$ by \eqref{eq:duyPFharm} and Lem.~\ref{lem:duyPFharm}.
For odd $q\ge3$ each coefficient $T$ of $w_q$ satisfies
$[T^\dagger,T]=0$ by \eqref{eq:PF-diag-coeff} and the ordinary
trace. Being normal and strictly degree-lowering, $T$ vanishes.

For coefficients $S,T$ at the same point, the two signs in
\eqref{eq:PF-mixed-coeff} agree in even degrees. The anticommutator
is scalar, and zero for distinct degrees. We prove that on the
entire span $W_x$ one has
\begin{equation}\label{eq:duyPFmixed}
 ST^\dagger+T^\dagger S
      =\frac{2}{R}\operatorname{tr}(T^\dagger S)\operatorname{id}_U .
\end{equation}
Trivialize $\End V$ on $\widetilde X$ by parallel transport from
a lift of $x$. This preserves the grading, product and adjoint.
By \eqref{eq:duyPFharm} the coefficients $S(\bar z),T(\bar z)$
in local antiholomorphic coordinates are antiholomorphic. Put
$\Pi_0(A):=A-R^{-1}\operatorname{tr}(A)\mathrm{id}_U$. The tensor on
$\overline{\widetilde X}\times\widetilde X$ with local coefficients
\begin{equation*}\tag{\theequation a}\label{eq:duyPFpolar}
 H(\bar z,\zeta):=\Pi_0\big(S(\bar z)T(\bar\zeta)^\dagger
                   +T(\bar\zeta)^\dagger S(\bar z)\big),
 \hspace{4mm} H(\bar z,z)=0,
\end{equation*}
is holomorphic. Indeed, the two covector factors are in separate
variables. Each Taylor coefficient at the origin of a diagonal
chart is
$(\alpha!\beta!)^{-1}\partial_{\bar z}^\alpha\partial_z^\beta
[H(\bar z,z)]_{z=0}=0$. By analytic continuation \eqref{eq:duyPFpolar}
vanishes on the connected product. Arbitrary lifts account for
all paths since $\End V$ is flat. Taking the trace and using
sesquilinearity gives \eqref{eq:duyPFmixed}.

Setting $T=S$ in \eqref{eq:duyPFmixed} and commuting with $S$
gives $[S^2,S^\dagger]=0$, so $S^2$ is normal and
nilpotent. Thus $S^2=0$ and polarization gives $ST+TS=0$.
Choose a homogeneous orthonormal basis $S_1,\ldots,S_m$ for
$\langle S,T\rangle:=2\operatorname{tr}(T^\dagger S)/R$. Put $N_i:=S_iS_i^\dagger$.
Since $S_i^\dagger S_i=1-N_i$ and $N_iS_j=S_jN_i$ for $i\ne j$,
the $N_i$ are commuting orthogonal projections. For $I\subseteq
\{1,\ldots,m\}$ write $S_I$ for the ordered product and
$P_0:=\prod_i(1-N_i)$. Moving distinct generators past their adjoints gives
\begin{equation*}\tag{\theequation b}\label{eq:duyPFprojections}
 S_I^\dagger S_I=\prod_{i\in I}(1-N_i),\hspace{3mm}
 S_IP_0S_I^\dagger=\prod_{i\in I}N_i\prod_{j\notin I}(1-N_j),
 \hspace{3mm}\sum_I S_IP_0S_I^\dagger=1 .
\end{equation*}
Thus $S_I$ maps $P_0U=\bigcap_i\ker S_i^\dagger=(WU)^\perp$
isometrically onto each corresponding summand in
\eqref{eq:duyPFprojections}. Their dimensions give \eqref{eq:duyPFtest}.

Under (\ref{it:duyRelations}) the action factors through
$\Lambda^\bullet W$. The map $W\otimes V^\bullet\to V^\bullet$
is parallel, hence of constant rank. Its image and the orthogonal
complement for the initial metric are graded parallel subbundles.
Their projections are holomorphic, so the smooth splitting
$V^\bullet=K^\bullet\oplus WV^\bullet$ is holomorphic.
Iteration gives $V^\bullet=\sum_{a=0}^m(\Lambda^aW)K^\bullet$
since $\Lambda^{m+1}W=0$. Thus \eqref{eq:duyPFwedge} is surjective
and has equal ranks by \eqref{eq:duyPFtest}. This proves
(\ref{it:duyFree}). Conversely, for a free module
$U^\bullet\simeq\Lambda^\bullet W_x\otimes L^\bullet$ we have
$U/WU\simeq L^\bullet$ and $R=2^m\dim L^\bullet$, giving
\eqref{eq:duyPFtest}.

Give $W$ the metric $2\operatorname{tr}(T^\dagger S)/R$ for the initial adjoint.
Transport the exterior metric tensored with the induced metric on
$K^\bullet$ by \eqref{eq:duyPFwedge}. This graded metric is parallel,
so the Chern connection is unchanged. For the new adjoint,
$$
 L_T^\dagger=\iota_{\langle-,T\rangle},\hspace{4mm}
 L_SL_T^\dagger+L_T^\dagger L_S=\langle S,T\rangle\,\mathrm{id}.
$$
Distinct degrees are orthogonal. Thus \eqref{eq:PF-mixed-coeff}
vanishes for $p\ne q$ and \eqref{eq:PF-diag-coeff} is scalar.
The other equations in \eqref{eq:PF-full-components} and
\eqref{eq:linear-hym} follow from $d=0$, $\partial_{\End}w_q=0$
and its adjoint, $F_V=\eta_1\mathrm{id}$ and $i\Lambda_\omega\eta_1=\lambda$.
For $S\ne0$, $L_S^\dagger/\langle S,S\rangle$ contracts $L_S$,
so $\ker S=\im S$ and $\operatorname{rk}S=R/2$.
\end{proof}

For example, the graded ranks in \eqref{eq:duyPFwedge} satisfy
$$
 \sum_j\operatorname{rk}(V^j)t^j=
 \left(\sum_j\operatorname{rk}(K^j)t^j\right)
       \prod_{\substack{2\leq q\leq n\\ q\ \mathrm{even}}}
                (1+t^{1-q})^{\operatorname{rk}W_q}.
$$
In particular a nonzero higher term forces the virtual rank to vanish.

\subsubsection{The ideal generated by the higher components}
\label{subsec:duyPFideal}
We reduce the orbit condition in Thm.~\ref{thm:duyPFexterior} to a
linear equation and a determinant. Start with any HYM representative
$(\EQ,\sigma,h,\phi)$ of $\mathscr{F}$ as in Def.~\ref{def:metrization},
with $\Delta_\omega^+(\mathscr{F})=0$. By Thm.~\ref{thm:hym-parallelism}
we may take
$$
 V^j:=\ker(\Delta_h|_{D^j}),\hspace{3mm}
 \nabla_V:=\nabla_h|_{V^\bullet},\hspace{3mm}
 U^\bullet:=V_x^\bullet,\hspace{3mm}
 G:=\overline{\operatorname{Hol}_x(\nabla_V)}
       \subseteq\prod_j\mathrm{U}(U^j,h_x).
$$
Thus $G$ is the compact closure of the holonomy on the fibre. Note also that the gauge group $\mathrm{GL}$ acts on
the cohesive differential. By Lem.~\ref{lem:duyPFharm} we may
represent $B(\EQ)$ on $V^\bullet$ by \eqref{eq:duyPFreduced}.
The harmonic term $v$ is unique up to conjugation by $(A^0)^\times$.

Trivialize $\End V$ over $\widetilde X$ from a lift of $x$. Let
$B^\bullet$ be the unital algebra of scalar forms generated by the
entries $\ell(\widetilde a)$, $a\in A^\bullet$,
$\ell\in(\End U)^\vee$, graded by exterior degree. By
\eqref{eq:duyPFharm} these forms are antiholomorphic and $B^0=\CC$.
With $B^+:=\bigoplus_{q>0}B^q$ we have $(B^+)^{n+1}=0$, so finite
generation gives finite dimension. For $g\in G$ we have
\begin{equation}\label{eq:duyPFinv}
 g\cdot\ell(\widetilde a):=(\ell\circ\operatorname{Ad}_{g}^{-1})(\widetilde a),
 \hspace{4mm}
 A^\bullet=(B^\bullet\otimes_{\CC}\End^\bullet U^\bullet)^G .
\end{equation}
Indeed $\gamma^*\widetilde a=\operatorname{Ad}_{g_\gamma}\widetilde a$
for a deck transformation $\gamma$, with $g_\gamma$ inverse transport
along the projection of a path from the chosen lift to its translate.
Flatness of $\End V$ makes $\operatorname{Ad}_{g_\gamma}$ independent
of the path. These conjugations are dense in $\operatorname{Ad}(G)$.
Each relation among the entries holds after inverse pullback.
Since the transformed relation is polynomial in the entries of
$\operatorname{Ad}_g^{-1}$, it holds for all $g\in G$.
Invariant tensors descend and are harmonic by \eqref{eq:duyPFharm}, proving
\eqref{eq:duyPFinv} with the total grading and Koszul product.

Using \eqref{eq:duyPFinv}, define the $G$-invariant ideal
$$
 I(v):=\bigl((1\otimes\ell)v_q\mid q\ge2,\ \ell\in(\End U)^\vee\bigr)
 \subset B^\bullet .
$$
For $g\in(A^0)^\times$ the inclusion
$I(gvg^{-1})\subseteq I(v)$ applied also to $g^{-1}$ gives equality.
To take the coefficients modulo multiples of those of lower exterior degree, set
\begin{equation*}\tag{\theequation a}\label{eq:duyPFgenerators}
 \begin{aligned}
 \bar v&:=v\bmod B^+I(v),\hspace{4mm}
 \bar v_q:=v_q\bmod B^+I(v),\\
 W_q(\bar v)_x&:=\left\{(\ell\otimes1)\bar v_q:
       \ell\in\bigl((I(v)/B^+I(v))^q\bigr)^\vee\right\}
       \subseteq W_q(v)_x\subseteq\End^{1-q}U^\bullet .
 \end{aligned}
\end{equation*}
The first inclusion follows since evaluations on tangent tuples span
$(B^q)^\vee$ and every functional on $I(v)^q$ extends to $B^q$.
Since the coefficients of $\bar v_q$ span $(I(v)/B^+I(v))^q$,
contraction identifies its dual $G$-equivariantly with $W_q(\bar v)_x$.
Write $W_x:=\bigoplus_{q\ge2}W_q(\bar v)_x$, with $W_q(\bar v)_x$
in degree $1-q$. In the identification $W_x^\vee\simeq I(v)/B^+I(v)$
we give $W_q(\bar v)_x^\vee$ exterior degree $q$.
For $w:=gvg^{-1}$ we have $\bar w_q=g_0\bar v_qg_0^{-1}$.
Changes of lift act by monodromy, and graded holomorphic
identifications of the cohomology bundles are parallel by the argument
before \eqref{eq:duyPFharm}.

If $W_q(\bar v)_x=0$ for odd $q$, choose a graded $G$-equivariant
section $\beta:W_x^\vee\to I(v)$ of the quotient map by averaging over $G$.
For a homogeneous basis $S_i$ of $W_x$ with dual basis $S_i^\vee$ put
$$
 \beta_i:=\beta(S_i^\vee),\hspace{4mm}
 v_\beta:=\sum_i\beta_i\otimes L_{S_i}\quad\text{on }\Lambda^\bullet W_x .
$$
This is the image of the identity tensor, hence $G$-invariant.
It has total degree one and square zero since the $\beta_i$ are even
and the exterior multiplications anticommute.

\begin{theorem}\label{thm:duyPFlinear}
Under the hypotheses of \S\ref{subsec:duyPFextensions}, let
$V^j$, $\nabla_V$, $U^\bullet$ and $G$ be as above for an HYM
representative of $\mathscr{F}$. Form $W_q(\bar v)_x$ by
\eqref{eq:duyPFgenerators}. Then $\mathscr{F}$ admits a projectively
flat HYM representative if and only if
\begin{enumerate}
\item\label{it:duyEven} $W_q(\bar v)_x=0$ for every odd $q$.
\item\label{it:duyFactor} There is a finite-dimensional graded continuous
$G$-module $K^\bullet$ with
$U^\bullet\simeq\Lambda^\bullet W_x\otimes K^\bullet$ as graded $G$-modules.
\item\label{it:duyUnit} The polynomial $f\mapsto\det(f_0)$ is not identically
zero on the vector space
\begin{equation}\label{eq:duyPFlinear}
 \left\{ f\in
 \left(B^\bullet\otimes
 \Hom^\bullet(U^\bullet,\Lambda^\bullet W_x\otimes K^\bullet)
 \right)^{G,0}\ \middle|\
 fv=(v_\beta\otimes\mathrm{id}_{K^\bullet})f\right\}.
\end{equation}
Here $G,0$ means invariants of total degree zero and $f_0$ is the
exterior-degree-zero part in any bases of source and target.
\end{enumerate}
Condition (\ref{it:duyFactor}) determines $K^\bullet$ up to a $G$-equivariant isomorphism of graded objects and moreover, whe (1),(2),(3) are satisfied, it is given explicitly by
\begin{equation*}\tag{\theequation a}\label{eq:duyPFquotient}
 K^\bullet\simeq U^\bullet/W_xU^\bullet,\hspace{4mm}
 W_xU^\bullet:=\sum_{S\in W_x}S(U^\bullet).
\end{equation*}
The test is independent of $\beta$. Among objects satisfying
(\ref{it:duyEven})--(\ref{it:duyUnit}), the graded cohomology
bundles and $I(v)$ determine $\mathscr{F}$ up to isomorphism.
\end{theorem}

\begin{proof}
In (\ref{it:duyFactor}) the degree-zero part of $\Lambda^\bullet W_x$
is $\CC$ and the other degrees are negative. In the representation
ring of the compact group $G$,
$$
 [K^j]=[U^j]-\sum_{d<0}[(\Lambda^\bullet W_x)^d]\,[K^{j-d}].
$$
Descending from the highest degree gives uniqueness by complete
reducibility. For $f$ in \eqref{eq:duyPFlinear}, reduction modulo
$B^+I(v)$ gives $f_0S=(L_S\otimes1)f_0$ for every $S\in W_x$.
If $f_0$ is invertible, quotienting by the images gives
\eqref{eq:duyPFquotient}.

Suppose a projectively flat solution exists. Take $w:=gvg^{-1}$
as in Thm.~\ref{thm:duyPFexterior} and let $D_q\subset B^q$ be
the span of the entries of $w_q$. Contraction with $w_q$ identifies
$D_q^\vee$ with $W_q(w)_x$ equivariantly. Indeed the entries span
$D_q$ and evaluations on all tangent tuples on $\widetilde X$ span
$D_q^\vee$. Give $D_q^\vee$ degree $1-q$. By \eqref{eq:duyPFwedge},
for dual homogeneous bases $\delta_j,u_j$ of $D:=\bigoplus_qD_q$
and $D^\vee$,
\begin{equation*}\tag{\theequation b}\label{eq:duyPFfreeD}
 U^\bullet\simeq\Lambda^\bullet D^\vee\otimes K_0^\bullet,
 \hspace{3mm} K_0^\bullet:=(W(w)_xU)^\perp,\hspace{3mm}
 w=\sum_j\delta_j\otimes L_{u_j}\otimes1 .
\end{equation*}
Here $K_0^\bullet$ is the fibre of the bundle $K^\bullet$ in
\eqref{eq:duyPFwedge}. Parallelism gives $G$-equivariance. The entries
generate $I(w)=I(v)$, so $\pi:D\to I(v)/B^+I(v)\simeq W_x^\vee$
is onto. This gives (\ref{it:duyEven}). Under $D^\vee\simeq W(w)_x$
the dual inclusion sends $S$ to $g_0Sg_0^{-1}$.
By compactness of $G$, $\pi$ splits equivariantly, giving
$D\simeq W_x^\vee\oplus D'$ with $D':=\ker\pi$.
Wedging the $W_x$-generators first gives (\ref{it:duyFactor}) with
$K^\bullet:=\Lambda^\bullet(D')^\vee\otimes K_0^\bullet$.

For any graded $G$-equivariant section $\beta$, the ideal $J:=(\beta_i)$ satisfies
$I(v)=J+B^+I(v)$, hence $I(v)=J$ by nilpotence. The multiplication
$\mu_\beta:B^\bullet\otimes W_x^\vee\twoheadrightarrow I(v)$,
$b\otimes c\mapsto b\beta(c)$, thus admits a graded equivariant
right inverse by compactness. Restrict it to $D$ to obtain $s$ with
$\mu_\beta s(d)=d$ and $s\bmod B^+=\pi$. On
$B^\bullet\otimes\Lambda^\bullet D^\vee$ define the $B^\bullet$-algebra map
\begin{equation*}\tag{\theequation c}\label{eq:duyPFchange}
 \Phi(S)(d):=(1\otimes S)s(d)\quad(S\in W_x,\ d\in D),
 \hspace{4mm} \Phi|_{(D')^\vee}:=\mathrm{id}.
\end{equation*}
In \eqref{eq:duyPFchange} the $u_j$-coefficient for $S\in W_q(\bar v)_x$
has even degree $\deg\delta_j-q$. Thus each term has degree $1-q$
and the images anticommute. Equivariance follows from that of $s$
and invertibility from $\Phi\equiv1\bmod B^+$. Evaluating on $d\in D$ gives
$$
 \Phi\Big(\sum_i\beta_i S_i\Big)(d)
 =\mu_\beta s(d)=d=\Big(\sum_j\delta_j u_j\Big)(d).
$$
Thus in \eqref{eq:duyPFfreeD}, $(\Phi^{-1}\otimes1)g$ satisfies
\eqref{eq:duyPFlinear} with invertible constant term.

Conversely choose $f$ with $\det(f_0)\ne0$. Since $(B^+)^{n+1}=0$,
$f$ is invertible. By (\ref{it:duyFactor}) and \eqref{eq:duyPFinv}
the orbit contains $v_\beta\otimes1$. The $\beta_i$ are independent
modulo $B^+I(v)$, so the same evaluation argument gives coefficient
span $L_{W_x}\otimes1$. Freeness proves the assertion by
Thm.~\ref{thm:duyPFexterior}. For fixed cohomology bundles and $I(v)$,
identify the spaces $W_x$ through $(I(v)/B^+I(v))^\vee$ and choose
the same $\beta$ and $K^\bullet$. Both objects are then isomorphic
to this model by Lem.~\ref{lem:duyPFharm}.
\end{proof}

The following example shows that condition~(\ref{it:duyUnit}) of
Thm.~\ref{thm:duyPFlinear} does not follow from
(\ref{it:duyEven}) and~(\ref{it:duyFactor}), even when the action
of $W_x$ on $U^\bullet$ already makes it a free graded
$\Lambda^\bullet W_x$-module.

\begin{example}\label{ex:duy-torus}
Let $X$ be a complex torus of dimension three, equipped with a flat K\"ahler metric.
Choose invariant forms $\alpha,\beta$ of types $(0,1),(0,2)$
with $\gamma:=\alpha\wedge\beta\ne0$. Take the trivial graded
bundle with fibre $U^\bullet:=\bigoplus_{j=0}^3\CC e_j$,
$|e_j|:=j$. For $a,b\in\CC$ define $T,S$ by
$$
 Te_3:=e_2,\qquad Te_1:=e_0,\qquad
 Se_3:=a e_1,\qquad Se_2:=b e_0,
$$
all other values being zero. Let $\mathscr{F}_{a,b}$ be represented by
$$
 \mathbb{E}'':=\bar\partial+v,\hspace{4mm}
 v:=\beta T+\gamma S .
$$
The invariant forms are parallel, hence harmonic, and $v^2=0$ by
dimensional reasons. Then, the standard metric solves \eqref{eq:linear-hym} with scalar
$\lambda=0$ and according to the exterior-degree filtration in the proof of
Thm.~\ref{thm:hym-parallelism}, the four cohomology sheaves are
trivial line bundles in this case. It follows that  $r=0$ and $\Delta_\omega^+(\mathscr{F}_{a,b})=0$.

The corresponding connection is trivial, so we have $G=\{1\}$ and, moreover, the harmonic forms are thus
translation invariant. Then, $B^\bullet$ is the algebra of
invariant $(0,*)$-forms and since $\gamma=\alpha\wedge\beta$, we have
$$
 I(v)=(\beta),\qquad \bar v=\beta T\bmod B^+I(v),\qquad
 W_x=\CC T .
$$
Since $T^2=0$ and $e_1,e_3,Te_1,Te_3$ form a basis, the canonical action gives
a graded isomorphism
$$
 \Lambda^\bullet(\CC T)\otimes(\CC e_1\oplus\CC e_3)
 \xrightarrow{\ \sim\ }U^\bullet .
$$
Moreover, using the fact that the class of $\beta$ generates $I(v)/B^+I(v)$ and its homogeneous
lift is $\beta$, we have that under the above isomorphism \eqref{eq:duyPFlinear}
becomes
$$
 f(\beta T+\gamma S)=(\beta T)f .
$$
Writing $f=\sum_p f_p$ in terms of exterior degree, we see there is a unique
$Q\in\End^{-1}U^\bullet$ with $f_1\wedge\beta=\gamma Q$,
since $\gamma$ spans the invariant $(0,3)$-forms. The equations
in exterior degrees two and three are
$$
 f_0T=Tf_0,\hspace{4mm} f_0S+QT+TQ=0 .
$$
Indeed $(\beta T)f_1=-\gamma TQ$ by the Koszul rule.
The first equation gives $f_0=\operatorname{diag}(s,s,t,t)$
in the ordered basis $e_0,e_1,e_2,e_3$. Since $T^2=0$, the ordinary
commutator of $T$ with $QT+TQ$ vanishes. Hence
$$
 0=f_0[T,S]e_3=s(a-b)e_0,\hspace{4mm}
 \det(f_0)=s^2t^2 .
$$
If $a\ne b$ the determinant vanishes identically. If $a=b$, let
$P$ send $e_2$ to $e_1$ and vanish on the other basis vectors.
Then $S=a(PT+TP)$ and $f:=1-a\alpha P$ solves
\eqref{eq:duyPFlinear} with $f_0=1$. Thus
$$
 \mathscr{F}_{a,b}\text{ admits a projectively flat HYM representative}
 \quad\Longleftrightarrow\quad a=b .
$$
In particular $\mathscr{F}_{0,0}$ and $\mathscr{F}_{1,0}$ have the
same graded cohomology bundles, the same ideal and the same $\bar v$.
Only $\mathscr{F}_{0,0}$ admits a projectively flat HYM representative.
\end{example}

We return to the fixed graded cohomology bundle $V^\bullet$ of
\S\ref{sec:pf-main}. For a homogeneous ideal
$I\subseteq\bigoplus_{q\geq2}B^q$, recall that
$W(I):=\bigoplus_{q\geq2}W_q(I)$, where
$W_q(I):=((I/B^+I)^q)^\vee$ has degree $1-q$.
We can now state and prove Thm.~\ref{thm:pf-main}.
\restatetheorem{thm:pf-main}{\ProjectiveFlatnessStatement}
\begin{proof}
By Lem.~\ref{lem:duyPFharm} and the invariance of $I(v)$ under
$(A^0)^\times$, the ideal depends only on the isomorphism class of
$\mathscr{F}$. Changing the identifications of its cohomology
bundles acts by a parallel graded automorphism, hence by a unit
of $A^0$. Contraction with $\bar v$ identifies $W_q(I(v))$ with
$W_q(\bar v)_x$ by \eqref{eq:duyPFgenerators}.
Thm.~\ref{thm:duyPFlinear} gives the two necessary conditions
and injectivity on the classes admitting a projectively flat HYM
representative.

Conversely let $I$ satisfy the two conditions of
Thm.~\ref{thm:pf-main}. Choose a graded $G$-equivariant section of
$I\to I/B^+I$ by averaging over $G$. Let $\beta_i$ be the lifts of
a homogeneous basis and $S_i$ the dual basis of $W(I)$.
Since $I=(\beta_i)+B^+I$ and $(B^+)^{n+1}=0$, iteration gives
$I=(\beta_i)$. Use the graded $G$-isomorphism in the second condition
to regard
$$
 v:=\sum_i\beta_i\otimes L_{S_i}\otimes\mathrm{id}_{K^\bullet}
$$
as an element of $B^\bullet\otimes\End^\bullet U^\bullet$.
The tensor is $G$-invariant and has total degree one. By
\eqref{eq:duyPFinv} it descends to a sum of harmonic forms
$v_q\in A^{q,1-q}$ with $q\geq2$ even. The $\beta_i$ commute
and the $L_{S_i}$ anticommute, whence $v^2=0$.
Thus $\bar\partial_V+v$ defines a cohesive module. With the
direct sum of the Hermitian--Einstein metrics on $V^j$ it solves
\eqref{eq:linear-hym} since $d=0$. Its cohomology sheaves are
$\mathscr{O}_X(V^j)$ by the same filtration as in the proof of
Thm.~\ref{thm:hym-parallelism}.

The endomorphisms $L_{S_i}\otimes\mathrm{id}_{K^\bullet}$ are
linearly independent, as is seen by applying them to $1\otimes k$
for $0\ne k\in K^\bullet$. Consequently $I(v)=(\beta_i)=I$.
Since the $\beta_i$ are independent modulo $B^+I$, the transported
coefficient space $W(v)_x$ is the span of these endomorphisms.
Indeed, evaluations on tangent tuples span the dual of each
space of coefficients on $\widetilde X$. The module is free by
construction, so Thm.~\ref{thm:duyPFexterior} gives a projectively
flat HYM representative.

Finally $I(v)=0$ precisely when $v=0$, which gives the split
Dolbeault model. If $I\ne0$, nilpotence of $B^+$ gives $W(I)\ne0$.
Each generator has odd internal degree. Hence the even and odd
parts of $\Lambda^\bullet W(I)$ have equal dimension, forcing
$r=0$ by the second condition.
\end{proof}

\subsubsection{The connecting classes on a surface}
\label{subsec:duyPFsurface}
Suppose that $\dim X=2$. With the notation of \eqref{eq:hym-truncation} let
\begin{equation}\label{eq:duyPFadj}
 \xi_j:\mathscr{V}^j[-j]\xrightarrow{\ \delta_j\ }
      \mathscr{F}_{j-1}[1]\xrightarrow{\ p_{j-1}[1]\ }
      \mathscr{V}^{j-1}[2-j] .
\end{equation}
We regard $\xi_j$ as an element of
$\operatorname{Ext}^2_X(\mathscr{V}^j,\mathscr{V}^{j-1})$.
In the construction of Prop.~\ref{prop:hym-existence} only the components
$\xi_{j-1,j}$ of \eqref{eq:hym-exterior-degree} can occur. By \eqref{eqn: DistTrianglDiag} they represent
\eqref{eq:duyPFadj}, with the Dolbeault resolutions used there.
Thus $v_2$ in \eqref{eq:duyPFreduced} is obtained by taking the
harmonic representatives of the classes $\xi_j$.
The product of a form of positive exterior degree with $v_2$ is zero.
Consequently $g v_2g^{-1}=g_0v_2g_0^{-1}$, and the conditions of
Thm.~\ref{thm:duyPFexterior} can be tested directly on $v_2$.
There is no need to choose higher lifts of the $\xi_j$.
If $X$ is simply connected, the matrix units of a homogeneous
orthonormal basis of $V_x$ extend to parallel holomorphic
endomorphisms $e_{ab}$ by flatness of $\End V$. The orthogonal projections $e_{aa}$
split $V$ holomorphically into lines identified by $e_{a1}$ with
$L:=\im e_{11}$. Since evaluations on tangent pairs span the dual of
the harmonic $(0,2)$-forms, $W_2(v)_x$ is the image of contraction
with $\sum_j\xi_j$ on $H^2(X,\mathscr{O}_X)^\vee$.
Thm.~\ref{thm:duyPFexterior} now gives the following criterion.

\begin{corollary}\label{cor:duyPFsurface}
Let $X$ be a simply connected compact K\"ahler surface.
Suppose $0\ne\mathscr{F}$ admits an HYM representative and
$\Delta_\omega^+(\mathscr{F})=0$.
There is a holomorphic line bundle $L$ and a graded vector space
$U^\bullet$ such that $V^j\simeq L\otimes_{\mathbb{C}}U^j$ holomorphically.
Let
$$
 \xi:=\sum_j\xi_j\in H^2(X,\mathscr{O}_X)\otimes
                  \operatorname{End}^{-1}U^\bullet.
$$
Let $S\subseteq H^2(X,\mathscr{O}_X)$ be the
smallest subspace with $\xi\in S\otimes\operatorname{End}^{-1}U^\bullet$.
Then $\mathscr{F}$ admits a projectively flat HYM representative if
and only if the map
$S^\vee\longrightarrow\operatorname{End}^{-1}U^\bullet,$ which acts according to
 $\ell\longmapsto(\ell\otimes1)\xi,$
extends to an action of $\Lambda^\bullet S^\vee$ for which
$U^\bullet$ is graded free. 
\end{corollary}

\begin{corollary}\label{cor:duyPFKthree}
Let $X$ be a K3 surface and fix $0\ne\beta\in H^2(X,\mathscr{O}_X)$.
Let $\mathscr{B}_\beta$ be given by a triangle
$$
 \mathscr{O}_X\longrightarrow\mathscr{B}_\beta
 \longrightarrow\mathscr{O}_X[-1]\xrightarrow{\ \beta\ }\mathscr{O}_X[1].
$$
A nonzero object of $D_{\mathrm{coh}}^b(X)$ admits a projectively
flat HYM representative for some $\lambda$ if and only if, for a
holomorphic line bundle $\mathscr{L}$, it is a finite direct sum of
shifts of $\mathscr{L}$ or a finite direct sum of shifts of
$\mathscr{L}\otimes\mathscr{B}_\beta$. In either case
$\lambda=2\pi\mu_\omega(\mathscr{L})/\operatorname{Vol}_\omega(X)$.
\end{corollary}

\begin{proof}
Given a projectively flat HYM representative, Thm.~\ref{thm:cohesive-PF}
and Cor.~\ref{cor:duyPFsurface} give $V^j\simeq L\otimes_{\CC}U^j$.
Put $\mathscr{L}:=\mathscr{O}_X(L)$. By Serre duality $H^2(X,\mathscr{O}_X)=\CC\beta$.
For $T:=(\beta^\vee\otimes1)\xi$, where $\beta^\vee(\beta)=1$, we have $\xi=\beta\otimes T$ and
$$
 T=0\ \Longrightarrow\ v_2=0\ \Longrightarrow\
 \mathscr{F}\simeq\bigoplus_j\mathscr{H}^j(\mathscr{F})[-j]
 \simeq\bigoplus_j(\mathscr{L}\otimes_{\CC}U^j)[-j].
$$
For $T\ne0$, choose homogeneous free generators $u_a$ as in
Cor.~\ref{cor:duyPFsurface}. Then
$$
 U^\bullet=\bigoplus_a(\CC u_a\oplus\CC Tu_a),\hspace{4mm}
 \mathscr{F}\simeq\bigoplus_a
 (\mathscr{L}\otimes\mathscr{B}_\beta)[1-|u_a|].
$$
Indeed, tensoring each pair with $L$ gives a holomorphic summand
preserved by $v_2$. Its connecting class is $\beta$ up to the sign
of the shift, absorbed by changing the sign of one basis vector.

Conversely a holomorphic line bundle admits a Hermitian--Einstein metric
by Thm.~\ref{thm:duy-classical}. Indeed, on the first type of object we may simply use its orthogonal copies while on objects of the second type, we have that same metric on the cohomology bundles gives
common scalar curvature and the operator $T$ is a direct sum of the
pairs just described. Cor.~\ref{cor:duyPFsurface} applies.
The exact form of the scalar then follows from Thm.~\ref{thm:hym-parallelism}.
\end{proof}

\subsubsection{The two-term case}\label{sec:two-term}
Let $X$ and $\beta$ be as in Cor.~\ref{cor:duyPFKthree}.
For $r_0,r_1>0$ consider
\begin{equation}\label{eq:duyPFmatrix}
 \mathscr{O}_X^{\oplus r_0}\longrightarrow\mathscr{F}_T
 \longrightarrow\mathscr{O}_X^{\oplus r_1}[-1]
 \xrightarrow{\ \beta T\ }\mathscr{O}_X^{\oplus r_0}[1],
 \hspace{3mm} T:\mathbb{C}^{r_1}\longrightarrow\mathbb{C}^{r_0}.
\end{equation}
By Thm.~\ref{thm:derived-duy} all $\mathscr{F}_T$ have scalar HYM representatives with $\lambda=0$,
and $\Delta_\omega^+(\mathscr{F}_T)=0$. Full projective flatness is
possible precisely for $T=0$ or $T$ an isomorphism.
When $r_0=r_1=2$, the classes of ranks zero and two admit projectively
flat HYM representatives, whereas those of rank one admit none.
In particular the direct sum of a nonsplit block and a split block
cannot be made projectively flat by changing the representative.

For $T\ne0$ we obtain a Kempf--Ness criterion for the connecting
morphism. Let $g:=(g_0,g_1)\in\operatorname{GL}_{r_0}(\mathbb{C})\times
\operatorname{GL}_{r_1}(\mathbb{C})$, $A:=g_0Tg_1^{-1}$, and set
$$
 \mathcal{N}_T(g):=\operatorname{tr}(A^\dagger A)
       -2\log|\det g_0|+2\log|\det g_1| .
$$
Then $\mathscr{F}_T$ admits a projectively flat HYM representative if
and only if $\mathcal{N}_T$ attains a minimum. Indeed the change of
metrics $h_i:=g_i^\dagger g_i$ expresses $T$ in orthonormal coordinates
as $A$. The connection on the two trivial bundles is the trivial
one by uniqueness of the Hermitian--Einstein connection. Thus all
its parallel metrics are constant in these trivializations. For projective
flatness, \eqref{eq:PF-diag-coeff} at a point where the harmonic representative
of $\beta$ is nonzero requires
$AA^\dagger=c\operatorname{id}_{\mathbb{C}^{r_0}}$ and
$A^\dagger A=c\operatorname{id}_{\mathbb{C}^{r_1}}$ for the same $c>0$.
\begin{remark}
A constant rescaling of $g_0$ makes $c=1$.
Conversely, these two identities imply \eqref{eq:PF-full-components} on the harmonic
representative, since its mixed derivative terms vanish by
\eqref{eq:duyPFharm}.
\end{remark}
Now, fix two Hermitian $s_0,s_1$ and consider the differentiation along $g(u):=e^{us}g$, which gives the following relations:
$$
\begin{aligned}
 \left.\frac{d}{du}\right|_{0}\mathcal{N}_T(g(u))
   &=2\operatorname{tr}\big(s_0(AA^\dagger-\operatorname{id})\big)
    -2\operatorname{tr}\big(s_1(A^\dagger A-\operatorname{id})\big),\\
 \left.\frac{d^2}{du^2}\right|_{0}\mathcal{N}_T(g(u))
   &=4\|s_0A-As_1\|_{\mathrm{HS}}^2 .
\end{aligned}
$$
The second identify follows since here, we have that $B\mapsto s_0B-Bs_1$ is self-adjoint for the Hilbert--Schmidt
inner product. Every critical point
is a minimum by polar decomposition of $g'g^{-1}$, since left
multiplication by a unitary pair leaves $\mathcal{N}_T$ unchanged. If $\ker T\ne0$, take $g_1$
equal to $e^{-u}$ on the kernel and the identity on its orthogonal
complement, with $g_0=1$. If $\operatorname{im}T\ne\mathbb{C}^{r_0}$,
take $g_0$ equal to $e^u$ on its orthogonal complement and the identity
on the image, with $g_1=1$. In either case $A=T$ and
$\mathcal{N}_T(g)\to-\infty$ as $u\to+\infty$.

On the target and source, respectively, the commutator
$[A,A^\dagger]$ has blocks $AA^\dagger$ and $-A^\dagger A$ and the corresponding equations are given by King's equations (\cite{King1994}) for the quiver
$1\to0$ with $\theta_0:=1$ and $\theta_1:=-1$,
cf.~\cite[Thm.~5.1]{HKKP}.
They concern the representation defined by the connecting morphism.
Indeed, when $T$ is an isomorphism, $[\mathscr{F}_T]=0$ in
$K_0(X)$ by \eqref{eq:duyPFmatrix}, so $\mathscr{F}_T\ne0$ cannot
be Bridgeland semistable.
The split case $T=0$ has zero higher curvature and does not admit
the normalization $c=1$.

\subsection{Projectively flat graded connections and higher representations}\label{sec:duy-antweiler}
A notion of higher representation of the based loop space was given in
\cite[\S4]{AriasAbadSchaetz}. Antweiler \cite[\S5]{Antweiler} extended
this construction to connections with scalar curvature.
The objects in \eqref{eq:duyPFmatrix} illustrate the distinction
between the two curvature conditions. Each admits a flat graded lift,
but the connecting morphism can obstruct projective flatness of the
full Chern superconnection. We describe the passage from a higher
representation to an object of $D_{\mathrm{coh}}^b(X)$ and show in
\S\ref{sec:duy-spheres} how the action of based spheres on the fibre
cohomology of the lift $\mathbb{D}:=d_X+\beta T$ detects the obstruction.

Fix $x\in X$ and a closed complex $(1,1)$-form $\alpha$ on $X$.
In $\mathcal{P}(X)^\infty[\alpha]$ the brackets specify the curvature form
itself. In Prop.~\ref{prop:duy-antweiler} we write $[i\alpha/(2\pi)]$
for a de Rham class.
\begin{definition}\label{def:graded-curvature}
An object of $\mathcal{P}(X)^\infty[\alpha]$ is a
bounded graded smooth complex vector bundle $D^\bullet$ of finite rank
with a superconnection
$$
 \mathbb{D}:=a_0+\nabla+\sum_{k\ge2}a_k,\hspace{3mm}
 a_k\in A^k(X,\End^{1-k}D^\bullet)\quad(k\ne1),\hspace{3mm}
 \mathbb{D}^2=\alpha\,\mathrm{id}_{D^\bullet}.
$$
Here $\nabla$ preserves the grading and $\mathbb{D}$ has total degree one
for the sum of the de Rham and internal degrees. For two such objects
$(D^\bullet,\mathbb{D})$ and $(G^\bullet,\mathbb{G})$ we have
$$
 \begin{aligned}
 \Hom^k\bigl((D^\bullet,\mathbb{D}),(G^\bullet,\mathbb{G})\bigr)
 &:=\bigoplus_{p+r=k}A^p(X,\Hom^r(D^\bullet,G^\bullet)),\\
 \dHom f&:=\mathbb{G} f-(-1)^k f\mathbb{D} .
 \end{aligned}
$$
Composition is given by $(\gamma\otimes g)(\beta\otimes f)
:=(-1)^{|g|\deg\beta}(\gamma\wedge\beta)\otimes gf$.
Fixing $\alpha$ gives $\dHom^2 f=\alpha\wedge f-f\wedge\alpha=0$
\cite[Defs.~3.1.12, 4.0.2 and Rem.~4.0.4]{Antweiler}.
\end{definition}
For $r:=\sum_j(-1)^j\operatorname{rk}D^j\ne0$ the curvature equation
is equivalent to the two identities
$$
 \mathbb{D}^2-\frac1r\STr(\mathbb{D}^2)\,\mathrm{id}_{D^\bullet}=0,
 \hspace{4mm}\STr(\mathbb{D}^2)=r\alpha .
$$
The first identity expresses projective flatness and the second fixes
the scalar form. Indeed $\STr(\mathbb{D}^2)=\STr(F_\nabla)$ since the
covariant derivatives of the $a_k$ have nonzero internal degree and
the remaining terms are graded commutators. When $r=0$ every scalar
endomorphism has supertrace zero. We then take the curvature modulo
the scalar line as in Def.~\ref{def:pf} and prescribe the scalar
by the ordinary trace divided by $\sum_j\operatorname{rk}D^j$ for $D^\bullet\ne0$.

\subsubsection{Higher representations of the based loop space}\label{sec:loop-representations}
Let $\Omega_x X$ be the space of smooth Moore loops based at $x$ (we always assume a loop has a length $\ell\ge0$ and is constant near its endpoints).
 Write $S:=\operatorname{Sing}_{\mathrm{sm}}(\Omega_x X)$
for the resulting simplicial monoid. Given an edge
$\sigma$, as a path of loops from $\gamma_0$ to $\gamma_1$, we let
$\Gamma_\sigma(t,u)$ be the value of $\sigma(u)$ at rescaled time
$t\in I:=[0,1]$. With the orientation $dt\wedge du$ put
$$
 H_\alpha(\sigma):=-\int_{I_t\times I_u}\Gamma_\sigma^*\alpha,
 \hspace{4mm} c(\sigma):=e^{-H_\alpha(\sigma)} .
$$
On a pair of vertices $H_\alpha$ is zero. Stokes' theorem and
$d_X\alpha=0$ give $c(\sigma_{02})=c(\sigma_{12})c(\sigma_{01})$
on a two-simplex with edges $\sigma_{ij}$. The integral is additive
under concatenation of families of loops, which give rise to the cocycle
identities for the twist in \cite[Defs.~5.1.2 and 5.2.1]{Antweiler}.
The brackets in $\operatorname{Rep}(\Omega_x X)^\infty[e^{-H_\alpha}]$
specify this multiplicative cocycle $c$. For $\alpha=0$ the twist
is identically one.

Write $A:=C_*^c(S)$ for the normalized chains over $\CC$ with shuffle
product followed by concatenation. For $m>0$ the twisted boundary is
$$
 \partial_c\sigma:=\sum_{i=0}^{m-1}(-1)^i\partial_i\sigma
       +(-1)^m c(\sigma|_{[m-1,m]})\partial_m\sigma .
$$
In particular $\partial_c\sigma=\gamma_1-c(\sigma)\gamma_0$ on an edge.
We recall the dg-category of \cite[Defs.~5.1.4, 5.1.6, 5.1.8 and 5.1.13]{Antweiler}.
For bounded finite dimensional graded vector spaces $U,W$ put
$$
 \mathcal{B}:=\bigoplus_{\ell\ge0}(sA)^{\otimes\ell},\hspace{3mm}
 |sa|:=|a|+1,\hspace{3mm}
 C^k(U,W):=\bigoplus_{p+r=k}\Hom_{\CC}(\mathcal{B}_p,\Hom^r(U,W)).
$$
The bar differential $b$ of \cite[(54)]{Antweiler} applies the boundary
to one letter or multiplies two consecutive letters. The coproduct
$\Delta$ cuts a word in all possible positions, including the two ends.
For $f$ of bar degree $p$ and $g$ of total degree $|g|$ set
$$
 \partial f:=(-1)^{p+1}fb,\hspace{4mm}
 (gf)(z):=\sum_{\Delta z}(-1)^{p|g|}g(z_{(1)})f(z_{(2)}).
$$
Here $z_{(1)}$ is the initial subword and $z_{(2)}$ the final
subword. Multiplication by $(-1)^{pr}$ on cochains of bar degree
$p$ and internal degree $r$ identifies this convention with the
convolution convention having differential $(-1)^{|f|+1}fb$
and product sign $(-1)^{|z_{(1)}||f|}$. This change of signs
fixes every cochain of total degree one since $p(1-p)$ is even.

\begin{definition}\label{def:higher-representation}
A \textit{projective higher representation} is a pair $(U,M)$ with $M\in C^1(U,U)$,
$M(se)=\mathrm{id}_U$ for the unit $e$ of $A$, and $\partial M+M^2=0$.
Morphisms to $(W,N)$ form the complex $C^\bullet(U,W)$ with differential
$\dHom f:=\partial f+Nf-(-1)^{|f|}fM$.
\end{definition}
On the so-called 'empty word' and on $s\gamma$ the equation for $M$ gives a
differential $d_U:=M(\varnothing)$ and a chain map $\rho(\gamma):=M(s\gamma)$.
For an edge $\sigma$ and two loops $\gamma,\delta$ the maps
$h_\sigma:=M(s\sigma)$ and $k_{\gamma,\delta}:=M(s\gamma\otimes s\delta)$
have degree $-1$. Since $b(s\sigma)=-s\partial_c\sigma$ and
$b(s\gamma\otimes s\delta)=s(\gamma\delta)$, we obtain
$$
 \begin{aligned}
 d_Uh_\sigma+h_\sigma d_U&=\rho(\gamma_1)-c(\sigma)\rho(\gamma_0),\\
 d_Uk_{\gamma,\delta}+k_{\gamma,\delta}d_U
    &=\rho(\gamma)\rho(\delta)-\rho(\gamma\delta).
 \end{aligned}
$$
Thus on nonzero fibre cohomology the projective class of $\rho(\gamma)$
depends only on $[\gamma]\in\pi_1(X,x)$, and the reverse loop gives
its projective inverse. When $\alpha=0$ this gives an ordinary
representation of $\pi_1(X,x)$ on cohomology. An $m$-simplex $\sigma$
acts by $M(s\sigma)$ of degree $-m$, and the equations for longer words
express compatibility with concatenation up to higher homotopies. This is the based loop description
of transport on the fundamental $\infty$-groupoid. The ordinary
fundamental groupoid loses, for instance, the action of based spheres
in Prop.~\ref{prop:duy-spheres}.

\subsubsection{Passage to a cohesive module}\label{sec:passage-to-cohesive}
For a dg-category $\mathcal{C}$ we write $\Ho(\mathcal{C}):=H^0(\mathcal{C})$.
It has the same objects as $\mathcal{C}$ and
$\Hom_{\Ho(\mathcal{C})}(L,L'):=H^0(\underline{\Hom}^{\bullet}_{\mathcal{C}}(L,L'))$.
Thus a morphism is a closed map of degree zero modulo maps of the form
$\dHom h$ with $|h|=-1$.
By \cite[Thms.~4.5.7 and~5.2.11]{Antweiler} the dg-category
$\mathcal{P}(X)^\infty[\alpha]$ is $A_\infty$-quasi-equivalent to the
dg-category of curved $\infty$-local systems and to that of projective
higher representations. Higher holonomy induces an equivalence
$$
 E_\alpha\colon\Ho\bigl(\mathcal{P}(X)^\infty[\alpha]\bigr)
 \xrightarrow{\ \sim\ }
 \Ho\bigl(\operatorname{Rep}(\Omega_x X)^\infty[e^{-H_\alpha}]\bigr).
$$
The fibre complex of $E_\alpha(\mathbb{D})$ is naturally isomorphic to $(D_x^\bullet,a_0(x))$.
The loop operators are parallel transport for $\nabla$ and the higher
operators are obtained by integrating the holonomy forms over simplices
of loops \cite[Defs.~3.2.4, 5.2.2 and 5.2.7]{Antweiler}.

Projection to type $(0,*)$ gives a dg functor
$\Pi_\alpha\colon\mathcal{P}(X)^\infty[\alpha]\to\CX$ defined by
$$
 \mathbb{D}'':=a_0+\nabla^{0,1}+\sum_{k\ge2}a_k^{0,k},
 \hspace{4mm}\Pi_\alpha f:=f^{0,*}.
$$
Indeed forms of positive holomorphic degree form a differential ideal.
The quotient differential is $\bar\partial$ and
$(\mathbb{D}'')^2=\alpha^{0,2}\mathrm{id}=0$.
Choosing a quasi-inverse to $E_\alpha$ and using \eqref{eqn: BlockEquivalence}
we obtain
$$
 \Phi_\alpha:=B\circ\Ho(\Pi_\alpha)\circ E_\alpha^{-1}
 \colon\Ho\bigl(\operatorname{Rep}(\Omega_x X)^\infty[e^{-H_\alpha}]\bigr)
 \longrightarrow D_{\mathrm{coh}}^b(X).
$$
Explicitly, for each higher representation $L$ choose an object
$(D_L^\bullet,\mathbb{D}_L)$ of $\mathcal{P}(X)^\infty[\alpha]$ and an isomorphism
$u_L\colon E_\alpha(\mathbb{D}_L)\xrightarrow{\sim}L$ in the homotopy
category. Then $\Phi_\alpha(L)$ is represented by the complex of
$\mathscr{O}_X$-modules
$$
 \left(\mathscr{A}_X^{0,\bullet}(D_L^\bullet),\mathbb{D}_L''\right)
$$
of \eqref{eqn:CohesiveESheaf}. For $[f]\colon L\to L'$ full faithfulness
gives a unique class $[g]$ with $E_\alpha([g])=u_{L'}^{-1}[f]u_L$.
Thus $\Phi_\alpha([f])$ is induced by $g^{0,*}$. If $g$ changes by
$\dHom h$, its projection changes by
$\mathbb{D}_{L'}''h^{0,*}+h^{0,*}\mathbb{D}_L''$.

For a second choice $(\widetilde{\mathbb{D}}_L,\widetilde u_L)$
the unique classes lifting $\widetilde u_L^{-1}u_L$ are isomorphisms
and commute with the lifts of every $[f]$. Applying $B\circ\Ho(\Pi_\alpha)$
gives the natural isomorphism between the two functors.
In particular $\Phi_\alpha\circ E_\alpha\simeq B\circ\Ho(\Pi_\alpha)$.
If $L$ is the holonomy of an ordinary connection $\nabla$ with
$F_\nabla=\alpha\,\mathrm{id}$, then $\Phi_\alpha(L)$ is the holomorphic
bundle defined by $\nabla^{0,1}$.

\begin{proposition}\label{prop:duy-antweiler}
Let $(X,\omega)$ be a connected compact K\"ahler manifold of dimension
$n\ge2$ and let $0\ne\mathscr{F}$ satisfy the criterion of Thm.~\ref{thm:derived-duy}.
Put $V:=\bigoplus_j V^j$ as in Thm.~\ref{thm:cohesive-PF} and
$R:=\operatorname{rk}V$. Then $\mathscr{F}$ belongs to the essential image of $\Phi_\alpha$
if and only if
$$
 \Delta_\omega^+(\mathscr{F})=0
 \hspace{4mm}\text{and}\hspace{4mm}
 \left[\frac{i\alpha}{2\pi}\right]=\frac{c_1(V)}{R}
 \quad\text{in }H^2(X,\CC).
$$
\end{proposition}
\begin{proof}
A lift is an object $(D^\bullet,\mathbb{D})$ with
$B(\Pi_\alpha\mathbb{D})\simeq\mathscr{F}$.
In exterior degrees zero, one and two we have
$a_0^2=0$, $\nabla a_0=0$ and
$F_\nabla+[a_0,a_2]=\alpha\,\mathrm{id}$.
Thus the kernels and images of $a_0$ are parallel smooth subbundles and the connection on their cohomology bundles has curvature
$\alpha\,\mathrm{id}$. This follows since the commutator gives zero and we see that the $(0,1)$-part of this induced connection is integrable. The exterior filtration of
$B(\Pi_\alpha\mathbb{D})$ gives the Dolbeault complexes of these bundles
on the first page and by the Dolbeault lemma only column zero remains.
Thus these are the $V^j$ holomorphically and by Chern--Weil theory we have that
$\ch(V)=R\exp([i\alpha/(2\pi)])$. This proves the necessity.

Conversely take the harmonic representative
$\mathbb{E}''=\bar\partial_V+v$ of Lem.~\ref{lem:duyPFharm}.
By \eqref{eq:BG-positive} and \eqref{eq:duyPFharm},
$F_V=\eta_1\,\mathrm{id}$ and $\partial_{\End}v=0$. Hence
$(\nabla_h+v)^2=\eta_1\,\mathrm{id}$, since
$\bar\partial_{\End}v=v^2=0$.
The class identity gives $[\alpha-\eta_1]=0$.
By the $\partial\bar\partial$-lemma write
$\alpha-\eta_1=\bar\partial\partial f$. Then
$\mathbb{D}:=\nabla_h+v+\partial f\,\mathrm{id}$ has the required
curvature and $\Pi_\alpha\mathbb{D}=\mathbb{E}''$.
\end{proof}

For a projectively flat HYM representative of $\mathscr{F}$,
$d=0$ by Thm.~\ref{thm:cohesive-PF}. The part of $\mathbb{A}_h$ of total
degree one is $\mathbb{D}:=\nabla_h+\sum_{q\ge2}v_q$. Its square is
$\eta_1\,\mathrm{id}$ by total degree two in \eqref{eq:PF-full},
since $w_p$ has total degree $2p-1$ for $p\ge2$. Thus
$\Phi_{\eta_1}(E_{\eta_1}(\mathbb{D}))\simeq\mathscr{F}$.
The full $\mathbb{A}_h$ has total degree one precisely when $v_q=0$ for all $q\ge2$.

Suppose now that $\mathscr{F}$ satisfies the hypotheses of
Prop.~\ref{prop:duy-antweiler} and $r\ne0$. Then $\mathscr{F}$ admits
an HYM representative satisfying \eqref{eq:PF-str} if and only if it
belongs to the essential image of $\Phi_\alpha$ for some closed
$(1,1)$-form $\alpha$ and is formal, that is,
$\mathscr{F}\simeq\bigoplus_j\mathscr{H}^j(\mathscr{F})[-j]$ in $D_{\mathrm{coh}}^b(X)$.
Indeed, by Prop.~\ref{prop:duy-antweiler} existence of such a lift
is equivalent to $\Delta_\omega^+(\mathscr{F})=0$, since one may take
$\alpha:=R^{-1}\operatorname{tr}F_V$. The assertion follows from
\eqref{eq:PF-criterion}.

For instance take $r_0=2$, $r_1=1$ and $T\ne0$ in \eqref{eq:duyPFmatrix}
on a K3 surface. Then $r=1$ and $\mathscr{F}_T$ lies in the essential
image of $\Phi_0$, but its nonzero connecting class precludes formality.
For $r_0=r_1=2$ the virtual rank is zero. Again every $\mathscr{F}_T$
lies in the essential image of $\Phi_0$, whereas
Cor.~\ref{cor:duyPFKthree} excludes a projectively flat HYM
representative when $\operatorname{rk}T=1$.

\subsubsection{The action of based spheres}\label{sec:duy-spheres}
By Prop.~\ref{prop:duy-antweiler} every $\mathscr{F}_T$ in
\eqref{eq:duyPFmatrix} lies in the essential image of $\Phi_0$.
To recover the obstruction to projective flatness in
Cor.~\ref{cor:duyPFKthree}, we compute the action of a based sphere
on the fibre cohomology of the lift $\mathbb{D}:=d_X+\beta T$.
\begin{proposition}\label{prop:duy-spheres}
In \eqref{eq:duyPFmatrix} on a K3 surface take $\beta$ to be the
harmonic representative of a nonzero class in $H^2(X,\mathscr{O}_X)$.
For the lift $\mathbb{D}:=d_X+\beta T$ with $d_X$ the trivial connection,
every loop acts by the identity. On the fibre cohomology of this lift a based sphere $\Gamma$ acts in
degree $-1$ from $U^1:=\CC^{r_1}$ to $U^0:=\CC^{r_0}$ by
$$
 \left(\int_{S^2}\Gamma^*\beta\right)T .
$$
For any sphere with nonzero period, $\mathscr{F}_T$ admits a projectively
flat HYM representative precisely when this operator is zero or an
isomorphism.
\end{proposition}
\begin{proof}
Here $d_X\beta=0$ by the K\"ahler identities and $T^2=0$ by degree,
so $\mathbb{D}^2=0$ and $c=1$. The $(0,*)$-part represents $\mathscr{F}_T$
by the Dolbeault realization of its connecting class. A based sphere
written as a square constant near its boundary gives a one-cycle
$\sigma$ of based loops. Its operator is $M(s\sigma)$.
For a one-cycle the equation on the word $s\sigma$ gives
$d_U M(s\sigma)+M(s\sigma)d_U=0$. The same equation on a suspended
two-chain shows that boundaries act by null-homotopic maps.
For a closed morphism of degree zero the equation on $s\sigma$ says
that its empty word component intertwines the operators up to homotopy, therefore we can see that its induced action on cohomologies depends only on the isomorphism class
in the homotopy category.
Now, consider the lift above, for which $d_U=0$ and the vertex operators are given by parallel
transport for $d_X$. Two insertions of $\beta T$ compose to zero.
By \cite[Prop.~4.2.2, (19)]{Antweiler} the single insertion
integrates $\beta(\partial_t\Gamma,\partial_u\Gamma)T$ in $t$.
The signs in \cite[Defs.~3.2.4 and 5.2.2]{Antweiler} are both
$-1$. Integration in $u$ by \cite[(64)]{Antweiler} gives the formula
with the orientation $dt\wedge du$. The de Rham class of $\beta$ is
nonzero by Hodge theory and since $X$ is simply connected, the Hurewicz
isomorphism $\pi_2(X,x)\simeq H_2(X,\ZZ)$ gives a sphere with nonzero
period. Thus, to conclude it suffices to apply Cor.~\ref{cor:duyPFKthree}.
\end{proof}

\subsection{The shifted tangent bundle and the scalar equation}\label{sec:duy-zero-cy}
Let $(X,\omega)$ be a connected compact K\"ahler manifold of dimension $n\ge1$.
The scalar equation \eqref{eq:linear-hym} uses only $\mathbb{F}_h^{0,0}$
and $\mathbb{F}_h^{1,1}$, whereas projective flatness in \eqref{eq:PF-full}
involves the full curvature. To express both conditions on the same
endomorphism complex we adjoin the holomorphic exterior powers to
the Dolbeault complex. Placing $\Omega_X^a$ in degree $-a$ gives
$\mathbb{F}_h$ degree zero and allows us to pair it with degree-zero
endomorphisms by the Serre duality.
Geometrically, we consider the shifted tangent bundle
$$
 p\colon Y:=T_X[-1]\longrightarrow X,\hspace{4mm}
 \mathscr{A}:=\mathscr{O}_Y=\bigoplus_{a=0}^n\Omega_X^a[a],
$$
with the convention, as before, that 
$\Omega_X^a$ is in cohomological degree $-a$. The augmentation gives a section of $p$,
so that $\LL p^*$ is faithful and conservative. The following is the dimension zero
Calabi--Yau property in the sense of Serre duality. We use the
exterior algebra trace. For the volume form on the algebraic loop
space and the Todd class \cite{BZNT}.

\begin{proposition}\label{prop:duy-zero-cy}
The Serre functor of $\Dperf(Y)$ is the identity. For
$\mathscr{F},\mathscr{G}\in D_{\mathrm{coh}}^b(X)$ the pairing on
$$
 \mathbf{R}\mathrm{Hom}_Y(\LL p^*\mathscr{F},\LL p^*\mathscr{G})
 \simeq\bigoplus_{a=0}^n
 \mathbf{R}\mathrm{Hom}_X(\mathscr{F},\mathscr{G}\otimes\Omega_X^a)[a]
$$
pairs the summand of index $a$ with that of index $n-a$ for
$(\mathscr{G},\mathscr{F})$.
\end{proposition}
\begin{proof}
Let $\epsilon\colon\mathscr{A}\to K_X[n]$ be projection to exterior
degree $n$. Multiplication followed by $\epsilon$ gives an isomorphism
of $\mathscr{A}$-modules
$$
 \mathscr{A}\xrightarrow{\ \sim\ }
 \mathbf{R}\mathscr{H}\mathrm{om}_{\mathscr{O}_X}(\mathscr{A},K_X[n])
$$
since $\Omega_X^a\otimes\Omega_X^{n-a}\to K_X$ is a perfect pairing
of holomorphic bundles. Let $M,N$ be perfect $\mathscr{A}$-modules.
Then $\mathscr{H}:=\mathbf{R}\mathscr{H}\mathrm{om}_{\mathscr{A}}(M,N)$ is perfect
over $\mathscr{A}$ and over $\mathscr{O}_X$, since $\mathscr{A}$ is locally a
finite sum of shifts of free $\mathscr{O}_X$-modules. By Serre duality on $X$
and the adjunction for restriction of scalars we obtain
$$
 \begin{aligned}
 \mathbf{R}\mathrm{Hom}_Y(M,N)^\vee
 &\simeq\RRd\Gamma(X,\mathscr{H})^\vee\\
 &\simeq\RRd\Gamma(X,\mathbf{R}\mathscr{H}\mathrm{om}_{\mathscr{O}_X}(\mathscr{H},K_X[n]))\\
 &\simeq\RRd\Gamma(X,\mathbf{R}\mathscr{H}\mathrm{om}_{\mathscr{A}}(\mathscr{H},\mathscr{A}))
 \simeq\mathbf{R}\mathrm{Hom}_Y(N,M).
 \end{aligned}
$$
The last isomorphism follows by dualizing $M^\vee\otimes^{\mathrm{L}}_{\mathscr{A}}N$
over $\mathscr{A}$. For pullbacks the formula follows by adjunction
and the decomposition of $\mathscr{A}$. The trace is the composite of
the trace over $\mathscr{A}$, $\epsilon$ and that of $X$.
\end{proof}

\subsubsection{The curvature and the trace}\label{sec:curvature-trace}
In this subsection, consider the trace map appearing in Prop.~\ref{prop:duy-zero-cy}. We apply it on cochains to
recover \eqref{eq:linear-hym}, and obvserve that, by testing against all degree-zero
cochains, we force the condition $d=0$. On the same
complex the anticommutator of the two differentials detects
projective flatness and by fixing a diagonal splitting of $\EQ$ and a pure graded metric $h$, we put
$$
 C^k:=\bigoplus_{a,b=0}^n A^{a,b}(X,\End^{k+a-b}D^\bullet),
 \hspace{3mm}\delta'':=[\mathbb{E}'',-],\hspace{3mm}
 \delta'_h:=[\mathbb{E}'_h,-].
$$
The two operators have degrees $1$ and $-1$, respectively. In holomorphic
exterior degree $a$ the first complex is the morphism complex from
$\EQ$ to $\EQ\otimes\Omega_X^a$ shifted by $a$. Indeed in local
holomorphic coordinates, moving the holomorphic differentials to the left
gives the sign $(-1)^a$ in the differential. Thus for $B(\EQ)\simeq\mathscr{F}$
this computes the endomorphism complex of $\LL p^*\mathscr{F}$ and if
$$
 \tau(u):=\int_X(\STr u)^{n,n},
$$
we see this is graded cyclic and $\tau(\delta''u)=0$ by the supertrace identity
and by Stokes' theorem. Therefore, for each $k$ the pairing
$(u,v)\mapsto\tau(uv)$ on $C^k\times C^{-k}$ is nondegenerate and we have the following

\begin{proposition}\label{prop:duy-cy-test}
Put $W:=\omega^{n-1}/(n-1)!$, $dV_\omega:=\omega^n/n!$ and
$$
 \mathcal{M}_h:=(iW+c_0dV_\omega)\wedge \mathbb{F}_h
              -\lambda\,dV_\omega\,\mathrm{id}_{D^\bullet}\in C^0 .
$$
Then \eqref{eq:linear-hym} is equivalent to
$\tau(s\mathcal{M}_h)=0$ for every smooth degree-preserving
$h$-self-adjoint endomorphism $s$ of $D^\bullet$.
Allowing every $s\in C^0$ gives \eqref{eq:linear-hym} together with
$d=0$. Both tests give the same existence criterion on
$D_{\mathrm{coh}}^b(X)$. Moreover, \eqref{eq:PF-full} is equivalent
to $\delta''\delta'_h+\delta'_h\delta''=0$ on $C^\bullet$.
\end{proposition}
\begin{proof}
By \eqref{eq:supercurvature-table} and the identity
$W\wedge \mathbb{F}_h^{1,1}=(\Lambda_\omega \mathbb{F}_h^{1,1})dV_\omega$ we have
$$
 \mathcal{M}_h^{n,n}=R_h\,dV_\omega,\hspace{3mm}
 R_h:=i\Lambda_\omega F_{\nabla_h}^{1,1}+c_0\Delta_h-\lambda\,\mathrm{id}.
$$
Each $R_j:=R_h|_{D^j}$ is self-adjoint. Taking $s|_{D^j}:=(-1)^jR_j$
gives $\tau(s\mathcal{M}_h)=\sum_j\int_X|R_j|^2dV_\omega$.
This proves the first assertion. For arbitrary $s\in C^0$ the
vanishing is equivalent to $\mathcal{M}_h=0$ by nondegeneracy.
Its component of type $(n-1,n-1)$ is $iW\Delta_h$. Since $W$ is
nowhere zero and $\langle\Delta_h u,u\rangle=|du|^2+|d^{\dagger_h}u|^2$,
we obtain $d=0$. Conversely, if $d=0$, every component of $\mathbb{F}_h$ has
both indices positive by \eqref{eq:all-supercurvature}, whence
$\mathcal{M}_h=R_h\,dV_\omega$. Prop.~\ref{prop:hym-existence}
and Thm.~\ref{thm:derived-duy} give the assertion on existence.

Finally the graded Jacobi identity gives
$\delta''\delta'_h+\delta'_h\delta''=[\mathbb{F}_h,-]$.
If this vanishes, the projections to the graded terms first give
$\mathbb{F}_h^{a,b}=0$ for $a\ne b$. Commuting the remaining coefficients
with local matrix units, extended by cutoff functions, makes them
scalar with the same scalar on every degree. The converse follows
since scalar forms of type $(a,a)$ are central.
\end{proof}

The tests in Prop.~\ref{prop:duy-cy-test} are made on cochains.
In fact $\delta''\mathbb{F}_h=0$ and $\mathbb{F}_{h'}-\mathbb{F}_h=\delta''(\mathbb{E}'_{h'}-\mathbb{E}'_h)$
by \eqref{eq:all-supercurvature}. Thus testing against cocycles alone
would give a condition independent of the metric.

\subsubsection{The cohomology bundles on $X$}\label{sec:cohomology-bundles-X}
Adjoining the holomorphic exterior powers replaces $\mathscr{F}$
on $X$ by $\RRd p_*\LL p^*\mathscr{F}$. We apply
Thm.~\ref{thm:derived-duy} to determine when the resulting cohomology
bundles are again slope-polystable with the same slope.
\begin{corollary}\label{cor:duy-cy-push}
For $0\ne\mathscr{F}\in D_{\mathrm{coh}}^b(X)$ the object
$\RRd p_*\LL p^*\mathscr{F}$ admits an HYM representative with constant
$\lambda$ if and only if $\mathscr{F}$ does and $\Omega_X^1$ admits a
Hermitian--Einstein metric with constant zero.
\end{corollary}
\begin{proof}
Write $\mathscr{V}^j:=\mathscr{H}^j(\mathscr{F})$. Since the exterior
powers are locally free with zero differential,
$$
 \mathscr{H}^k(\RRd p_*\LL p^*\mathscr{F})=
 \bigoplus_{a=0}^n\mathscr{V}^{k+a}\otimes\Omega_X^a .
$$
Suppose that every nonzero cohomology sheaf on the left admits a
Hermitian--Einstein metric of constant $\lambda$. Each summand is
holomorphic and locally free as the image of a holomorphic idempotent.
Such an idempotent is parallel by the Bochner identity on the
endomorphism bundle, whose contracted curvature is zero. The induced
metric on its image therefore has constant $\lambda$. Taking $a=0,1$
gives this assertion for $\mathscr{V}^j$ and $\mathscr{V}^j\otimes\Omega_X^1$.
Choose $j$ with $\mathscr{V}^j\ne0$. Then
$(\mathscr{V}^j)^\vee\otimes\mathscr{V}^j\otimes\Omega_X^1$ has constant
zero. The identity and normalized trace on $\End\mathscr{V}^j$ exhibit
$\Omega_X^1$ as a holomorphic direct summand, so the same argument
applies. Conversely the exterior powers of a metric of constant zero
have constant zero. Taking tensor products and orthogonal sums gives
the required metrics. Both implications now follow from
Thm.~\ref{thm:derived-duy}.
\end{proof}

\subsubsection{A contraction involving the higher components}\label{sec:duy-other-contraction}
The trace test in Prop.~\ref{prop:duy-cy-test} leaves the
existence criterion of Thm.~\ref{thm:derived-duy} unchanged.
We now contract the higher diagonal components $\mathbb{F}_h^{q,q}$ as well.
For positive coefficients and the Einstein constant prescribed by
the common slope, existence on a representative of the form below
requires, in addition to the criterion of Thm.~\ref{thm:derived-duy},
precisely that $\mathscr{F}$ be formal.
Suppose that $\mathscr{V}^j:=\mathscr{H}^j(\mathscr{F})$ is locally free
for every $j$. Consider the representatives of Prop.~\ref{prop:hym-existence}
with $d=0$, $D^j=V^j$ and $\mathbb{E}''_1=\bar\partial_V$. Here we use
only the construction by truncation, which requires local freeness.
For $c_q>0$, $2\le q\le n$,
consider the equation
\begin{equation}\label{eq:duy-other-contraction}
 i\Lambda_\omega \mathbb{F}_h^{1,1}+
 \sum_{q=2}^n\frac{c_q}{q!}(i\Lambda_\omega)^q \mathbb{F}_h^{q,q}
      =\lambda\,\mathrm{id}_{V}.
\end{equation}
On a bundle this is again the Hermitian--Einstein equation.

\begin{proposition}\label{prop:duy-other-contraction}
Suppose that the nonzero $\mathscr{V}^j$ have slope
$\lambda\operatorname{Vol}_\omega(X)/(2\pi)$. Then
\eqref{eq:duy-other-contraction} admits a solution with this $\lambda$
if and only if all the nonzero $\mathscr{V}^j$ are slope-polystable and
$\mathscr{F}\simeq\bigoplus_j\mathscr{V}^j[-j]$ in $D_{\mathrm{coh}}^b(X)$.
If $\sum_j(-1)^j\operatorname{rk}\mathscr{V}^j\ne0$, the common slope
determines $\lambda$ for every solution.
\end{proposition}
\begin{proof}
Use a local unitary basis of $(1,0)$-forms with $\omega=i\sum_a\theta^a\wedge\bar\theta^a$.
For increasing multi-indices $I,J$ of length $q$, contraction gives
$$
 \frac{(i\Lambda_\omega)^q}{q!}(\theta^I\wedge\bar\theta^J)
 =(-1)^{q(q-1)/2}\delta_{IJ}.
$$
Pairing the differentials requires $q(q-1)/2$ interchanges. By \eqref{eq:PF-diag-coeff}, for $q\ge2$,
$$
 \frac{(i\Lambda_\omega)^q}{q!}\mathbb{F}_h^{q,q}
 =\sum_{|I|=q}\bigl(T_{q,I}T_{q,I}^{\dagger_h}
                   +(-1)^qT_{q,I}^{\dagger_h}T_{q,I}\bigr).
$$
Each summand has zero supertrace since $T_{q,I}$ has degree $1-q$.
The integrated supertrace of \eqref{eq:duy-other-contraction} therefore
gives the assertion on $\lambda$ by Chern--Weil theory.

For the prescribed value of $\lambda$ the integral of the ordinary trace
of $i\Lambda_\omega \mathbb{F}_h^{1,1}-\lambda\,\mathrm{id}$ vanishes separately
in each degree. Taking the ordinary trace and integrating leaves
$2\sum_{q\ \mathrm{even},\,q\ge2}c_q\int_X |v_q|^2dV_\omega=0$.
Thus all even components with $q\ge2$ vanish. Let $N|_{V^j}:=j\,\mathrm{id}$ be the number operator as before (cf. \cite{BShW2023}).

For odd $q\ge3$ and $T:=T_{q,I}$ we have
$$
 \operatorname{tr}(N[T,T^{\dagger_h}])
 =\operatorname{tr}([N,T]T^{\dagger_h})=(1-q)|T|^2 .
$$
Integrating the trace against $N$ gives
$\sum_{q\ \mathrm{odd},\,q\ge3}(1-q)c_q\int_X |v_q|^2dV_\omega=0$.
Thus $\mathbb{E}''=\bar\partial_V$ preserves each graded term and their
Dolbeault resolutions give the corresponding splitting of $\mathscr{F}$.
Thm.~\ref{thm:duy-classical} can then be applied termwise. Conversely, it suffices to take the
orthogonal sum of the Hermitian--Einstein metrics on the shifted bundles.
\end{proof}

The following test on trivial bundles determines the coefficients.

\begin{corollary}\label{cor:duy-unique-contraction}
Fix $n\ge2$ and allow arbitrary real $c_2,\ldots,c_n$ in
\eqref{eq:duy-other-contraction}. On a complex torus of dimension $n$
every object with trivial cohomology bundles admits a solution on
a representative as above for some $\lambda$ if and only if
$c_2=\cdots=c_n=0$.
\end{corollary}
\begin{proof}
For $2\le q\le n$ take $0\ne\beta\in H^q(X,\mathscr{O}_X)$, represented by a
constant form, and form the triangle
$$
 \mathscr{O}_X^{\oplus2}\longrightarrow\mathscr{F}\longrightarrow
 \mathscr{O}_X[1-q]\xrightarrow{\,(\beta,0)\,}\mathscr{O}_X^{\oplus2}[1].
$$
The cohomology in degrees $0,q-1$ allows only $v_q$ as a higher component.
The integrated supertrace gives $\lambda=0$ since $2+(-1)^{q-1}\ne0$.
If $c_q\ne0$, the ordinary trace for $q$ even and the trace against
$N$ for $q$ odd give $v_q=0$ as in the proof of
Prop.~\ref{prop:duy-other-contraction}, irrespective of the sign
of $c_q$. This contradicts the nonzero connecting class of the
truncation triangle. The converse follows from Prop.~\ref{prop:hym-existence}.
\end{proof}

For $q=2$ the same example works on a K3 surface by
\eqref{eq:duyPFmatrix}, taking $r_0=2$, $r_1=1$ and $T\ne0$.

Conversely, one has the following.
\begin{example}
 Suppose that $c_3>0$ and $X:=\PP^3$ with  Fubini--Study metric. Set
$V^0:=\mathscr{O}_X$, $V^2:=K_X^{-1}$ with their induced metrics and all other
terms zero. Write $\kappa:=i\Lambda_\omega F_{K_X^{-1}}>0$.
Let $\beta\in A^{0,3}(X,K_X)$ be the parallel form of unit norm
obtained by normalizing the volume form under
$\Lambda^{0,3}T^*X\otimes K_X\simeq\Lambda^{3,3}T^*X$.
Its class is nonzero by integration. Take
$\mathbb{E}'':=\bar\partial_V+t\beta$, with $t\beta$ mapping $V^2$ to
$V^0$. Its square vanishes by type and degree. The two blocks on the left of
\eqref{eq:duy-other-contraction} are $c_3|t|^2$ and $\kappa-c_3|t|^2$ and if we take $|t|^2=\kappa/(2c_3)$, we obtain a nontrivial solution with $\lambda=\kappa/2$.
However, since the cohomology bundles have different slopes, the main
Thm.~\ref{thm:derived-duy} excludes any solution of \eqref{eq:linear-hym} in this situation.
\end{example}
\section{The mass-Hom bound and the BPS inequality}\label{sec:cohesive-bps}

We return to the \hyperref[setup:main]{Main~Setup}. On a projective
K3 surface the object $\mathscr{F}_T$ of \eqref{eq:duyPFmatrix}
with $T$ an isomorphism has zero central charge and strictly
positive Harder--Narasimhan mass. It nevertheless admits a
projectively flat HYM representative and this fact serves to show that, even in this case, the
central charge alone need not completely determine the mass.

In the recent categorical K\"ahler structure of \cite[\S4.1, p.~39, (6) and footnote~12]{HKKP},
the so-called \textit{BPS inequality} follows from the expression of the central charge
in terms of the mass measure of a metrized object. Harmonicity then
requires this measure to be supported at a single real phase.
We first consider the measure defined by the Harder--Narasimhan
filtration for the stability condition of
Prop.~\ref{prop:TransportedStab}. The example of quiver
representations in \S\ref{sec:phase-metrized} explains the role of
the phase and on a smooth projective curve with the usual stability
condition $Z:=-\deg+i\operatorname{rk}$, the common slope in
Thm.~\ref{thm:derived-duy} gives a common phase $\varphi$ for the
nonzero cohomology bundles,
whereas the factors $\mathscr{H}^j(\mathscr{F})[-j]$ have phases
$\varphi-j$.

In \S\ref{sec:trace} we take the trace norm before integration in
the curvature formula for the central charge. Both the mass and the
trace norm satisfy the BPS inequality
(Props.~\ref{prop:cohesive-bps} and~\ref{prop:no-trace-mass-hom}).
On an abelian surface no constant multiple of this trace norm
bounds the mass, even among projectively flat representatives.

\begin{proposition}\label{prop:cohesive-bps}
Let $\sC:=(\ZC,\PC)$ be a transported stability condition and let
$\GQ_1,\ldots,\GQ_s$ be the Harder--Narasimhan factors of a nonzero
object $\EQ$, of phases $\phi_1>\cdots>\phi_s$. Put
$$
 \mu^{\mathrm{HN}}_{\EQ}
   :=\sum_{j=1}^s|\ZC(\GQ_j)|\,\delta_{\phi_j}.
$$
Then
\begin{equation}\label{eq:BPS-HN}
 \ZC(\EQ)=\int_{\RR}e^{\pi i\phi}\,d\mu^{\mathrm{HN}}_{\EQ}(\phi),
 \hspace{3mm}\text{ and }\hspace{2mm}
 |\ZC(\EQ)|\le\mu^{\mathrm{HN}}_{\EQ}(\RR)=m_{\sC}(\EQ).
\end{equation}
Equality holds if and only if the phases are congruent modulo
$2\ZZ$. In particular, in the heart $\mathcal{A}_{\CX}$ equality
holds if and only if $\EQ$ is semistable.
\end{proposition}
\begin{proof}
By additivity in the Harder--Narasimhan triangles,
$\ZC(\EQ)=\sum_j a_j e^{\pi i\phi_j}$, where $a_j:=|\ZC(\GQ_j)|>0$.
Expanding the square gives
$$
 m_{\sC}(\EQ)^2-|\ZC(\EQ)|^2
   =4\sum_{i<j}a_i a_j\sin^2\!\left(\frac{\pi(\phi_i-\phi_j)}2\right).
$$
This proves the assertion, since the phases in the heart lie in
$(0,1]$.
\end{proof}

For instance, if $\GQ$ is nonzero and semistable, then
$\GQ\oplus\GQ[2]$ attains equality with two distinct phases.
Harmonicity in \cite[\S4.1, (7)]{HKKP} requires a mass measure
supported at a single real phase. Moreover, $\mu^{\mathrm{HN}}_{\EQ}$
is independent of the choice of a Hermitian metric on $\EQ$.

\subsection{The phase of a metrized complex}\label{sec:phase-metrized}
For the heart and central charge below, we show that the nonzero
objects of $D^b\operatorname{Rep}(Q,\mathbb{C})$ admitting a harmonic
metric of a single real phase in the sense of \cite[\S4.1]{HKKP}
are precisely the shifts of polystable representations. We then determine the phases of the shifted cohomology
bundles of an HYM representative on a curve.

For a finite quiver $Q$ take $z_i\in\mathbb{C}$ with
$\operatorname{Im}z_i>0$ and the stability condition with heart
$\operatorname{Rep}(Q,\mathbb{C})$ and charge
$Z(E):=\sum_i z_i\dim E_i$.
For $0\ne E$ in the heart set
$\varphi:=\arg Z(E)/\pi$ and
$\theta_i:=\operatorname{Re}z_i-\cot(\pi\varphi)\operatorname{Im}z_i$.
Then $\theta(E)=0$, and
$$
 \theta(A):=\sum_i\theta_i\dim A_i
 =\frac{|Z(A)|}{\sin(\pi\varphi)}
     \sin\big(\pi(\varphi-\varphi(A))\big)
$$
for every nonzero subrepresentation $A$. Thus stability means
$\theta(A)>0$ for each nonzero proper subrepresentation, with
$\theta(A)\geq0$ for semistability. Polystability means a direct sum
of stable representations of phase $\varphi$.
By King's theorem in \cite[(5.3) and Thm.~5.1]{HKKP}
this last condition is equivalent to the existence of Hermitian metrics
on the vertex spaces such that
$$
 \sum_{a\in Q_1}[\rho(a),\rho(a)^{\dagger_h}]
         =\sum_{i\in Q_0}\theta_i\rho(e_i).
$$

For an object of $D^b\operatorname{Rep}(Q,\mathbb{C})$
the metrization in \cite[Rem.~5.15]{HKKP} allows any metrized
complex representing the object. Let $\Omega$ be the endomorphism
of \cite[\S5.4]{HKKP} and put $T_j:=(-1)^j\Omega|_{E^j}$.
Using the positivity condition of \textit{loc.cit.}, we will see that the normality assertion in \cite[Lem.~5.16]{HKKP} fails in general.
Indeed, take the quiver $0\to1$, $z_0:=z_1:=i$ and the complex
$$
 (\CC^2\xrightarrow{A}\CC)
 \xrightarrow{\ (D,0)\ }(\CC\longrightarrow0),
 \hspace{3mm} A:=\begin{pmatrix}1&1\end{pmatrix},\hspace{3mm}
 D:=\begin{pmatrix}1&0\end{pmatrix},
$$
in degrees zero and one, with the standard metrics.
On $V:=E_0^0$ put $B:=D^\dagger D=\operatorname{diag}(1,0)$ and
$C:=A^\dagger A$. In the formula for $-iF$ in \cite[\S5.4, p.~58]{HKKP}
the two arrow terms map $E_0^1$ to $E_1^0$ and conversely.
Thus on $V$ only $-e_0\otimes B+f_0\otimes(C+i\,\mathrm{id}_V)$
contributes. Since $f_0^2=0$, the coefficient of $f_0$ in the
exponential consists of the terms with one insertion of
$C+i\,\mathrm{id}_V$. Writing $p:=e^{-1}$ we obtain
$$
 \Omega_V:=\Omega|_V
 =\int_0^1 e^{-(1-u)B}(C+i\,\mathrm{id}_V)e^{-uB}\,du
 =\begin{pmatrix}(1+i)p&1-p\\1-p&1+i\end{pmatrix}.
$$
In particular
$$
 [\Omega_V,\Omega_V^\dagger]
 =2i(1-p)^2\begin{pmatrix}0&-1\\1&0\end{pmatrix}\ne0.
$$
Upon computing the imaginary part, we see that
$$
 \frac{T_j-T_j^\dagger}{2i}
  =\bigoplus_{i\in Q_0}(\operatorname{Im}z_i)
       \exp\!\left(-\left.(d_i d_i^\dagger+d_i^\dagger d_i)\right|_{E_i^j}\right)>0,
$$
where $d_i$ is the differential at the vertex $i$.
In particular $T_j$ is invertible on each nonzero term and we may write $T_j=U_jP_j$ for the polar decomposition, with
$P_j:=(T_j^\dagger T_j)^{1/2}$. Let $\pi_{j,\theta}$ be the orthogonal
spectral projection of $U_j$ for $e^{i\theta}$, $0\le\theta<2\pi$.
For $0\ne u\in\operatorname{im}\pi_{j,\theta}$ we have
$$
 0<\operatorname{Im}(u^\dagger T_j u)
       =\sin\theta\,u^\dagger P_j u .
$$
Thus $0<\theta<\pi$. Using the branch in \cite[(5.15)]{HKKP}, set
$\Phi_j:=\sum_\theta(\theta-\pi j)\pi_{j,\theta}$. Then
$\Omega|_{E^j}e^{-i\Phi_j}=U_jP_jU_j^\dagger>0$.
Conversely, if $Q_j:=\Omega|_{E^j}e^{-i\Phi_j}>0$ with $\Phi_j$
self-adjoint, then $Q_j^2=T_jT_j^\dagger$. Uniqueness of the positive
square root forces $e^{i\Phi_j}=(-1)^jU_j$, and the branch fixes $\Phi_j$.
Taking the trace against a function of $\Phi_j/\pi$ gives the mass measure
$$
 \sum_j\sum_\theta\operatorname{tr}(\pi_{j,\theta}P_j)
          \,\delta_{\theta/\pi-j}.
$$
Every nonzero term contributes positive mass in $(-j,1-j)$ and these intervales are disjoint. Hence a harmonic metric of a single
real phase must be represented in one degree.
In degree $j$ the differential vanishes and moreover, if the phase is $\varphi-j$,
then $U_j=e^{i\pi\varphi}\mathrm{id}$ and
$\operatorname{Re}T_j=\cot(\pi\varphi)\operatorname{Im}T_j$.
\begin{remark}
By \cite[(5.2) and (5.3)]{HKKP} this is  King's equation
for the metrics at the vertices and, conversely, placing a polystable representation of phase $\varphi$
in degree $j$ gives a harmonic metric of phase $\varphi-j$.
Thus the nonzero objects admitting such a metric are exactly the
shifts of polystable representations for this heart and charge.
\end{remark}

In \eqref{eq:linear-hym} the Einstein constant is common to the nonzero
cohomology bundles. For instance, let $X$ be a smooth projective
curve with the stability condition of \cite[Ex.~5.4]{Bridgeland2007},
$Z:=-\deg+i\operatorname{rk}$. If $\mathscr{F}\ne0$ satisfies
Thm.~\ref{thm:derived-duy}, its nonzero cohomology bundles are polystable of the same
phase $\varphi\in(0,1)$. The factors $\mathscr{H}^j(\mathscr{F})[-j]$
in \eqref{eq:hym-truncation} are therefore polystable of phases $\varphi-j$.
These phases decrease strictly with $j$, so \eqref{eq:hym-truncation}, omitting zero
factors, is the Harder--Narasimhan filtration. In particular, among
these objects, semistability, polystability and concentration of
cohomology in one degree are equivalent. In arbitrary dimension
$\mathscr{O}_X\oplus\mathscr{O}_X[1]$ already has a flat representative
and zero central charge. Thus a common Einstein constant in \eqref{eq:linear-hym}
does not impose a single real phase. The general categorical
Donaldson--Uhlenbeck--Yau principle of \cite[\S4.1, (7)]{HKKP}
requires that polystability imply the existence of a harmonic metric
of that phase and that existence imply semistability of that phase.

The mass-Hom bound gives a second inequality. Under the hypotheses of
Cor.~\ref{cor:component}, for a fixed $\AQ$ we have
\begin{equation}\label{eq:two-mass-bounds}
 \max\left\{|\ZC(\EQ)|,\,
 \frac{1}{C_{\AQ,\sC}}\sum_j
      \dim_{\CC} H^j\underline{\mathrm{Hom}}^{\bullet}_{\CX}(\AQ,\EQ)\right\}
        \le m_{\sC}(\EQ).
\end{equation}
The first estimate uses only the stability condition. One cannot in
general replace the right hand side by $|\ZC(\EQ)|$. Indeed, for
$\AQ:=\GQ$ and $\EQ:=\GQ\oplus\GQ[1]$ the charge vanishes, whereas
the inclusion of the first summand is nonzero.

Suppose that a metrized representative carries a positive finite
measure $\mu_{\EQ,h}$ of bounded support satisfying
$$
 \ZC(\EQ)=\int_{\RR}e^{\pi i\phi}\,d\mu_{\EQ,h}(\phi),\hspace{3mm}\text{ and }\hspace{2mm}
 m(\EQ,h):=\mu_{\EQ,h}(\RR).
$$
Then the BPS inequality $|\ZC(\EQ)|\le m(\EQ,h)$ follows immediately.
An estimate $m_{\sC}(\EQ)\le K\,m(\EQ,h)$, uniform in the object
and metric, would transfer the mass-Hom estimate to this mass.
For semistable targets one can take $K=1$. More generally, if all
Harder--Narasimhan phases lie in an interval of length $w<1$ with
midpoint $\psi$, then
$$
 \cos(\pi w/2)\,m_{\sC}(\EQ)
 \le\operatorname{Re}\!\left(e^{-\pi i\psi}\ZC(\EQ)\right)
 \le|\ZC(\EQ)|\le m(\EQ,h).
$$
This is the sector estimate of \cite[(2.3)]{HKKP}.

Such an estimate holds in the setting of
\cite[Thm.~8.20 and p.~96]{HKKP}, and in their notation a metric
on an object $X$ of the quotient is a lift $\widetilde X$, with corresponding
mass given by $m_\sigma(F\widetilde X)$. The decreasing sequence of masses thus terminates at a lift $\widetilde X_\infty$ for which
the Harder--Narasimhan filtration of $F\widetilde X_\infty$ lifts to
one of $X$. Corresponding factors have the same central charge, so
$$
 m_{\sigma'}(X)=m_\sigma(F\widetilde X_\infty)
                    \le m_\sigma(F\widetilde X).
$$
For cohesive modules the equivalence $B$ identifies the two
Harder--Narasimhan filtrations. It does not supply such a construction
for a Hermitian metric $h$ on $D^\bullet$.

\subsection{A trace norm for the cohesive central charge}\label{sec:trace}
In the \hyperref[setup:main]{Main~Setup}, fix the embedding used in
\eqref{eqn:Gamma} and smooth closed coefficient forms for $H_X$ and $\td_{\BC}(N_X)^{-1}$. We use the shortened notation for simplicity:
$$
 U:=e^{-(b+ia)H_X}\td(N_X)^{-1},\hspace{3mm}
 dV:=\frac{\omega^n}{n!},\hspace{3mm}\text{ and }\hspace{2mm}
 \epsilon|_{D^j}:=(-1)^j\,\mathrm{id}_{D^j}.
$$
\begin{definition}\label{def:trace-density}
Motivated by
\cite[Ex.~4.1 and (5.15)]{HKKP}, for a pure graded metric define
the endomorphism $\Omega_h$ on $D^\bullet$ by
\begin{equation}\label{eq:PF-density}
 \Omega_h\,dV
 :=-\left[U\wedge\epsilon
       \sum_{p=0}^n(2\pi i)^{-p}(e^{-\mathbb{F}_h})^{p,p}\right]^{n,n}.
\end{equation}
\end{definition}
This is a construction on a chosen metrized representative.
We emphasize that the trace in the following expression is just the ordinary trace as the grading
involution in \eqref{eq:PF-density} already accounts for the
supertrace. By \eqref{eqn:Gamma} and the pointwise trace inequality,
\begin{equation}\label{eq:PF-trace-BPS}
 \begin{aligned}
 M_{\mathrm{tr}}(\EQ,h)&:=\int_X\operatorname{tr}|\Omega_h|\,dV,
 \hspace{3mm} |\Omega_h|:=(\Omega_h^{\dagger_h}\Omega_h)^{1/2},\\
 |\ZLi(\EQ)|&=\left|\int_X\operatorname{tr}\Omega_h\,dV\right|
 \le M_{\mathrm{tr}}(\EQ,h).
 \end{aligned}
\end{equation}
On a point the prefactor $-1$ in \eqref{eq:PF-density} is the charge
of the one-dimensional space. Replacing it by $z\ne0$ and using
$\mathbb{F}_h=\Delta_h$ gives
$M_{\mathrm{tr}}=|z|\operatorname{tr}(e^{-\Delta_h})$, as in
\cite[Ex.~4.1]{HKKP}. For a cohomology line together with a
contractible pair $\CC\xrightarrow{\,t\,}\CC$, $t\ne0$, in orthonormal
bases, the mass is $|z|(1+2e^{-|t|^2})$, whereas the
Harder--Narasimhan mass is $|z|$.

For a projectively flat representative of nonzero virtual rank, put
$$
 z_h\,dV:=-\left[U\wedge e^{i\eta_1/(2\pi)}\right]^{n,n}.
$$
Since $\Omega_h=z_h\epsilon$, we have
$$
 |\ZLi(\EQ)|=|r|\left|\int_X z_h\,dV\right|
 \le |r|\int_X|z_h|\,dV
 \le R_D\int_X|z_h|\,dV=M_{\mathrm{tr}}(\EQ,h).
$$
If $z_h$ is not identically zero, equality throughout holds precisely
when the nonzero $D^j$ occur in degrees of one parity and the nonzero
values of $z_h$ lie on a single ray.

\begin{proposition}\label{prop:no-trace-mass-hom}
The inequality \eqref{eq:PF-trace-BPS} holds for every representative
with a pure graded metric. On a polarized abelian surface there is no constant
$C_{\AQ}>0$ for $\AQ:=B^{-1}\mathscr{O}_X$ such that
$$
 \dim_{\CC}\Hom_{\HC}(\AQ,\EQ)\le C_{\AQ}M_{\mathrm{tr}}(\EQ,h)
$$
for all metrized cohesive modules. 
\end{proposition}
It is worth point out that this failure already occurs among
projectively flat superconnections in the sense of \eqref{eq:PF-full}.
\begin{proof}
Let $L$ be the very ample line bundle of the embedding and take the
translation-invariant K\"ahler form $\omega\in c_1(L)$ and a metric on
$L$ with curvature $-2\pi i\omega$ (which exists by the
$\partial\bar\partial$-lemma). Normalizing an invariant $(0,2)$-form
$\beta$ by $\bar\beta\wedge\beta=\omega^2/2=dV$, we consider for each $k\ge1$
 two copies of $L^k$ in degrees zero and one, with the same metric. Let $T$ be the identity from the second copy to the first which acts trivially on the first copy and put
$$
 \mathbb{E}''_k:=\bar\partial_{L^k\oplus L^k}+2\pi k\,\beta T.
$$
Since $\bar\partial\beta=0$ and $T^2=0$, this defines a cohesive
module $\EQ_k$. The calculation of \eqref{eq:PF-abelian} gives supercurvature
$$
 \mathbb{F}_{h_k}=\left(-2\pi i k\omega-(2\pi k)^2dV\right)\mathrm{id}.
$$
The term of bidegree $(2,2)$ in $e^{-\mathbb{F}_{h_k}}$ is zero, since
$$
 \tfrac12(2\pi i k\omega)^2+(2\pi k)^2dV=0.
$$
It follows that
$$
 \sum_{p=0}^2(2\pi i)^{-p}(e^{-\mathbb{F}_{h_k}})^{p,p}
       =(1+k\omega)\,\mathrm{id},\hspace{3mm}\text{ and }\hspace{2mm}
 \Omega_{h_k}\,dV=-\epsilon\bigl(U^{2,2}+k\omega\wedge U^{1,1}\bigr).
$$
With $a,b$ and the coefficient forms fixed, this gives
$M_{\mathrm{tr}}(\EQ_k,h_k)=O(k)$. On the other hand, the triangle
$$
 L^k\longrightarrow B(\EQ_k)\longrightarrow L^k[-1]
       \xrightarrow{\ 2\pi k[\beta]\ }L^k[1]
$$
gives
$$
 \begin{aligned}
 \dim_{\CC}\Hom_{\HC}(\AQ,\EQ_k)
 &=\dim_{\CC}H^0(X,L^k)
 =\chi(X,L^k)
 = k^2\int_X dV .
 \end{aligned}
$$
Indeed, the two adjacent negative Ext groups vanish, and the last
two equalities follow from Kodaira vanishing and Riemann--Roch on an
abelian surface, which therefore contradicts the proposed estimate and hence proves the result.
\end{proof}
Considering the specific trace norm \eqref{eq:PF-trace-BPS}, notice that a uniform domination of Harder--Narasimhan mass by
this trace norm is impossible. This is due to the fact that if one chooses instead a metrized
representative $(\GQ_j,h_j)$ for each Harder--Narasimhan factor,
then for Li's stability condition one always has
$$
 |\ZLi(\EQ)|\le m_{\sC^{a,b}}(\EQ)
      \le\sum_j M_{\mathrm{tr}}(\GQ_j,h_j).
$$
Consequently the mass-Hom bound holds with this last sum and the estimate uses the
additional metrics on the factors.\footnote{We remark that this does not immediately give a mass measure
for an arbitrary cohesive metric satisfying all the properties of
\cite[\S4.1]{HKKP}, but we remark that it would be interesting to see if the axioms of a full categorical K\"ahler structure in this context would hold.} 

\section{Gieseker stability for cohesive modules}\label{sec:gieseker}
We keep the \hyperref[setup:main]{Main~Setup} and fix a closed embedding
$\iota\colon Y\hookrightarrow\PP^N$ with $n:=\dim Y\ge1$.
For a fixed numerical class and $\pi-\pi/N<\theta<\pi$, in
Cor.~\ref{cor:duyg-ray} we apply Xu's theorem
\cite[Thm.~1.1]{Xu2026} to characterize Gieseker \textup{(semi)}stability
in the transported coherent heart by Bridgeland \textup{(semi)}stability
in the varying hearts for all sufficiently large radii along the ray
of angle $\theta$.

Put $H:=H_X=c_1(\iota^*_{\mathrm{an}}\OO(1))$ and
$N_X:=(N_{Y/\PP^N})^{\mathrm{an}}$. We use $\ch_q$ and $\td_q$ for the
$(q,q)$ components of the Bott--Chern classes. 

\subsection{Recovering the Hilbert polynomial}\label{sec:hilbert-inverse}
For any cohesive module $\EQ$ set
\begin{equation}
    \label{eqn: APolynomial}
 A_s(\EQ):=\sum_{q=0}^{n-s}\int_X H^s\ch_q(\EQ)\td_{n-s-q}(TX),
\end{equation}
In particular, $A_n=rH^n$ and
$A_{n-1}=H^{n-1}(c_1(\EQ)-rK_X/2)$,
where $r:=\operatorname{rk}(\alpha\EQ)$ is the virtual rank and
$K_X:=c_1(\omega_X)$. By \eqref{eq:Hilbert}, one may compute a Hilbert polynomial via
\begin{equation}\label{eq:duyg-poly}
 \begin{aligned}
 P_{\EQ}(m)&=\chi_{\CX}(\alpha^{-1}\mathscr{O}_Y(-m),\EQ)
 \\
 &
 =\sum_j(-1)^j\chi\bigl(Y,\mathscr{H}^j(\alpha\EQ)(m)\bigr)\\
 &=\int_X e^{mH}\ch_{\BC}(\EQ)\td_{\BC}(TX)
 \\
 & =\sum_{s=0}^n A_s(\EQ)\frac{m^s}{s!}.
 \end{aligned}
\end{equation}
The coefficients are additive on triangles and invariant under weak
equivalences by \cite[Thms.~8.11--8.12]{BShW2023} and Riemann--Roch.
It is possible to invert the numerical expression of the $\Gamma$-type classes \eqref{eq:coefficients} for the cohesive central charge of Thm.~\ref{thm:main-charge}.

\begin{proposition}\label{prop:duyg-inverse}
For a single fixed $b\in\RR$ write $\Gamma_k(\EQ):=\Gamma^N_{k,H,b}(\EQ)$
and put
$$
 C_j(u):=[t^j]\ e^{ut}\left(\frac{t}{1-e^{-t}}\right)^{N+1}.
$$
Then
\begin{equation}\label{eq:duyg-inverse}
\displaystyle P_{\EQ}(m)=
       \sum_{j=0}^n j!\,\Gamma_{n-j}(\EQ)\,C_j(m+b).
\end{equation}
Equivalently, for each $s$ the quantity  \eqref{eqn: APolynomial} is given by
$
 A_s(\EQ)=\sum_{\ell=0}^{n-s}
 (s+\ell)!\,C_\ell(b)\,\Gamma_{n-s-\ell}(\EQ).
$
\end{proposition}
\begin{proof}
The normal and Euler sequences give
$\td_{\BC}(TX)=\td_{\BC}(N_X)^{-1}(H/(1-e^{-H}))^{N+1}$.
With $U_b:=e^{-bH}\ch_{\BC}(\EQ)\td_{\BC}(N_X)^{-1}$, \eqref{eqn:Gamma} and \eqref{eq:Hilbert} yield
$$
 \int_X H^jU_b=j!\,\Gamma_{n-j}(\EQ),\hspace{3mm}\text{ and }\hspace{2mm}
 P_{\EQ}(m)=\int_X U_b\sum_{j=0}^n C_j(m+b)H^j.
$$
Now use $C_j(m+b)=\sum_{s=0}^j C_{j-s}(b)m^s/s!$.
\end{proof}
On a surface, writing $c_1:=c_1(\EQ)$, the full expression is
$$
 P_{\EQ}(m)=\frac{rH^2}{2}m^2+
 H\left(c_1-\frac r2K_X\right)m+
 \ch_2(\EQ)-\frac{c_1K_X}{2}+\frac{r}{12}(K_X^2+c_2(TX)).
$$

On a threefold with $K_X\equiv0$, the Todd expansion
\cite[\href{https://stacks.math.columbia.edu/tag/02UN}{Tag 02UN}]{stacks-project}
gives the following numerical identity.
$$
 \td(TX)=1-\tfrac12K_X+\tfrac1{12}\bigl(K_X^2+c_2(TX)\bigr)
             -\tfrac1{24}K_Xc_2(TX)
 \equiv 1+\tfrac1{12}c_2(TX).
$$
Thus \eqref{eq:duyg-poly} becomes
$$
 \begin{aligned}
 P_{\EQ}(m)={}&\frac{rH^3}{6}m^3+\frac{H^2c_1(\EQ)}{2}m^2
 +H\left(\ch_2(\EQ)+\frac r{12}c_2(TX)\right)m\\
 &+\int_X\left(\ch_3(\EQ)+\frac{1}{12}\,c_1(\EQ)\smile c_2(TX)\right).
 \end{aligned}
$$
\begingroup\spaceskip=.33em plus .16em minus .15em\relax
Here $\ch_1(\EQ)=c_1(\EQ)$ is $c_1(\det\alpha\EQ)$ after analytification. The mixed term comes from
$\ch_1(\EQ)\td_2(TX)$, while $\int_X r\td_3(TX)=0$.
\par\endgroup

\subsection{Gieseker stability in the transported heart}\label{sec:gieseker-heart}
In this subsection, we put $\mathcal{A}_{\mathrm{coh}}:=\alpha^{-1}\Coh(Y)$ and use its abelian
exact structure. An object $\EQ\in\mathcal{A}_{\mathrm{coh}}$ is \textit{pure of
dimension $d$} if $\alpha\EQ$ is nonzero and every nonzero subsheaf of
$\alpha\EQ$ has support of dimension $d$. Then
$A_s=0$ for $s>d$ and $A_d=d!\,\Gamma_{n-d}>0$. Its monic reduced
Hilbert polynomial is
\begin{equation}\label{eq:duyg-reduced}
 p_{\EQ}(m):=\frac{d!}{A_d(\EQ)}P_{\EQ}(m)
  =m^d+\sum_{s=0}^{d-1}\frac{d!}{s!}\frac{A_s(\EQ)}{A_d(\EQ)}m^s .
\end{equation}
We may then define, using \eqref{eq:duyg-reduced}, the following analog of (polynomial) Gieseker stability.
\begin{definition}\label{def:gieseker}
Let $0\ne\EQ\in\mathcal{A}_{\mathrm{coh}}$.
Call $\EQ$ \emph{$H$-Gieseker semistable} (resp. \emph{stable})
if it is pure and for every nonzero proper subobject
$\FQ\subset\EQ$ in $\mathcal{A}_{\mathrm{coh}}$ there exists
$m_0=m_0(\FQ)$ such that $p_{\FQ}(m)\le p_{\EQ}(m)$
(resp. $p_{\FQ}(m)<p_{\EQ}(m)$) for all $m\ge m_0$.
\end{definition}
Equivalently compare, in lexicographic order,
$$
 \left(\frac{\Gamma_{n-d+1}}{\Gamma_{n-d}},\ldots,
       \frac{\Gamma_n}{\Gamma_{n-d}}\right)_{\!\FQ}
 \quad\text{and}\quad
 \left(\frac{\Gamma_{n-d+1}}{\Gamma_{n-d}},\ldots,
       \frac{\Gamma_n}{\Gamma_{n-d}}\right)_{\!\EQ}.
$$
Indeed, \eqref{eq:duyg-inverse} is triangular with leading coefficient
one in each $j!C_j(m+b)$. For $d=0$ the two tuples are empty and
stability means simplicity. The polynomial in \eqref{eq:duyg-poly}
exists on the whole derived category. Purity and the subobject test
refer to this specific heart and we compute the numerical alignment of phase along fixed rays, appealing to the main result of \cite{Xu2026}.

\begin{corollary}\label{cor:duyg-ray}
Fix $v\in K_{\mathrm{num}}(Y)$ and $\pi-\pi/N<\theta<\pi$.
Put $z:=b+ia=\rho e^{i\theta}$, and transport the normalized stability
conditions of \cite[Thm.~6.5]{Li2026}, \cite[Thm.~6.2]{LLL}
by $\alpha$. Write $\sigma_{\rho,\theta}$ for the result and
$\mathcal{A}_{\rho,\theta}:=\mathcal{P}_{\rho,\theta}((0,1])$.
There is $\rho_0=\rho_0(v,\theta)$ such that for $[\alpha\EQ]=v$
numerically, the following are equivalent.
\begin{enumerate}
\item $\EQ\in\mathcal{A}_{\mathrm{coh}}$ is pure and $H$-Gieseker
      \textup{(semi)}stable.
\item For every $\rho\ge\rho_0$, $\EQ$ lies in $\mathcal{A}_{\rho,\theta}$
      and is $\sigma_{\rho,\theta}$-\textup{(semi)}stable.
\end{enumerate}
\end{corollary}
\begin{proof}
Consider the following quantiy $\delta:=\pi-\theta\in(0,\pi/N)$ and  set $g_j:=\Gamma^N_{n-j,H,0}$.
For $0\ne\GQ\in\mathcal{A}_{\mathrm{coh}}$ of support dimension $d$,
\eqref{eqn:Gamma} and \eqref{eq:duyg-inverse} give
$$
 Z_{\rho,\theta}(\GQ)=-\sum_{j=0}^d g_j(\GQ)\rho^j e^{-ij\delta},
 \hspace{3mm}
 P_{\GQ}(m)=\sum_{j=0}^d g_j(\GQ)\,j!C_j(m),
 \hspace{3mm}\text{ and }\hspace{2mm} g_d(\GQ)=[m^d]P_{\GQ}>0 .
$$
Here $-z=\rho e^{-i\delta}$ and we write $Z_\rho:=Z_{\rho,\theta}$ and,
for nonzero objects of $\mathcal{A}_{\rho,\theta}$, put
$\phi_\rho:=\pi^{-1}\arg Z_\rho\in(0,1]$.
To determine the order of the phases, fix two objects $\FQ,\EQ\in\mathcal{A}_{\mathrm{coh}}$ of the same dimension $d$. For convenience, let us introduce the following difference quantities $
 D_{jk}:=g_j(\FQ)g_k(\EQ)-g_k(\FQ)g_j(\EQ)$ and set $\Delta_\rho:=\mathrm{Im}\big(Z_\rho(\FQ)\overline{Z_\rho(\EQ)}\big).$
Pairing the terms $(j,k)$ and $(k,j)$ gives
$$
 \Delta_\rho
 =\sum_{j,k=0}^d g_j(\FQ)g_k(\EQ)\sin((k-j)\delta)\rho^{j+k}
 =\sum_{0\le j<k\le d}D_{jk}\sin((k-j)\delta)\rho^{j+k}.$$
By \eqref{eq:duyg-reduced},
$$
 p_{\FQ}-p_{\EQ}=
 \frac{\sum_{j<d}D_{jd}\,j!C_j(m)}{g_d(\FQ)g_d(\EQ)} .
$$
Thus $p_{\FQ}=p_{\EQ}$ if and only if all $D_{jd}$ vanish.
In this case $Z_\rho(\FQ)/g_d(\FQ)=Z_\rho(\EQ)/g_d(\EQ)$ identically. Otherwise let $q$ be the largest $j$ with
$D_{jd}\ne0$ and put $\ell:=d-q$. For $q<j<k\le d$ we have $D_{jk}=0$.
Only $(q,d)$ contributes in degree $2d-\ell$. Since $j!C_j(m)$
is monic of degree $j$,
$$
 [m^q](p_{\FQ}-p_{\EQ})=\frac{D_{qd}}{g_d(\FQ)g_d(\EQ)},\hspace{3mm}\text{ and }\hspace{2mm}
 [\rho^{2d-\ell}]\Delta_\rho=D_{qd}\sin(\ell\delta).
$$
The two coefficients have the same sign since
$0<\ell\delta\le d\delta<\pi$.
We now determine conditions establishing a uniform radius. To this end, notice that
by \eqref{eqn:LiChargeY}, with $h:=c_1(\mathscr{O}_{\PP^N}(1))$, it holds that
$$
 N!g_j(\GQ)=\binom Nj\int_{\PP^N}h^j
   (N-j)!\,\ch_{N-j}(\RRd\iota_*\alpha\GQ)\in\ZZ.$$
Indeed, $k!\ch_k$ is integral by
\cite[\href{https://stacks.math.columbia.edu/tag/02UM}{Tag 02UM}]{stacks-project}.
In particular $|D_{qd}|\ge (N!)^{-2}$. Suppose $d\ge1$ and
$\sum_{j=0}^d|g_j(\GQ)|\le L$ for $\GQ=\FQ,\EQ$. Put
$$
 s_\delta:=\min_{1\le k\le d}\sin(k\delta)>0,\hspace{3mm}\text{ and }\hspace{2mm}
 R_{\mathrm{num}}(L):=\max\left\{1,\frac{2(N!)^2L^2}{s_\delta}\right\}.
$$
For $\rho\ge R_{\mathrm{num}}(L)$ the lower terms satisfy
$$
 \left|\rho^{\ell-2d}\Delta_\rho-D_{qd}\sin(\ell\delta)\right|
 \le \frac1\rho\sum_{j<k}|D_{jk}|
 \le\frac{L^2}{\rho}
 \le\tfrac12|D_{qd}|\sin(\ell\delta).
$$
Whenever both objects lie in $\mathcal{A}_{\rho,\theta}$,
$$
 \frac{\Delta_\rho}{|Z_\rho(\FQ)|\,|Z_\rho(\EQ)|}
 =\sin\bigl(\pi(\phi_\rho(\FQ)-\phi_\rho(\EQ))\bigr).
$$
Since $|\phi_\rho(\FQ)-\phi_\rho(\EQ)|<1$, this gives, uniformly
for all such pairs,
$$
 \operatorname{sgn}\bigl(\phi_\rho(\FQ)-\phi_\rho(\EQ)\bigr)
 =\operatorname{sgn}\bigl(p_{\FQ}(m)-p_{\EQ}(m)\bigr)
 \hspace{3mm}(m\gg0).
$$
Let us now compare subobjects in the varying hearts. To this end, let $\mathcal{B}_v$ be the family of Gieseker semistable objects of
class $v$. If nonempty, this family has a fixed Hilbert polynomial
and support dimension $d$. For $d\ge1$ use the functor
$\Phi:=\LL\pi^*\RRd\iota_*\alpha$ of \S\ref{sec:projective-charge}.
For $U\in D_{\mathrm{Coh}}^b(E^N)$ write
$b_j(U):=\int_{E^N}H_E^j\ch_{N-j}(U)/j!$.
The induced slicing \eqref{XCharge} and $\pi^*h=2H_E$ give
$$
 \begin{gathered}
 \phi^\pm_{\rho,\theta}(\GQ)
   =\phi^\pm_{2\rho,\theta,E^N}(\Phi\GQ),\\
 Z^{2a,2b}_{E^N}(\Phi\GQ)=2^NN! Z_\rho(\GQ),\hspace{3mm}\text{ and }\hspace{2mm}
 2^j b_j(\Phi\GQ)=2^NN!g_j(\GQ).
 \end{gathered}
$$
Here the last equality follows by comparing coefficients. In
particular, a bound on the Hilbert coefficients on $E^N$ gives
$$
 \sum_{j=0}^d|g_j(\GQ)|
 =D^{-1}\sum_{j=0}^d2^j|b_j(\Phi\GQ)|.
$$

We need the coefficient bound only for the following subobjects.
For $\EQ\in\mathcal{B}_v$ consider the interval
$$
 I_\rho:=\left[1-\frac{d\delta}{\pi}-\frac M{2\rho},
              1-\frac{d\delta}{\pi}+\frac M{2\rho}\right]\subset(0,1).
$$
Suppose all Harder--Narasimhan phases of $\EQ$ lie in $I_\rho$,
so $\EQ\in\mathcal{A}_{\rho,\theta}$.
If $\EQ$ is unstable, take its first Harder--Narasimhan term $\FQ$.
If it is strictly semistable, take the first nonzero term of a
Jordan--H\"older filtration. In either case
$$
 0\longrightarrow\FQ\longrightarrow\EQ\longrightarrow\GQ
   \longrightarrow0\quad\text{in }\mathcal{A}_{\rho,\theta},\hspace{3mm}\text{ and }\hspace{2mm}
 [\phi^-_{\rho,\theta}(T),\phi^+_{\rho,\theta}(T)]\subset I_\rho
 \quad(T=\FQ,\EQ,\GQ).
$$
Indeed, in the first case the quotient inherits the remaining
Harder--Narasimhan factors, and in the second all three objects are semistable of the same phase.
The image sequence under $\Phi$ satisfies the same bounds at radius
$2\rho$.

Suppose, uniformly for $\rho\ge R$ and $\EQ\in\mathcal{B}_v$, that
the phase inclusion holds and the image sequences are exact in
$\Coh(E^N)$ with $\Phi\FQ$ in a bounded family. Exactness and
conservativity of $\pi^*\iota_*$ on coherent sheaves give
$$
 \mathscr{H}^k(\Phi T)=\pi^*\iota_*\mathscr{H}^k(\alpha T)=0
 \hspace{2mm}(k\ne0),$$
 which directly implies that  $T\in\mathcal{A}_{\mathrm{coh}}
 \hspace{3mm}(T=\FQ,\GQ).
$
Hence $\FQ\subset\EQ$ in $\mathcal{A}_{\mathrm{coh}}$ and
$\dim\alpha\FQ=d$ by purity. Since $\td(TE^N)=1$, the $b_j$ are
ordinary Hilbert coefficients. Boundedness gives finitely many
polynomials for $\Phi\FQ$, hence a common $L$ for $\FQ,\EQ$.
Enlarge $R$ so that $R\sin\theta>a_0$ and put
$
 \rho_0:=\max\{R,R_{\mathrm{num}}(L)\}.
$
For $\rho\ge\rho_0$ the first Harder--Narasimhan term would have
$\phi_\rho(\FQ)>\phi_\rho(\EQ)$, hence $p_{\FQ}>p_{\EQ}$.
A proper Jordan--H\"older term would give $p_{\FQ}=p_{\EQ}$.
These exclude instability for Gieseker semistable objects and strict
semistability for Gieseker stable objects. For $d=0$ a filtration by
skyscraper sheaves has phase one throughout, with stability exactly
in length one.

Conversely, suppose eventual membership in the hearts characterizes
$\mathcal{A}_{\mathrm{coh}}$. Then an object satisfying~\textup{(2)} is
coherent under $\alpha$, and every fixed coherent short exact
sequence is eventually exact in the varying hearts. A subsheaf of
dimension $e<d=\dim\alpha\EQ$ would have limiting phase
$1-e\delta/\pi>1-d\delta/\pi$, contradicting semistability.
Thus $\EQ$ is pure. The phase inequality for each fixed nonzero proper
subobject now gives the Gieseker inequality, strict in the stable case.

To conclude, eventual membership is \cite[Prop.~1.2]{Xu2026}.
In the forward direction, Gieseker semistability and the fixed Hilbert
polynomial give boundedness of $\mathcal{B}_v$. The functor $\Phi$
preserves boundedness and purity. Indeed, $\iota_*$ identifies subsheaves
and preserves support dimension, and pushing a subsheaf of $\pi^*U$ forward embeds it into
$U\otimes\pi_*\mathscr{O}_{E^N}$, locally a direct sum of copies of $U$. For $d\ge1$,
Xu's phase estimate and his theorem on exact sequences with phases in
$I_\rho$, applied on $E^N$ at radius $2\rho$, give the uniform $M,R$
and bounded coherent subsheaves $\Phi\FQ\subset\Phi\EQ$.
\end{proof}
The scalar HYM criterion along a fixed ray is given by the following result.
\begin{corollary}\label{cor:scalar-ray}
Fix a ray as in Cor.~\ref{cor:duyg-ray}. Suppose that
$[\omega]=H$ and that $B\EQ\ne0$ admits a scalar HYM representative
as in \eqref{eq:linear-hym}. Then $\EQ$ is semistable in
$\mathcal{A}_{\rho,\theta}$ for all sufficiently large $\rho$ if and
only if
$$
 \mathscr{H}^j(B\EQ)=0\quad(j\ne0),\hspace{3mm}\text{ and }\hspace{2mm} p_{S_1}=\cdots=p_{S_t},
$$
where $\mathscr{H}^0(B\EQ)=\bigoplus_{\nu=1}^t S_\nu$ is the
slope-stable decomposition, counted with multiplicities.
For stability one requires in addition $t=1$.
\end{corollary}
\begin{proof}
By Cor.~\ref{cor:duyg-ray}, eventual semistability requires
membership in $\mathcal{A}_{\mathrm{coh}}$, hence concentration in
degree zero. Slope stability implies Gieseker stability by the coefficient
calculation below. Since
$$
 p_{\EQ}=\sum_{\nu=1}^{t}
 \frac{\operatorname{rk} S_\nu}{\operatorname{rk}\mathscr{H}^0(B\EQ)}
 p_{S_\nu},
$$
a summand of maximal reduced polynomial destabilizes whenever the
polynomials differ. When they coincide the direct sum is Gieseker
polystable and is stable exactly when $t=1$.
Apply Cor.~\ref{cor:duyg-ray}.
\end{proof}

\subsection{The standard truncation tower at large volume}\label{sec:large-volume}
Assume $n\ge 2$ and $[\omega]=H$. Fix the ray of Cor.~\ref{cor:duyg-ray}.
Write $\mathscr{V}^j:=\mathscr{H}^j(B\EQ)$, $r_j:=\operatorname{rk}\mathscr{V}^j$
and identify analytic coherent sheaves with their algebraic counterparts.

For a projectively flat HYM representative the Chern characters
of the nonzero cohomology bundles agree after division by their
respective ranks, by \eqref{eq:PF-chern-all}. Once these bundles
are semistable of a common phase, the shifts in the standard
truncation tower determine the order of the phases of its factors.

\begin{corollary}\label{cor:duyg-tower}
Let $B\EQ\ne0$ admit a projectively flat HYM representative for a pure
graded metric as in \S\ref{sec:full-cohesive-curvature}. Write $\gamma:=[i\eta_1/(2\pi)]_{\BC}$ as in
\eqref{eq:PF-chern-all}. Every nonzero $\mathscr{V}^j$ is Gieseker polystable with
the same reduced polynomial
$$
 p(m):=\frac{n!}{H^n}\int_X e^{\gamma+mH}\td_{\BC}(TX).
$$
For all sufficiently large $\rho$, the standard truncation tower
is the Harder--Narasimhan filtration for $\sigma_{\rho,\theta}$,
under \eqref{eqn:CohesiveESheaf}. Its factors are $\mathscr{V}^j[-j]$ in increasing order of
the occupied degrees. For every interval $I$ of degrees we have
\begin{equation}\label{eq:duyg-mass}
 m_{\sigma_{\rho,\theta}}\!\left(B^{-1}((B\EQ)_I)\right)
 =\left(\sum_{j\in I} r_j\right)
 \left|\int_X e^{\gamma-\rho e^{i\theta}H}\td_{\BC}(N_X)^{-1}\right|.
\end{equation}
\end{corollary}
\begin{proof}
By Thm.~\ref{thm:cohesive-PF} and the Hermitian--Einstein splitting, each stable
parallel summand $S$ of $\mathscr{V}^j$ has
$F_S=\eta_1\mathrm{id}_S$. Hence $\ch_{\BC}(S)/\operatorname{rk}S=e^\gamma$.
Equations \eqref{eq:duyg-poly} and \eqref{eq:duyg-reduced} give $p_S=p$.
For $0<\operatorname{rk}T<\operatorname{rk}S$, $T\subset S$, one has
$$
 [m^{n-1}](p_T-p_S)=\frac n{H^n}
 \left(\frac{H^{n-1}c_1(T)}{\operatorname{rk}T}
      -\frac{H^{n-1}c_1(S)}{\operatorname{rk}S}\right)<0.
$$
For a proper subsheaf of equal rank use $P_S-P_T=P_{S/T}>0$ for
$m\gg0$. Thus $S$ is Gieseker stable.

Taking the maximum of the finitely many thresholds for these summands, we have that their central charges divided by rank coincide by \eqref{eqn:Gamma}. It follows that they
have a common phase $\phi\in(0,1]$. Furthermore, the triangles
$$
 \tau_{\le j-1}B\EQ\longrightarrow\tau_{\le j}B\EQ
 \longrightarrow\mathscr{V}^j[-j]\longrightarrow(\tau_{\le j-1}B\EQ)[1]
$$
have semistable factors of strictly decreasing phases $\phi-j$, which is the defining filtration
\cite[Def.~3.3(c)]{Bridgeland2007}. Restricting to $I$ and summing
the absolute charges gives \eqref{eq:duyg-mass}, as required.
\end{proof}
Put $R:=\sum_j r_j$ and $r:=\sum_j(-1)^j r_j$. Choose a
projectively flat HYM representative $(\EQ',h')$ of $B\EQ$
with a pure graded metric. Evaluate the trace norm at the same
parameters $b+ia=\rho e^{i\theta}$. For $r\ne0$ and all
sufficiently large $\rho$, \eqref{eq:PF-charge-all} and \eqref{eq:duyg-mass} give
$$
 m_{\sigma_{\rho,\theta}}(\EQ)
 =\frac{R}{|r|}\,|Z_{\rho,\theta}(\EQ)|
 \leq M_{\mathrm{tr}}(\EQ',h').
$$
Indeed, in the notation of \S\ref{sec:trace}, the inequality is
$R|\int_X z_{h'}\,dV|\leq R\int_X|z_{h'}|\,dV$.
If $r=0$, the central charge vanishes, whereas \eqref{eq:duyg-mass} with
$I=\mathbb{Z}$ gives strictly positive Harder--Narasimhan mass.
\begin{remark}
  Consider the scalar equation alone for $X:=\PP^1\times\PP^1$, $H:=(1,2)$, $L:=\OO(1,0)$ and $M:=\OO(0,2)$.
Then $H^2=4$, $Hc_1(L)=Hc_1(M)=2$ and $c_1(L)^2=c_1(M)^2=0$.
Both triples $(\gamma_{0,H},\gamma_{1,H},\gamma_{2,H})$ of \S\ref{subsec:bc-v5}
are $(2,2,0)$. Yet
$$
 P_L=(m+2)(2m+1),\hspace{3mm} P_M=(m+1)(2m+3),\hspace{3mm}\text{ and }\hspace{2mm}
 p_M-p_{L\oplus M}=\tfrac14 .
$$
Thus the numbers $\gamma_{p,H}$ fail to determine $c_1K_X$. The bundle $L\oplus M$
solves \eqref{eq:linear-hym} by Thm.~\ref{thm:duy-classical}, and $M$ destabilizes
it for Gieseker stability.
\end{remark}

\begingroup
\raggedright
\bibliographystyle{amsalpha}
\bibliography{DUY_References}
\endgroup

\end{document}